\documentclass[12pt]{article}

\usepackage[cp1251]{inputenc}
\usepackage[T2A]{fontenc}
\usepackage[english]{babel}

\usepackage{amsfonts,amsmath,amssymb, amsthm}
\usepackage{graphicx}

\usepackage{amsmath,amsthm,amssymb,graphicx}
\usepackage{rotating}
\usepackage{epsfig}
\usepackage{lscape}

\usepackage{xcolor}
\usepackage{hyperref}

\newtheorem{theorem}{Theorem}
\newtheorem{lemma}{Lemma}
\theoremstyle{definition}
\newtheorem{definition}{Definition}

\newtheorem{remark}{Remark}
\newcommand\eps{\varepsilon}
\newcommand{\R}{\mathbb R}
\newcommand{\spec}{\operatorname{spec}}
\newcommand{\sgn}{\operatorname{sgn}}
\newcommand{\Sq}{\operatorname{Sq}}
\newcommand{\Fix}{\operatorname{Fix}}
\newcommand{\const}{\operatorname{const}}
\newcommand{\id}{\operatorname{id}}
\newcommand{\Int}{\operatorname{int}}

\title{Integrable unfoldings of hyperbolic 1:1-resonant system 
with homoclinics: a semi-global study}
\author{E.A. Kudryavtseva$^1$, L.M. Lerman$^2$\\
\normalsize
$^1$ Moscow State University,\\
\normalsize
$^2$HSE University}
\date{}
\begin{document}
\maketitle

\begin{abstract}
We study an integrable real-analytic Hamiltonian system with two degrees of freedom depending on a small parameter. Suppose that the unperturbed system has an equilibrium, 
at which the linearized vector field has double real eigenvalues ($\pm\lambda$) and is not diagonalizable (two Jordan blocks). Such an equilibrium is 
called to be in a {\em non-semisimple hyperbolic $1:1$ resonance}. 
We study topology and give a classification (up to smooth fiberwise equivalence) of the Liouville foliation in a small saturated neighborhood of such equilibrium, and describe all possible types of bifurcations 
when the small parameter passes through $0$, provided that either the common
level set of two first integrals is compact and contains no other equilibria or there is a homoclinic orbit at the equilibrium. The principally new case is found here, which describes the bifurcation of a triangle flip that is met in several rigid body problems, in particular, in the Kovalevskaya top. 
\end{abstract}

\section{Introduction}

Several integrable Hamiltonian systems found in applications, for instance, in the dynamics of solid bodies, show a transition
under varying parameters through a bifurcation when the critical system
possesses a singular point $p$ (an equilibrium) being in a real $1:1$-resonance along with
the existence of homoclinic orbits of this point. This is met in the Kovalevskaya top and the Sretensky case \cite{Khar,BF}
and leads to the unusual transformation of the bifurcation diagram, called below as ``a triangle flip'' (and denoted by $\mathcal{KL}_{1:1}^\triangle$), as a system parameter
passes through the bifurcation value. This bifurcation was never explained before and
our aim in this paper is to study it in details along with the presentation of the related
phase portraits of the system. 
It turns out the equilibrium has to be degenerate in a sense
to be explained below to demonstrate this bifurcation. The evidence that in such cases
the bifurcation goes along the described way will be confirmed by calculating the necessary
coefficients for the above-mentioned systems. 

As a first step for the study, we investigate the
lesser degenerate case $\mathcal{KL}_{1:1}$ (recently introduced by the authors \cite{KL}) and several ``relatives'' of it to demonstrate more clearly the difference and stress the peculiarities of both cases $\mathcal{KL}_{1:1}^\triangle$ and $\mathcal{KL}_{1:1}$.

\begin{remark} \label {rem:1}
When studying concrete systems we need to take into account one peculiarity of the so-called natural mechanical system. Such name is given to systems 
with Hamiltonians of the form $H(p,q) = T(p,q)+V(q)= (A(q)p,p)/2 + V(q)$, where matrix $A$ is symmetric positive definite, i.e. in the form of the sum 
of the kinetic part and potential part. The related Hamiltonian system takes the form
$$
\dot p = - \nabla V - \frac 12\frac{\partial (A(q)p,p)}{\partial q},\;\dot q = A(q)p. 
$$ 
Suppose $X_0=(0,q_0)$ be an equilibrium of this system: $p=0, \nabla V(q_0) = 0.$ Then the linearized at $X_0$ system looks as follows
$$
\dot p = - Gq,\; \dot q = A_0p, 
$$
where $G = d^2V(q_0),$ $A_0 = A(q_0).$ This form of the linearized system implies that the characteristic equation can be written in two forms: 
$$
\det(\lambda^2 I + GA_0)=0,\; \det(\lambda^2 I + A_0G)=0.
$$
Because both matrices $A_0, G$ are symmetric and $A_0$ is positive definite, the eigenvalues of the products $A_0G$ and $GA_0$ are the same and real ones. 
Indeed, denote by $B$ the unique positive definite symmetric square root of $A_0$, $B = A_0^{1/2}.$
Then $GA_0$ is similar to $BGA_0B^{-1} = BGB$. But $BGB$ is symmetric, so its eigenvalues are real, so eigenvalues of $GA_0$ are real numbers (denoted by $c_1,\dots,c_n$) and $\lambda$ are either real or pure imaginary (being of the form $\lambda_j = \pm\sqrt{c_j}$). 
This implies that if we have a family of natural mechanical systems which at the critical value parameters yields the system with the equilibrium with a pair of double reals being non-semisimple, then under varying parameters we cannot get a focus-focus block in the Williamson type of the equilibrium but only saddle and/or center blocks, 
provided that the system is integrable and all $c_1,\dots,c_n$ are non-zeros and pairwise distinct. As an example of such a system, we can consider several independent 1-degree-of freedom natural mechanical systems.

However, we can get a focus-focus singularity if we allow $c_1=c_2$, as the following example shows. Consider a 2-degree-of-freedom natural mechanical system ($n=2$) invariant under rotations (like a spherical pendulum). Suppose that the point $(q_1,q_2)=(0,0)$ is fixed under the rotations, so we have an additional first integral $S=p_1q_2-p_2q_1$. The metric and the potential are invariant under rotations, hence they can be written as 
$$ 
T(p,q) = \frac{p_1^2 + p_2^2}2 + O\left((p_1q_2-p_2q_1)^2\right), \quad 
V(q) = a\frac{q_1^2+q_2^2}2 + A\frac{(q_1^2+q_2^2)^2}4 + O\left((q_1^2+q_2^2)^3\right)
$$
as $|q|^2+|p|^2\to0$ (see \cite[Sec.~2]{KO}), where $q_1,q_2$ are Riemannian normal coordinates and $p_1,p_2$ are conjugate momenta. Then the eigenvalues of the Hamiltonian operator $Jd^2(H+\lambda S)$ at the origin are 
$\pm i \lambda \pm i \sqrt{a}$ (see \cite[Sec.~2]{KO}). Although $c_1=c_2=-a$, for any $a\ne0$ the spectrum can be made simple by choosing an appropriate $\lambda>0$, so 
the origin is a non-degenerate rank-0 point of the integrable system.
This point has focus-focus type if $a<0$, and center-center type if $a>0$.
At $a=0$, we have a multiple spectrum
$\{i \lambda, i \lambda, -i \lambda, -i \lambda\}$ and a non-semisimple elliptic $1:-1$ resonance at the equilibrium \cite{Meer82}.
If $A\ne0$ is fixed and $a\in\mathbb R$ is regarded as a parameter (called {\em detuning}),
then the system undergoes a Hamiltonian Hopf bifurcation $\mathcal H_{1:-1}^{\sgn A}$ (see \cite{Meer82} and \cite{KL} for notation) when the parameter passes through $a=0$.
\end{remark}

In this paper, we consider a hyperbolic analog of the Hamiltonian Hopf bifurcation (described in the Remark above). 
We suppose that the related coefficients $a=a(\mu)$ and $A=A(\mu)$ at a rank-0 point depend on a parameter $\mu$, $a(0)=0$ (here $a$ is a detuning parameter). 
In degenerate case $A(0)=0$, we pose genericity assumption ($A'(0)\ne0$) and some semi-global condition (e.g., compactness of the singular fiber and uniqueness of the equilibrium in it, or existence of a homoclinic 1-dimensional orbit at the given equilibrium).

From topological point of view, an integrable system is a singular Lagrangian fibration of the phase space by integral manifolds $\{H^\eps=c_1,\ F^\eps=c_2\}$.
General problem is to describe topology of this foliation and its bifurcations 
when the parameter passes through some values.

In this paper, the following questions about the bifurcations through a non-semisimple hyperbolic $1:1$ resonance are addressed:

1) To which ``standard form'' can the pair of functions $H^\eps,F^\eps$ be locally reduced by some (non-linear, not necessarily symplectic) local coordinate transformation?

2) How do eigenvalues $\lambda_1^\eps$ and $\lambda_2^\eps$ of the linearized system at the equilibrium change along the family of equilibria and collide at $\eps=0$?

3) What are local topological invariants of (the bifurcation of) the foliation? 
What are semi-global topological invariants (in an invariant neighborhood of the equilibrium) of this foliation?

4) Is the given bifurcation (near the given equilibrium) structurally stable \cite{KO22}?

Furthermore, we describe all semi-global bifurcations that can be undergone by the system when passing through a {\em non-semisimple hyperbolic $1:1$ resonance} at an equilibrium (see Definition \ref {def:1} below), provided that the related coefficient at a 4th order term is non-zero ($A(0)\ne0$ in \eqref {eq:1}, \eqref {eq:1:}). We classify such bifurcations up to smooth and topological (both semilocal and semi-global) fiberwise equivalences, with 4 semilocal topological equivalence classes $\mathcal{KL}_{1:1}$, $\mathcal{KL}_{1:1}^{\Sq}$, $\mathcal{KL}_{1:1}^{-\Sq}$, $\mathcal{KL}_{1:1}^0$, each yielding exactly two semi-global topological equivalence classes.

We also consider the degenerate case when $A(\mu)$ passes through $0$ transversally as $\mu$ passes through $0$ (i.e., $A(0)=0$ and $A'(0)\ne 0$), so it is an analog of the {\em degenerate Hamiltonian Hopf bifurcation} \cite{GL,Meer96} (however, our bifurcation happens to be even more degenerate, since we prove relations between coefficients, see Theorem \ref {thm:3}~(b) below). We prove that the related bifurcation (denoted by $\mathcal{KL}_{1:1}^\triangle$) of the Liouville foliation is unique up to local smooth equivalence (or semi-global topological equivalence), and its bifurcation diagram has the shape of a ``triangle flip''. Such a bifurcation occurs, for example, in the Kovalevskaya top dynamics when the area constant passes through $g=1$ (see Sec.~\ref {Koval}).

In each case, we completely describe the local structure of the bifurcation in terms of a standard momentum map (Theorem \ref {thm:1}) and local bifurcation diagrams. We also compute semi-global invariants, e.g., the topology of the unperturbed singular fiber (Theorem \ref {thm:2}).

Let us proceed with precise statements.

\subsection{Non-semisimple hyperbolic $1:1$ resonance at an equilibrium}

We consider an analytic Liouville integrable Hamiltonian system on a real analytic 
four-dimensional symplectic manifold $(M,\Omega)$ with its symplectic 2-form $\Omega$. The integrability means 
the existence of an additional analytic first integral $F$ being in involution with the Hamilton function $H,$ $\{F,H\}\equiv 0.$ Our main assumptions for the Hamiltonian vector field $X_H$ are the
following. We assume the Hamiltonian vector field $X_H$ to have a degenerate singular point $p$ and the linearization operator of $X_H$ at $p$ has two double real eigenvalues $\pm\lambda \ne 0$ being non-semisimple, in other words, 
the Jordan blocks for both of them are two-dimensional. In this case we say that $p$ undergoes the non-semisimple hyperbolic $1:1$-resonance. 

Such definition of non-semisimple hyperbolic $1:1$ resonance for 
nonintegrable system can be insufficient for an integrable system. Therefore we use the following

\begin{definition}[non-semisimple hyperbolic $1:1$ resonance] \label {def:1}
Suppose that, for the integrable Hamiltonian system with Hamiltonian  $H$ and additional first integral $F$, the linearization matrices $Jd^2H$, $Jd^2F$ of the corresponding Hamiltonian vector fields at $p$ are linearly independent and a linear combination $A := s_1 Jd^2H + s_2 Jd^2F$ is non-diagonalizable (two Jordan 2-block structure), so it has a multiple spectrum $\spec A = \{\lambda,\lambda,-\lambda,-\lambda\}$, which we assume to be real, $\lambda>0$, for some pair of real numbers $s_1,s_2$. Such equilibrium (and rank 0 singularity of the related Hamiltonian $\R^2$-action) we call to be in the {\em non-semisimple hyperbolic $1:1$ resonance}.
\end{definition} 

An example of such type equilibrium for the Kovalevskaya top is given below in Sec.~\ref{Koval}.

Due to the Galin theorem \cite{Galin}, the quadratic part $H_2$ of the Hamiltonian at this point can be reduced 
by a linear symplectic transformation to the following quadratic function 
\begin{equation} \label {eq:lin}
H_2 = \lambda (x_1y_1+x_2y_2) + x_1y_2,
\end{equation}
where 
$$
S=x_1y_1+x_2y_2
$$
represents the semisimple part of $H_2$ and $X=x_1y_2$ does the nilpotent part (Poisson commuting). 
In these coordinates, the linearized system is given by a matrix having two Jordan blocks:
$$
\frac d{dt}
\begin{pmatrix}
x_1 \\ x_2 \\ y_1 \\ y_2
\end{pmatrix}
= 
\begin{pmatrix}
-\lambda & 0& 0& 0 \\ 
-1 & -\lambda & 0& 0 \\ 
0& 0& \lambda & 1 \\
0& 0& 0& \lambda
\end{pmatrix}
\begin{pmatrix}
x_1 \\ x_2 \\ y_1 \\ y_2
\end{pmatrix}.
$$

From now on, we will assume that the system depends on a parameter $\mu\in\mathbb R$, and write its Hamilton function and the additional first integral as $H^\mu,F^\mu$.
Because all eigenvalues are non-zeros, the
equilibrium at the origin preserves in any smooth unfolding $H^\mu$ of the
Hamiltonian $H = H^0$, smoothly depends on parameters and therefore can be
considered unmoved at the origin $O$. The linearization matrices of the Hamiltonian vector fields at this equilibrium are infinitesimally symplectic matrices $A^\mu=Jd^2H^\mu$ which correspond, after a symplectic change of variables, to the depending on parameters family of quadratic Hamiltonians $H_2^\mu$ of the form
$$
H_2^\mu = \lambda(\mu)(x_1y_1 + x_2y_2) + x_1y_2 + a(\mu)x_2y_1, 
$$
where $\lambda(\mu), a(\mu)$ are smooth functions of $\mu$, $\lambda(0) = \lambda > 0,$ $a(0) = 0$ 
(note that the coefficient of $x_1y_2$ can be a function of $\mu$, say $\alpha=\alpha(\mu)$, with $\alpha(0)=1$, but we can bring it to the form $\alpha(\mu) = 1$ by making the change of variables $(x_1,y_1) \to (\alpha x_1, \alpha^{-1}y_1)$ which does not change $S$).
Without loss of generality, we can assume that $F^\mu_2 = x_1y_1 + x_2y_2$ for any $\mu$.

In case $a'(0)\ne 0$, the related unfolding $H_2^\mu$ is
versal, that means, due to \cite{Galin}, that for any close quadratic
function $G_2^\eps$ there is a symplectic change of variables $\Phi$ (leaving the point $O$ fixed)
depending on $\eps$ and a change of parameter $\eps = s(\mu)$ such that
after the change of variables and a parameter $G_2^\eps$ is transformed to
$H_2^\mu$ with a function $\lambda_1(\mu)$ close to $\lambda(\mu)$ for $\mu$ close to zero. 

For this bifurcation the following natural questions arise. What is a possible behavior of eigenvalues along this family of equilibria (how do they collide at a $1:1$ resonance)? 
How does a local bifurcation diagram look like?

\subsection{Bifurcations of eigenvalues for the linearized system} \label {sec:spec}

If we look at the types of equilibria at the origin for the linear Hamiltonian system 
with $H_2^\mu$ as the Hamiltonian, we shall see the change of types when passing from 
$\mu < 0$ to $\mu > 0$. Namely, if we introduce new small parameter $\eps = a(\mu)$, 
using the inequality $a'(0)\ne 0$ (the genericity assumption for the family), then one gets focus-foci for
$\eps < 0$ and saddle-saddles for $\eps > 0.$ We shall call this case as {\em splitting of eigenvalues} \cite{Mon, BuLa}. 

\begin{figure}[ht!]
\includegraphics[width=1.0\textwidth]{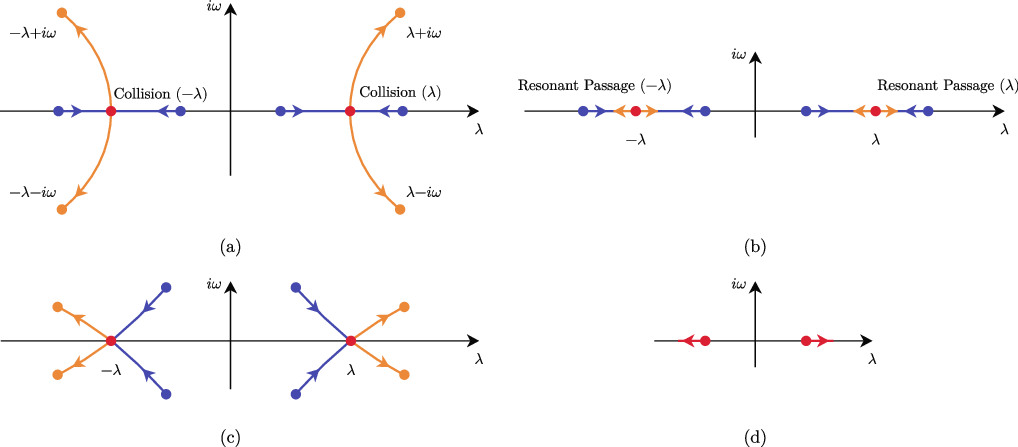} 
\caption{Different options of the eigenvalues movement near a collision at a $1:1$ resonance: 
(a) splitting at real (for $\mathcal{KL}_{1:1}$),
(b) passing real (for $\mathcal{KL}_{1:1}^{\Sq}$ and $\mathcal{KL}_{1:1}^\triangle$),
(c) crossing at real (for $\mathcal{KL}_{1:1}^{-Sq}$),
(d) merging real (for $\mathcal{KL}_{1:1}^0$)}
\label{fig:1}
\end{figure}

But in concrete systems the related family of Hamiltonian systems, in view of its specificity, 
can pass through real $1:1$-resonance not generically, this was indicated, in particular, in Remark above.
The linear normal form is the same here, but the inequality $a'(0)\ne 0$ is violated.
In dependence of an asymptotics of the function $a(\mu)\sim b\mu^\ell$ (here $\mu$ is the unfolding parameter), 
i.e., of the value of the integer $\ell\in \mathbb N$ we can get 
the following behavior of the spectrum $\{\lambda_1,\lambda_2,-\lambda_1,-\lambda_2\}$ (which we demonstrate with the case of $k=1$ for each local topological bifurcation type, see Theorem \ref {thm:1} below):
\begin{itemize}
\item For $\mathcal{KL}_{1:1}$, i.e., $A(0)=:A\ne 0$ (see \eqref {eq:1}, \eqref {eq:1:} below):

$(\mbox{sgn\,}b,\ell) = (1,1)$, $a(\mu)=\eps$ $\Longrightarrow$ $\lambda_{1,2}=\lambda(\eps)\pm\sqrt{\eps}$ (splitting at real, Fig.~\ref {fig:1}a, Case $\mathcal{KL}_{1:1}$),

$(\mbox{sgn\,}b,\ell) = (1,2)$, $a(\mu) = \eps^2$ $\Longrightarrow$ $\lambda_{1,2}=\lambda(\eps)\pm \eps$ (passing real, Fig.~\ref {fig:1}b, Case $\mathcal{KL}_{1:1}^{\Sq}$),

$(\mbox{sgn\,}b,\ell) = (-1,2)$, $a(\mu) = -\eps^2$ $\Longrightarrow$ $\lambda_{1,2}=\lambda(\eps)\pm i \eps$ (crossing at real, Fig.~\ref {fig:1}c, Case $\mathcal{KL}_{1:1}^{-Sq}$),

$b=0$, $a(\mu) \equiv 0$ $\Longrightarrow$ $\lambda_1=\lambda_2=\lambda(\eps)$ (merging real, Fig.~\ref {fig:1}d, Case $\mathcal{KL}_{1:1}^0$).

\item For $\mathcal{KL}_{1:1}^\triangle$, i.e., $A(0)=:A=0,\;A'(0)\ne0$ (hence $a(\mu)\sim b\mu^2$, $b>0$ by Theorem \ref {thm:3}):

$(\mbox{sgn\,}b,\ell) = (1,1)$, $a(\mu)=\eps^2$ $\Longrightarrow$ $\lambda_{1,2}=\lambda(\eps)\pm \eps$ (passing real).
\end{itemize}

\subsection{One-dimensional orbits of the linearized system} \label {sec:lin:orbits}

At $\eps = 0$ we get for the related linear Hamiltonian system the equilibrium being in the hyperbolic non-semisimple $1:1$-resonance. 
Such equilibrium of the linear system has two-dimensional invariant stable
and unstable planes. Let us take into account the existence of the 
additional first integral
$S=x_1y_1+x_2y_2$ and find singular orbits of the related action of the group $\R^2$
generated by vector fields $X_{H_2}$ and $X_S$. These orbits are such at whose points the linear vector fields $X_{H_2}$ and $X_{S}$ are collinear, $X_{H_2} = k X_{S}$ for some $k\in\mathbb R$. This leads to the system of
linear homogeneous equations in variables $(x_1,x_2,y_1,y_2)$
$$
(\lambda-k)y_1 + y_2 =0,\;(\lambda-k)y_2=0,\;(\lambda-k)x_1=0,\;x_1 + (\lambda-k)x_2 = 0,
$$
with the determinant $(\lambda-k)^4$. For $k\ne \lambda$, one gets the
only solution at the origin, it is the rank zero point $O$. For $k = \lambda$, we
get the 2-dimensional plane $x_1=y_2 =0$, filled with
rank 1 orbits 
$x_2 = x_2^0\exp[-\lambda t],$
$y_1 = y_1^0\exp[\lambda t].$ 
Among these orbits there are two 
$$
\mathcal O_1 = \{
x_1 =y_1=y_2=0,x_2>0\}, \qquad 
\mathcal O_4 = \{
x_1 =y_1=y_2=0,x_2<0\}
$$
which lie on
the stable plane $y_1=y_2=0$ and two others 
$$
\mathcal O_2 = \{
y_1>0,y_2=x_1=x_2=0\}, \qquad
\mathcal O_3 = \{y_1<0,y_2=x_1=x_2=0\}
$$ 
on the unstable plane $x_1=x_2=0.$
They will be important when investigating the nonlinear case (see Sec.~\ref {sec:near:orbits}). 

One more useful thing for the further study is to describe orbits on the singular level $H_2^0 = 0, S = 0$
which contains all orbits adjoining the singular point $O.$
This level consists of three Lagrangian planes in $\mathbb R^4$: $x_1=x_2=0,$ $x_1=y_2=0,$ $y_2=y_1=0.$
The first and third planes are stable and unstable planes of the equilibrium $O$, they consist each of two
2-dimensional orbits of the action, two 1-dimensional orbits and one 0-dimensional
orbit -- the singular point. 1-dimensional orbits along with the point $O$
make up the straight-line being the intersections of the stable plane with the Lagrangian plane $x_1=y_2=0$
and, respectively, the unstable plane with the same Lagrangian plane.

We prove (in Sec.~\ref {sec:near:orbits} and~\ref {sec:invol}) the following {\em local properties} of {\em any} such bifurcation:
\begin{itemize}
\item 
The singular fiber $L^{0}:=\{H^0=0, F^0=0\} \ni O$ contains exactly four 1-dimensional local orbits $\mathcal O_j$ of the local Hamiltonian $\mathbb R^2$-action generated by $H^0$ and $F^0$ (comprizing two incoming and two outgoing separatrices of the equilibrium $O$). 
In the local symplecting coordinates from Theorem \ref {thm:norm} below, 
they coincide with 1-dimensional orbits $\mathcal O_j$ of the linearized system (see above).
Together with the equilibrium $O$, these local orbits $\mathcal O_j$ ($1\le j\le 4$) form two intersecting lines defined by $x_2y_1 = x_1 = y_2 = 0$.
\item 
Locally, there exist two commuting anti-canonical involutions $\tau^\eps_\pm$ (depending on $\eps$) that preserve $H^\eps$ and $F^\eps$, rendering the system reversible w.r.t.\ them, where $\tau^\eps_\pm 
(x_1, x_2, y_1, y_2) = \pm (y_2, y_1, x_2, x_1)$ in the local coordinates 
from Theorem \ref {thm:1}.
The involution $\tau^0_+$ switches the incoming separatrices with outgoing ones as $\mathcal O_1 \longleftrightarrow \mathcal O_2$ and $\mathcal O_3 \longleftrightarrow \mathcal O_4$, while the canonical involution $\tau^0_+\circ\tau^0_-$ switches the pair of incoming separatrices ($\mathcal O_1 \longleftrightarrow \mathcal O_4$) and the pair of outgoing ones ($\mathcal O_2 \longleftrightarrow \mathcal O_3$). Thus, the commutative group generated by these involutions acts transitively on the set of local orbits $\mathcal O_1,\dots,\mathcal O_4$.
\end{itemize}

\subsection {Local structure of bifurcations}

Recall when two bifurcations of integrable systems are called locally topological equivalent.

\begin{definition} \label {def:2}
(a) Two parametric families (bifurcations) of integrable systems $(H^\mu,F^\mu):M\to\mathbb R^2$ and $(\widetilde H^\eps,\widetilde F^\eps):\widetilde M\to\mathbb R^2$ 
will be called {\em locally topologically equivalent} at their singular points $x^0\in M$ and $\widetilde x^0\in\widetilde M$ at $\mu=0$ and $\eps=0$ if there exist a neighbourhood $U\subset M$ of $x^0$ and a continuous embedding
$\Phi^\eps:U\to\widetilde M$ depending on $\eps$ (sending the point $x^0$ to $\widetilde x^0$ at $\eps=0$) and a local homeomorphic change of parameter $\eps = s(\mu)$ such that $s(0)=0$ and, after applying the embedding and the change of the parameter, the pair $\widetilde H^\eps,\widetilde F^\eps$ is transformed to 
$\widetilde h(H^\mu,F^\mu,\mu), \widetilde f(H^\mu,F^\mu,\mu)$, more specifically:
$$
(\widetilde H^\eps \circ \Phi^\eps, \widetilde F^\eps \circ \Phi^\eps)|_{\eps=s(\mu)} = (\widetilde h(H^\mu,F^\mu,\mu), \widetilde f(H^\mu,F^\mu,\mu))
$$
for some functions $\widetilde h, \widetilde f$ in three variables defined in a neighbourhood of $(H^0(x^0),F^0(x^0))$, such that 
$\widetilde h(H^0(x^0),F^0(x^0),0)=\widetilde H^0(\widetilde x^0)$,
$\widetilde f(H^0(x^0),F^0(x^0),0)=\widetilde F^0(\widetilde x^0)$,
and the map $(h,f,\mu)\mapsto(\widetilde h(h,f,\mu),\widetilde f(h,f,\mu),\mu)$ is injective in a neighbourhood of the point $(H^0(x^0),F^0(x^0),0)$. 

(b) If the embedding $\Phi^\eps$ and the functions $\widetilde h, \widetilde f$ are 
real-analytic in all variables and parameter, the bifurcations will be called 
{\em locally smoothly equivalent}.
The local topological (or smooth) equivalence class of bifurcations will be also called a {\em local topological bifurcation type} ({\em local smooth bifurcation type}, respectively).

(c) A mapping that assigns a number (or a property) to any parametric family (bifurcation) of integrable systems having a singular point $x^0$ of a given singularity type (e.g., a non-semisimple hyperbolic $1:1$ resonance) is called a {\em local topological invariant} if it assigns the same number (property respectively) to any two locally topologically equivalent bifurcations. Similarly, one defines a {\em local smooth invariant}.
\end{definition}

Later on a function $o\left((x_1^2+x_2^2+y_1^2+y_2^2)^\beta\right)$ 
as $x_1^2+x_2^2+y_1^2+y_2^2\to0$ will be denoted by $o_{2\beta}$.

The main result of the paper is the following two theorems. In the first of them, we mention the reduced Hamilton function $H^\eps|_{\mathcal N_1^s}$ corresponding to the 1-dimenional local orbit $\mathcal O_1$ of the given equilibrium (see Sec.~\ref {sec:near:orbits} for notation).

\begin{theorem} [interrelations between local coefficients] \label {thm:3}
Suppose that 
\begin{equation} \label {eq:1} 
H^\eps = 
X + \varphi^\eps(Y,S) + \psi^\eps_6(S,X,Y,Z) + o_6,
\quad 
F^\eps = S + o_6
\end{equation}
where $\varphi^\eps=\sum_{j=1}^2\varphi^\eps_{2j}$ and $\varphi^\eps_{2j}$ are homogeneous polynomials of degree $j$ in $Y,S$ whose coefficients are functions of $\eps$ such that $\varphi^0$ is of order two (in these variables), $\psi^\eps_6$ is a homogeneous polynomial of degree $3$ in $S,X,Y,Z$ whose coefficients are functions of $\eps$,
\begin{equation} \label {eq:1:} 
\begin{array} {l}
\varphi^\eps(Y,S) = a(\eps)Y + \lambda(\eps)S + A(\eps)Y^2 + B(\eps)SY + O(S^2), \\
\psi^\eps(S,0,Y,0) = A_1(\eps) Y^3 + B_1(\eps) SY^2 + O(S^2),
\end{array}
\end{equation}
$a(0)=0$, $A(0)=A$, $B(0)=B$ $($so, the rank-$0$ singularity of $H^0,F^0$ at the origin is in a non-semisimple hyperbolic $1:1$ resonance, see Definition \ref {def:1}$)$.
Define $b,\ell$ such that $a(\eps)\sim b\eps^\ell$.
Let $\delta(\eps)$ denote the dependence of detuning parameter on $\eps$, see Theorem \ref {thm:1}.

\mbox{$($a$)$} If $A\ne 0$ (thus the bifurcation has a local type $\mathcal {KL}_{1:1}^*$), then $\delta(\eps)\sim K a(\eps)$ where $K>0$ is some real constant, and the value
$(\mbox{sgn\,}{b})^{\ell+1}{\ell}$ coincides with the local smooth invariant from Theorem \ref {thm:1}.
If $\ell=1$ then the reduced Hamiltonian $H^\eps|_{\mathcal N_1^s}$ undergoes the subcritical swallowtail bifurcation $\widetilde{\mathcal W}^-$ \cite[Sec.~2.3]{KL} (given by a universal unfolding of $A_3^-$).

\mbox{$($b$)$} If $A=0$ and there is a rank-one homoclinic orbit at the equilibrium, then $A_1(0)=B^2 > 0$, $a'(0)=0$, $a''(0) = \frac{A'(0)^2}{2B^2}\ge0$.
If, in addition, $a''(0)\ne0$\footnote{Since $a'(0)=0$ and $a''(0)\ge0$, the inequality $a''(0)\ne0$ means that the eigenvalues of the linearized system remain real and pass through each other with non-zero speed when $\eps$ passes through $0$, see Fig.~\ref{fig:1}b.\label {footnote:pass}} or $A'(0)\ne0$ 
$($thus the bifurcation has local type $\mathcal {KL}_{1:1}^{\triangle})$, then $\delta(\eps)\sim\frac{A(\eps)}{2B}$ as $\eps\to0$, and the reduced Hamilton function $H^\eps|_{\mathcal N_1^s}$ undergoes the elliptic reversible umbilic bifurcation $($given by a reversible unfolding
of $D_4^+$ \cite{Hans}$)$. In particular, the reduced Hamiltonian $H^\eps|_{\mathcal N_1^s}$ at $(s,\delta(\eps))\in b$, see Fig.~\ref {fig:4}$c$, takes the same values at two saddle critical points, providing a saddle connection of the locally reduced system.
\end{theorem}

\begin{remark} \label {rem:2}
(a) Theorem \ref {thm:3} assumes neither compactness of the singular fiber $L^{0}=\{H^0=F^0=0\}$, nor uniqueness of a rank-$0$ point in it (in contrast to Theorem \ref {thm:2}). Due to this, it can eventually be applied to bifurcations whose unperturbed singular fiber $L^{0}$ is non-compact or contains more than one rank-$0$ point. Such bifurcations appear, for example, in the Clebsch and Steklov cases (Fig.~\ref {fig:6}). Each of these semi-global bifurcations corresponds to a compact critical fiber containing two rank-$0$ points with non-semisimple $1:1$ hyperbolic resonance. These bifurcations have eventually local types
$\mathcal{KL}_{1:1}$ for the Clebsch case, and
$\mathcal{KL}_{1:1}^\triangle$ for the Steklov case.
Triangle-flipping bifurcation ($\mathcal{KL}_{1:1}^\triangle$) with a non-compact singular fiber may be used for studying similar bifurcations $\mathcal{H}_{1:-1}^\triangle$ in the Steklov case (see Remark \ref {rem:3} below).

(b) Two local saddles mentioned in Theorem \ref {thm:3}~(b) may correspond to the same 1-dimensional orbit (hyperbolic-regular singularity), when the point $(s,\delta(\eps))$ belongs to the region $b$ in Fig.~\ref {fig:4}. This happens for the triangle-flipping bifurcation ($\mathcal{KL}_{1:1}^\triangle$) in the Kovalevskaya top (see Fig.~\ref {fig:5} and \ref {fig:4}), whose invariant manifold $L^{0}=\{H^0=F^0=0\}$ containing the rank-$0$ point at the bifurcation value of the parameter $g=1$ is compact and contains no other rank-$0$ points. 
The corresponding set of hyperbolic critical values is shown in the local bifurcation diagram in the $(g,s,\delta)$-space (see Fig.~\ref {fig:4}a) as its planar face over the region $b$ of the $(s,\delta)$-plane. Traces of this face are the arcs 
joining two points II and IV in Fig.~\ref {fig:5}b,~c.
\end{remark}

\begin{theorem} [local topological and smooth invariants] \label {thm:1}
Suppose that the Hamiltonian system is analytically integrable and admits a rank-$0$ point $O$ with non-semisimple hyperbolic $1:1$ resonance $($Definition \ref {def:1}$)$,
in particular, $a(0) = 0$ in~\eqref {eq:1}, \eqref {eq:1:}. Assume that either

\mbox{$($a$)$} $A(0)=:A\ne 0$ or 

\mbox{$($b$)$} $A=0$ but 
$A'(0) \ne 0$ or 
$a''(0)\ne0$
$($in fact, these two inequalities are equivalent in view of Theorem~$\ref {thm:3}~($b$)$ under the following hypothesis$)$, furthermore there is a rank-$1$ homoclinic orbit at $O$ $($which automatically holds if the singular fiber $L^{0}=\{H^0=F^0=0\}$ is compact and contains no other rank-$0$ points$)$.

Then the pair of functions $H^\eps, F^\eps$ can locally near the point $O$ be reduced, by some $($non-linear, not necessarily symplectic$)$ real-analytic regular local coordinate transformation $($depending on $\eps)$, to the form 
$
(H^\eps,F^\eps) = (h(G^{\delta(\eps)},S,\eps), f(G^{\delta(\eps)},S,\eps))
$
for some real-analytic functions $h(G,S,\eps),f(G,S,\eps)$ and $\delta(\eps)$ such that $h(0,0,0)=f(0,0,0)=\delta(0)=0$, $\frac{\partial(h,f)}{\partial(G,S)}(0,0,0)\ne0$,
where $G^\delta$ is one of the following standard functions:
$$
G^\delta = 
\left\{\begin{array}{ll} 
X+(Y+\delta)Y, & \mbox{$A\ne 0$\;$($Case $($a$)$, a local singularity $\mathcal{KL}_{1:1}$ \cite{KL}$)$}, \\
X+ (Y+\delta)^2 Y + SY, & \mbox{$A=0$\;$($Case $($b$)$, a new singularity $\mathcal{KL}_{1:1}^\triangle)$},
\end{array}
\right.
$$ 
$$
S = p_1q_1 + p_2q_2, \quad X=p_1q_2, \quad Y=p_2q_1, \quad  Z=p_1q_1 - p_2q_2,
$$
$\delta$ is a detuning parameter, which should be replaced with the analytic function $\delta(\eps)$. If $F^\eps=S$ then the $($non-linear, not necessarily symplectic$)$ real-analytic regular local coordinate transformation mentioned above can be chosen to preserve the Hamiltonian vector field $X_S$.

If one considers an asymptotics of the function
$\delta(\eps)\sim b\eps^{\ell}$, $b\in\mathbb R$, $\ell = 1,2,3,\dots$,
then the bifurcation is locally smoothly equivalent to that with $\delta(\eps)=(\sgn b)\eps^{\ell}$.
In Case $($b$)$, one has $b\ne0$, $\ell=1$, and the bifurcation is locally smoothly equivalent to that with $\delta(\eps)=\eps$.
In Case $($a$)$,
the value $\kappa:=(\sgn b)^{\ell+1}\ell \in \{2k-1, \pm 2k,0 \mid k=1,2,\dots\}$ classifies such bifurcations up to local smooth equivalence (notation $\mathcal{KL}_{1:1}^\kappa$);
the bifurcation can be reduced via local topological equivalences 
to one of four Subcases $($having $k=1$$)$ with
$\delta(\eps)=\eps$, 
$\delta_\pm(\eps)=\pm\eps^2$ and
$\delta_0(\eps)=0$
$($denoted by $\mathcal{KL}_{1:1}$, $\mathcal{KL}_{1:1}^{\pm\Sq}$ and
$\mathcal{KL}_{1:1}^0$ respectively, all together denoted by $\mathcal{KL}_{1:1}^*$$)$.
\end{theorem}

We will also prove structural stability of these bifurcations:
\begin{itemize}
\item
Bifurcations $\mathcal{KL}_{1:1}$ with $\delta(\eps)\sim b\eps$, $b\ne0$, are locally structurally stable under real-analytic integrable perturbations \cite{KO22}. This immediately follows from Theorem \ref {thm:1}.

\item
The bifurcation diagram of the reduced Hamiltonian $H^\eps|_{\mathcal N_1^s}$ in the $(H,S,\eps)$-space coincides with the case (b) of the local bifurcation diagram of the momentum map $(H^\eps,S,\eps)$ at $O$ (shown in Fig.~\ref {fig:2} and \ref {fig:4} for Cases (a) and (b)); with the case (a) of the two-dimensional part of $\Sigma$ (i.e., it is a swallowtail surface and $\Sigma$ is the union of it and the analytic continuation of its self-intersection line). This implies the following. If 
all other rank-$0$ points on the same fiber $L^0$ have a non-semisimple hyperbolic $1:1$ resonance, then all these points admit a local presentation given by Theorem~\ref {thm:1} with the same Case ((a) or (b)) and the same value $(\mbox{sgn\,}{b})^{\ell+1}{\ell}$,
and the bifurcation is semi-globally structurally stable (but not locally) under real-analytic integrable perturbations \cite{KO22}.
\end{itemize}

\begin{remark} \label {rem:3}
For a non-semisimple hyperblic $1:1$ resonance \eqref {eq:1}, consider a linear complex change of variables \cite[Sec.~4]{KL} $(x,y)\to(p,q)$
$$
x_1 = \frac1{\sqrt2}(ip_1-p_2), \quad
x_2 = \frac1{\sqrt2}(q_1+iq_2), \quad
y_1 = \frac1{\sqrt2}(q_1-iq_2), \quad
y_2 = \frac1{\sqrt2}(-ip_1-p_2)
$$
and change of time $t = i\tau$. Assuming the new variables $(p,q,\tau)$ being real, we get 
$$
S
= p_1q_2 - p_2q_1, \quad
X
= \frac{p_1^2+p_2^2}2, \quad
Y
= \frac{q_1^2+q_2^2}2, \quad
Z
= i(p_1q_1 + p_2q_2),
$$
so our integrable system \eqref {eq:1}, \eqref {eq:1:} in these variables transforms to
$$
H^\eps = \lambda(\eps) (p_1q_2 - p_2q_1) + \frac{p_1^2+p_2^2}2 + a(\eps)\frac{q_1^2+q_2^2}2 + A(\eps)\frac{(q_1^2+q_2^2)^2}4 + B(\eps)(p_1q_2 - p_2q_1)\frac{q_1^2+q_2^2}2 + 
$$
$$
+ C(\eps)(p_1q_2 - p_2q_1)^2+ A_1(\eps) \frac{(q_1^2+q_2^2)^3}8 + \dots, \quad 
F^\eps = p_1q_2 - p_2q_1 + o_6,
$$
with canonical symplectic structure $-i\Omega = -i(dx_1\wedge dy_1+dx_2\wedge dy_2) = dp_1\wedge dq_1+dp_2\wedge dq_2$.
Suppose that both functions $H^\eps$ and $F^\eps$ are
functions of $S,X,Y,Z$, moreover they are even functions with respect to $Z$ (equivalently, they are functions of $S,X,Y,Z^2$). Then in the new variables our system becomes real (and, of course, remains integrable), with a non-semisimple elliptic $1:-1$ resonance at the origin for $H^0,F^0$ (and the anti-canonical involution $\tau_+$ becomes the complex conjugation). Such bifurcations can be eventually classified according to Cases (a) and (b) of Theorem \ref {thm:1}.
More specifically, the case (a) $A\ne0$, $a'(0)\ne0$ yields a Hamiltonian Hopf bifurcation $\mathcal{H}_{1:-1}^{\sgn A}$ (see Remark \ref {rem:1}), while the case (b) $A=0$, $A'(0)\ne0$ with an additional assumption (see below) yields an elliptic analog $\mathcal{H}_{1:-1}^\triangle$ of the triangle-flipping bifurcation $\mathcal{KL}_{1:1}^\triangle$ (whose bifurcation diagram is obtained from the bifurcation diagram of $\mathcal{KL}_{1:1}^\triangle$, see Fig.~\ref {fig:4}a, by removing its parts lying on one side 
of the plane $\gamma=0$, so it has a triangle only before, or after, the bifurcation). 
The additional assumption mentioned above is the existence of a homoclinic orbit $(p(\tau),q(\tau))$ with $\tau\in i\R$ for the complexified system.
Such a bifurcation ($\mathcal{H}_{1:-1}^\triangle$) eventually appears in the Steklov case (see Fig.~\ref {fig:6}b, bifurcations a $\to$ b and i $\to$ j), and can be studied via the corresponding $\mathcal{KL}_{1:1}^\triangle$ bifurcation (which is constucted via a complex change of variables similar to above). 
Note that the singular fiber for that $\mathcal{KL}_{1:1}^\triangle$ bifurcation is non-compact. This eventual application of the triangle-flipping bifurcation $\mathcal{KL}_{1:1}^\triangle$ prevented us from assuming compactness of the singular fiber in Theorems \ref {thm:3} and \ref {thm:1}.
\end{remark}

\subsection {Semi-global structure of bifurcations}

We want to describe this bifurcation semi-globally, i.e., in a small saturated neighbourhood of the singular fiber $L^{0}=\{H^0=F^0=0\}$, up to topological (or smooth) equivalence.

\begin{definition} \label {def:3}
If in Definition \ref {def:2} (a), $U$ is a saturated neighbourhood of the equilibrium $x^0$, i.e., unvariant under the related Hamiltonian $\mathbb R^2$-action, then the bifurcations will be called {\em semi-globally topologically equivalent}.
If, in addition, the embedding $\Phi^\eps:U\to \widetilde M$ is $C^\infty$-smooth and its restriction to a small neighbourhood of the equilibrium $x^0$ is real-analytic in all variables and parameter, then the bifurcations will be called {\em semi-globally smoothly equivalent}).
Similarly to Definition~\ref {def:2} (c), one defines a {\em semi-global topological invariant} (respectively {\em semi-global smooth invariant}).
\end{definition}

In the following theorem, we will suppose that the singular fiber $L^{0}$ is compact and contains a unique rank-$0$ point $O=x^0$.
Suppose that this point is of a non-semisimple hyperbolic $1:1$ resonance and its local coefficients satisfy the assumption from Theorem \ref {thm:3}, i.e., either (a) $A(0)\ne0$, or (b) $A(0)=0$ (yielding $A_1(0)>0$ by Theorem \ref {thm:3}~(b)).

Locally, the equilibrium $O$ of non-semisimple hyperbolic $1:1$ resonance always admits two incoming ($\mathcal O_1,\mathcal O_4$) and two outgoing ($\mathcal O_2,\mathcal O_3$) local 1-dimensional orbits (see Sec.~\ref {sec:near:orbits}). Therefore, semi-globally, these 4 local orbits should make two loops--homoclinic orbits, each loop must contain a pair of local orbits: one incoming and one outgoing. 
Clearly, there are exactly 2 such pairings between 2 incoming and 2 outgoing orbits (equivalently, two bijective correspondences between the sets of incoming and outgoing orbits). 
Our purpose is to show that semi-global structure of the bifurcation is uniquely defined (up to semi-global topological equivalence) by this bijection. 

As was explained, the singular fiber $L^0$ consists of the rank-$0$ point $O$, two loops formed by confluent rank-$1$ orbits and a number of rank-$2$ orbits of the action.
In fact, as will be stated in the following theorem, the semi-global structure of the singular fiber $L^0$ is a cell complex containing one vertex, two edges and two $2$-faces. 
In order to understand the structure of this complex, we introduce some conventions 
which describe the construction of the complex.
Let $a,b$ denote two oriented homoclinic loops formed by outgoing and ingcoming separatrices under their continuation along the $X_{F^0}$-flow, oriented by the $X_{F^0}$-flow (notice that $X_{H^0} = \lambda(0) X_{F^0}$ on the separatrices $a,b$, in view of~\eqref {eq:Ws}--\eqref {eq:cross}).
If $W$ is a word of length $2n$ in the alphabet $a,b,a^{-1}, b^{-1}$, then as a 2-dimensional cell we choose $2n$-gon $D^2$ with its interior on whose boundary segments we write the letters of this word cyclically in accordance with counter-clockwise orientation. We orient the segments $a,b$ in accordance with the cyclicity and in the opposite directions for $a^{-1}, b^{-1}$. After that we glue the boundary of the $2$-cell to the bouquet of two oriented cycles $a,b$ in accordance with this convention. 
We will denote the described attaching map corresponding to the word $W$ by the same symbol $W\colon \partial D \to a \vee b$, and the result of the attachment by $(a \vee b) \cup_W D^2$.

\begin{theorem} [semi-global topological invariants] \label {thm:2}
Each local smooth bifurcation type $\mathcal{KL}_{1:1}^\kappa$, $\kappa:= (\sgn b)^{\ell+1}\ell$ $($see Theorem~$\ref {thm:1}~(\mbox{a}))$ corresponds to two semi-global smooth bifurcation types $($given by bifurcations in saturated invariant neighborhoods of $O)$ distinguished by the conditions: 

\mbox{$(-)$} homoclinic orbits $a,b$ at the equilibrium $O$ satisfy $a\supset\mathcal O_1\cup\mathcal O_2$ and $b\supset\mathcal O_3\cup\mathcal O_4$,

\mbox{$(+)$} homoclinic orbits $a,b$ at the equilibrium $O$ satisfy $a\supset\mathcal O_1\cup\mathcal O_3$ and $b\supset\mathcal O_2\cup\mathcal O_4$.
\\
For the local $\mathcal{KL}_{1:1}^\triangle$ bifurcation 
$($see Theorem~$\ref {thm:1}~($b$))$, such two semi-global bifurcations are semi-globally smoothly equivalent.

The singular fiber $L^{0}=\{H^0=F^0=0\}$ with its decomposition into orbits is a cell complex 
$L^{0} = (a\vee b) \cup_{W_1} D^2_1 \cup_{W_2} D^2_2$, 
where the 2-cells are attached to the 1-skeleton $(a\vee b)$ by the gluing maps $W_i:\partial D^2_i\to a\vee b$ given by the following words:

$($a$-)$
$W_1=a^2b^{-2}$ and $W_2=W_1^{-1}$ for $\mathcal{KL}_{1:1}$ $($thus $\pi_1(L^0)$ is isomorphic to the fundamental group of the Klein bottle$)$;
$($b$-)$
$W_1=ab^2a^{-1}b^{-2}$ and $W_2=ba^2b^{-1}a^{-2}$ for $\mathcal{KL}_{1:1}^\triangle$;

$($a$+)$
$W_1=aba^{-1}b^{-1}$ and $W_2=W_1^{-1}$ for $\mathcal{KL}_{1:1}$ $($thus $\pi_1(L^0)$ is isomorphic to the fundamental group of the $2$-torus$)$;
$($b$+)$
the inverse words to those in Case $($b$-)$ for $\mathcal{KL}_{1:1}^\triangle$.
\\
Here $a\cong b\cong S^1$ are closures of homoclinic orbits oriented with $X_F$; open two-cells $\Int(D^2_i)$ are rank-$2$ orbits oriented by the pair of Hamiltonian vector fields $X_F$, $\sgn(B)X_H$ $($where $B=B(0)\ne0$ due to Theorem~$\ref {thm:3})$; their boundaries $\partial D^2_i$ are oriented counter-clockwise.
\end{theorem}

We obtain the following topological classifications (local and semi-global) of such bifurcations.
\begin{itemize}
\item
Near the equilibrium $O=x^0$, the bifurcation is topologically equivalent to one of 5 {\em local topological types} determined by 5 local normal forms (with topologically different local bifurcation diagrams): 4 types with $A\ne0$ (denoted by $\mathcal{KL}_{1:1},\mathcal{KL}_{1:1}^{\Sq},\mathcal{KL}_{1:1}^{-\Sq},\mathcal{KL}_{1:1}^0$, all together denoted by $\mathcal{KL}_{1:1}^*$) and one type with $A=0$ (denoted by $\mathcal{KL}_{1:1}^\triangle$) (see Theorem \ref {thm:1}).
\item
For each local topological type, we characterize the behavior of the eigenvalues $\lambda_1^\eps,\lambda_2^\eps$ of the linearized Hamiltonian vector field at the equilibrium $x^\eps$, classifying them as {\em splitting at real}, {\em passing real}, {\em crossing 
at real}, or {\em merging real} when $\eps$ passes through $0$ (see Fig.~\ref {fig:1}). 
\item
Each of the 4 local topological $\mathcal{KL}_{1:1}^*$ bifurcation types corresponds to {\em two semi-global} topological bifurcation types (having no other rank-$0$ points on the same fiber $L^0$) distinguished by the topological conditions ($-$), ($+$) from Theorem \ref {thm:2},
whereas the local topological $\mathcal{KL}_{1:1}^\triangle$ type corresponds to a unique semi-global type.
\item 
One of 4 local topological $\mathcal{KL}_{1:1}^*$ types (and thus 2 of the 8 associated semi-global topological types) yields a {\em locally structurally stable} bifurcation $\mathcal{KL}_{1:1}$ with respect to real-analytic integrable perturbations; the $\mathcal{KL}_{1:1}^\triangle$ bifurcation is {\em semi-globally structurally stable} \cite{KO22}.
\end{itemize}

Thus, we have exactly 9 topologically distinct {\em semi-global bifurcation types} (having only one rank-$0$ point on the singular fiber $L^0$): eight of type $\mathcal{KL}_{1:1}^*$ and one of type $\mathcal{KL}_{1:1}^\triangle$. Three of these yield {\em semi-globally structurally stable} bifurcations: two $\mathcal{KL}_{1:1}$ types and one $\mathcal{KL}_{1:1}^\triangle$ type. Their properties are as follows:
\begin{itemize}
\item
If $A\ne0$ (meaning that two semi-global bifurcation types $\mathcal{KL}_{1:1}(+)$ and $\mathcal{KL}_{1:1}(-)$ correspond to the same local type $\mathcal{KL}_{1:1}$), a pair of real eigenvalues $\lambda_1^\eps,\lambda_2^\eps$ collides and moves into the complex plane. Consequently, the equilibrium changes from a saddle-saddle to a focus-focus type (i.e., the eigenvalues {\em split}, see Fig.~\ref {fig:1}a, similarly to a Hamiltonian Hopf bifurcation).
The local bifurcation diagram in the $(H,F,\eps)$ space is the union of a swallowtail surface and the analytic continuation of its self-intersection line (Fig.~\ref {fig:2}a). 
Such a bifurcation appears, for instance, in the Clebsch case of rigid body dynamics (Fig.~\ref {fig:6}).
\item
If $A=0$ (corresponding to the $\mathcal{KL}_{1:1}^\triangle$ bifurcation type), the equilibrium $x^\eps$ remains of hyperbolic-hyperbolic type for any sufficiently small $\eps\ne0$ (i.e., the eigenvalues $\lambda_1^\eps,\lambda_2^\eps$ {\em pass} through each other with a non-zero speed along the real axis, see Fig.~\ref {fig:1}b).
The local bifurcation diagram in the $(H,F,\eps)$ space has the shape of a ``triangle flip'' (Fig.~\ref {fig:4}a).
This type of bifurcation appears, for example, in the Kovalevskaya top when the parameter (area constant) passes through $g=1$ (Fig.~\ref {fig:5}).
\end{itemize}

The study breaks into three steps. The first is to transform the system near
the equilibrium to the $H_2^0$- and $S$-normal form (Theorems \ref {thm:norm}, \ref {thm:norm:}, Lemma \ref {lem:comp}). Using the normal form, we choose
cross-sections to the incoming parts of homoclinic orbits and to outgoing
ones. This will allow us to investigate the orbit structure of the integrable
unfolding locally (Lemma \ref {lem:L}), and to construct the local bifurcation diagrams and local phase portraits for the case $A\ne0$ (Sec.~\ref {sec:proof:a}).
At the third step we examine the semi-global structure along global parts of homoclinic orbits (Lemmas~\ref {lem:revers}---\ref {lem:D3}) and construct 
the local bifurcation diagram and local phase portraits for the case $A=0$ (Sec.~\ref {sec:BD}).

\section{Local normal form} \label {sec:norm}

The normal form of the degenerate equilibrium $O$ being in non-semisimple hyperbolic $1:1$-resonance was found in \cite{KL}. Here we present a sketch of the proof.
We consider the linear standard symplectic space $(\R^4,\Omega)$ and $H(x,y) = H_2(x,y) + H_3(x,y) + \cdots$, where $H_k$ are homogeneous polynomials in 
$x,y$ of degree $k$.
The proof of the normal form theorem relies on the following lemma.

Consider the space $P_{2\beta}$ of homogeneous polynomials in variables $(x,y)$ of degree $2\beta$ 
commuting with $S$. Recall \cite{KL} that this space coincides with the space of homogeneous polynomials of degree $\beta$ 
in $(S,X,Y,Z)$, where
$$
X = R_1 = p_1q_2, \quad
Y = R_2 = p_2q_1, \quad
Z = p_1q_1 - p_2q_2.
$$
These four functions $S,X,Y,Z$ make up a Hilbert basis of the algebra of polynomials
being in involution with $S$. Their Poisson brackets are the following:
\begin{equation} \label{eq:brackets}
\{S,X\}=\{S,Y\}= \{S,Z\} = 0, \quad 
\{Z,X\}= -2X, \quad 
\{Z,Y\} = 2Y, \quad 
\{X,Y\}= -Z,
\end{equation}
three last
equalities mean that quadratic functions $X,Y,Z$ form the Lie algebra isomorphic to $sl(2,\R)$
with Poisson brackets as the operation. There is an identity (a syzygy) between functions
$S,X,Y,Z$
\begin{equation} \label{eq:syzygy}
4XY = S^2 - Z^2.
\end{equation}

\begin{lemma}\label{lem:complement}
Let $H_2^0 = \lambda S+X$ be the sum of commuting semisimple and nilpotent parts. Then
in $P_{2\beta}$ the subspace of polynomials of the form
$$ 
a_0S^{\beta} + a_1S^{\beta-1}Y + a_2S^{\beta-2}Y^2 + \cdots
+ a_\beta Y^{\beta}
$$
is complementary to the image of the operator $ad_X$ restricted to the space $P_{2\beta}$.  
\end{lemma}

\begin{proof} 
Using the syzygy relation \eqref {eq:syzygy} between the Hilbert generators $S,X,Y,Z$, we can write any polynomial $v \in P_{2\beta}$ as a (unique, see below) linear combination of monomials
\begin{equation} \label {eq:basis}
S^iX^jY^kZ^\ell, \qquad i+j+k+\ell=\beta, \quad \ell\in\{0,1\}.
\end{equation}
More specifically:
$$ 
v =  \sum_{i=0}^\beta \sum_{r=0}^{2(\beta-i)} v_{ir} e_{ir}, \qquad 
e_{ir} := S^i X^{\beta-i- [r/2] - r(\bmod2) }Y^{[r/2]} Z^{r(\bmod2)}, 
\qquad v_{ir} \in \mathbb R
$$
where $r(\bmod2) := 0$ if $r$ is even, $r(\bmod2) := 1$ if $r$ is odd.
For instance,
$$
v = \sum_{i=0}^\beta S^i \left( v_{i0} X^{\beta-i} 
+ v_{i1} X^{\beta-i-1} Z
+ v_{i2} X^{\beta-i-1} Y
+ v_{i3} X^{\beta-i-2} YZ
+\dots
+ v_{i,2(\beta-i)} Y^{\beta-i} \right).
$$
Thus we have a decomposition of $P_{2\beta}$ into the direct sum of odd-dimensional subspaces
$$
P_{2\beta} = \bigoplus\limits_{i=0}^\beta V_i, \quad 
V_i = \langle e_{i0}, e_{i1}, e_{i2}, \dots, e_{i,2(\beta-i)} \rangle, \quad \dim V_i = 2(\beta-i)+1.
$$

Since $H_2^0=\lambda S+X$ is the sum of commuting semisimple and nilpotent parts, we have the decomposition $ad_{H_2^0} = \lambda ad_S + ad_X$ into the sum of commuting semisimple and nilpotent operators. Following \cite{Meer}, denote the nilpotent part $X$ by $N$, and the nilpotent operator $ad_X|_{P_{2\beta}}$ by $\widetilde N$.
Due to the bracket relations \eqref {eq:brackets}, this operator 
takes the form
$$
\widetilde N = ad_X|_{P_{2\beta}} = (- Z\partial_Y + 2X \partial_Z)|_{P_{2\beta}}.
$$
Let us compute the matrix of this operator in our basis \eqref {eq:basis}. We have
$$
\widetilde N (S^iX^jY^kZ^\ell) 
= (- Z\partial_Y + 2X \partial_Z) S^iX^jY^kZ^\ell
= - k S^iX^jY^{k-1}Z^{\ell+1} + 2\ell S^iX^{j+1}Y^kZ^{\ell-1},
$$
now we can replace $Z^2$ (for $\ell=1$) using the syzygy \eqref {eq:syzygy}, and get
$$
\widetilde N (S^iX^jY^kZ^\ell) 
= \left\{ 
\begin{array}{ll}
- k S^iX^jY^{k-1}Z & \mbox{if } \ell=0, \\
(4k+2) S^i X^{j+1} Y^k - k S^{i+2}X^jY^{k-1} & \mbox{if }\ell=1.
\end{array} \right.
$$
Thus 
$$
\widetilde N (e_{ir}) = \left\{ 
\begin{array}{ll}
-\frac r2 e_{i,r-1} , & r \mbox{ is even}, \\
2r e_{i,r-1} - \frac{r-1}2 e_{i+2,r-3}, & r \mbox{ is odd}.
\end{array} \right.
$$
If we look at the leading term, i.e., ignore $e_{i+2,r-3}$ (being from $V_{i+2}$), we get a nilpotent operator on the subspace $V_i$ given by a matrix $A_i$ (of ``Jordan type'') with non-zero entries on the superdiagonal (directly above the main diagonal) and zero entries outside this superdiagonal (like a Jordan matrix with zeros on the main diagonal).
Thus the matrix of the operator $\widetilde N$ 
in our basis $\{e_{ir}\mid 0\le i\le \beta,\ 0\le r\le 2(\beta-i)\}$ 
is block-triangular whose diagonal blocks are ``Jordan-type'' matrices $A_i$ from above:
\begin{equation} \label {eq:matrix}
\widetilde N 
= 
\begin{pmatrix}
A_0 & 0& 0& \dots & 0 \\ 
0 & A_1 & 0& \ddots & \vdots \\ 
* & 0& A_2& \ddots & 0 \\ 
\vdots & \ddots & \ddots & \ddots & 0 \\
* & \dots & *& 0& A_\beta
\end{pmatrix},
\quad 
A_i 
= 
\begin{pmatrix}
0 & 2 & 0 & \dots & 0 \\ 
0 & 0 & -1 & \ddots & \vdots \\ 
0 & 0 & 0 & \ddots & 0 \\ 
\vdots & \ddots & \ddots & \ddots & i-\beta \\
0 & \dots& 0& 0 & 0
\end{pmatrix},
\quad 0\le i\le \beta.
\end{equation}

Clearly, the first basis element $e_{i0}=S^iX^{\beta-i}$ of each subspace $V_i$ commutes with $X$, so it belongs to $\ker\widetilde N$.
This means that the corresponding columns of the matrix $\widetilde N$ are zeros.
In particular, the set of vectors 
\begin{equation} \label {eq:Im}
\{\widetilde N(e_{ir}) \mid  0\le i\le \beta,\ 0\le r\le 2(\beta-i)\} \subset P_{2\beta}
\end{equation}
contains zeros: $\widetilde N(e_{i0})=0$.
Let us show that all other vectors in the set \eqref {eq:Im} are linearly independent, so they can be extended to a basis of $P_{2\beta}$, and we will construct such a basis explicitely.

To this end, we modify the set \eqref {eq:Im} by replacing each vector $\widetilde N(e_{i0})$ with the vector $e_{i,2(\beta-i)}$ (which is the last basis element of $V_i$).
The resulting set of vectors is a basis of $P_{2\beta}$, since the related matrix is obtained from the block-triangular matrix $\widetilde N$ by replacing its diagonal blocks $A_i\to B_i$ as follows: we insert $1$ at the intersection of the first column and the last row of $A_i$ (note that these column and row of $A_i$ are zero), then we get $\det B_i\ne0$ (since $B_i$ has a unique non-zero entry in each column and in each row, like a permutation matrix).

Thus, we proved that the vectors $e_{i,2(\beta-i)}$ ($0\le i\le\beta$) span a subspace complementary to the image of $\widetilde N$ (which is spanned by the set \eqref {eq:Im}). But $e_{i,2(\beta-i)}$ is the last basis vector of the subspace $V_i$, so $e_{i,2(\beta-i)} = S^i Y^{\beta-i}$ ($0\le i\le\beta$), as required. 

It remains to show that the monomials \eqref {eq:basis} form a basis of $P_{2\beta}$. 
Clearly, they span $P_{2\beta}$, so we only need to show their linear independence.
To see this, take the basis 
$
e_{ijk\ell} = S^i X^j Y^k Z^\ell$,
$i+j+k+\ell$,
of the space of abstract homogeneous polynomials in variables $S,X,Y,Z$ of degree $\beta$. A part of this basis (with $\ell\le1$) coincides with 
\eqref {eq:basis}. Let us replace each remaining basis vector $e_{ijk\ell} = S^i X^j Y^k Z^\ell$ (having $\ell\ge2$) with $e_{ijk\ell} + 4 e_{i,j+1,k+1,\ell-2} - e_{i+2,j,k,\ell-2} = S^i X^j Y^k Z^\ell + 4 S^i X^{j+1} Y^{k+1} Z^{\ell-2} - S^{i+2} X^j Y^k Z^{\ell-2}$ (forming an additive set of generators of syzygies, so $P_{2\beta}$ is the quotient of the space $\langle e_{ijk\ell} \rangle$ by its subspace $\langle e_{ijk\ell} + 4 e_{i,j+1,k+1,\ell-2} - e_{i+2,j,k,\ell-2} \mid \ell\ge2 \rangle$). One readily shows that we will get again a basis. Therefore, no linear combination of the first part of the resulting basis (with $\ell\le1$) can be written as a linear combination of the second part (with $\ell\ge2$, syzygies). This means that \eqref {eq:basis} are linearly independent modulo syzygies. 
Passing to the quotient, we conclude that \eqref {eq:basis} is 
a basis of $P_{2\beta}$. Lemma \ref {lem:complement} is proved.
\end{proof}

\begin{remark} 
We also proved that $\ker (ad_X|_{P_{2\beta}})$ (coinciding with the restriction of $(\ker ad_X)\cap (\ker ad_S)$ to the space of polynomials in $(x,y)$ of degree $\le 2\beta$) is spanned by $e_{i0} = S^iX^{\beta-i}$, $0\le i\le \beta$.
Similarly, $\ker (ad_Y|_{P_{2\beta}})$
is spanned by $S^iY^{\beta-i} = e_{i,2(\beta-i)}$, $0\le i\le \beta$. By Lemma \ref {lem:complement}, the latter space is complementary to the image of $ad_X|_{P_{2\beta}}$. Therefore, we proved that $(\ker ad_Y)\cap(\ker ad_S)$ is complementary to the image of $ad_X|_{\ker ad_S}$. 
Therefore, the $H_2^0$- and $S$-normal form of $H^\eps$ must be of the form
$H_2^0+f^\eps$ where $f^\eps\in(\ker ad_Y)\cap(\ker ad_S)$ and $f^0_2=0$, thus $f^\eps$ must be a function in $Y,S$ and $\eps$.
The latter statement is proved in \cite{Chow_Wan} (see also \cite[Theorem 2.23]{Meer}) for 
any semisimple $S$ for non-integrable Hamiltonian systems.
\end{remark}

\begin{theorem} \label {thm:norm}
An analytic Hamiltonian $H = H_2 + h.o.t.$ with a singular point at the origin $O$ being at real non-semisimple the $1:1$-resonance 
by means of formal symplectic transformations close to identity is transformed to the following $H_2$- and $S$-normal form
\begin{equation} \label {norm:res}
H = \lambda S + X + \varphi(Y,S),
\end{equation}
where function $\varphi$ (a formal series in $Y,S$) begins with terms of order two and higher (in these variables). 
If the Hamiltonian is analytically integrable with an additional first integral $F$ and quadratic parts $H_2, F_2$ at $O$ are linearly independent, 
then the symplectic transformation to the normal form can be chosen to be analytic
and bringing the additional first integral $F$ to the form $F=f(H,S)$ for some analytic function $f$ in two variables with $\partial_Sf(0,0)\ne0$.
\end{theorem}

\begin{proof}
Under conditions of the theorem, the Hamiltonian $H$ and the integral $F$ can be transformed by a linear symplectic transformation to the form 
$H = h(S,X,Y,Z) = \lambda S + X + h_1(S,X,Y,Z)$ and $S$ (the Birkhoff normal form or $S$-normal form). This result is due to Ito \cite{Ito,KKN} 
and in a more general form to \cite{Zung}. Another proof of this result follows from \cite{K22}.
In order to get the $H_2$- and $S$-normal form, one needs to calculate for any given order $\beta$ the complementary subspace to the image of $ad_X|_{P_{2\beta}}$.
They constitue the set of homogeneous polynomials described in Lemma \ref{lem:complement}, i.e., the set of those polynomials which commute with $Y$.
This lemma implies (see, for instance, \cite{Meer} for the elliptic $1:-1$-resonance, \cite{Chow_Wan} 
for any semisimple $S$ for nonintegrable Hamiltonian systems) that there is a sequence of symplectic changes of variables 
$\Phi_\beta: (x,y)\mapsto (\tilde x, \tilde y)$ such that $S = \tilde S\circ\Phi_\beta$, and $H = \tilde H_\beta\circ\Phi_\beta,$  $\tilde H_\beta = \lambda S + X + \varphi_\beta(Y,S) + R_\beta$, 
where $R_\beta$ contains terms of order higher than $\beta$.
From here it follows the formal transformation to the normal form \eqref{norm:res}. 
The analytic symplectic transformation to this form also exists but this requires many technical tricks and we omit them here, since the paper is mainly devoted to the geometry.
\end{proof}

Now consider an integrable unfolding of the system with the equilibrium $O$ at the real non-semisimple $1:1$-resonance. Here the situation is more subtle, 
since at $\mu \ne 0$ new resonances are possible, in principle. Indeed, the quadratic parts of $H$ and $F$ can be again transformed to $\lambda S + X + a(\mu)Y$ and $S$. If 
$
a'(0)\ne 0$, then the eigenvalues of the system are $\pm\lambda(\eps)\pm\sqrt{\eps}$, where $\eps = 
a(\mu)$ is the new small parameter. 
Thus, resonance relations look like this 
$$ 
\frac{\sqrt\eps}{\lambda(\eps)} = \frac{m_1+m_2-n_1-n_2}{m_1-m_2-n_1+n_2}.
$$  
Because $\mu(0)=0$, then this equalities can be realized at countably many values of integer vectors $(m_1,m_2,n_1,n_2)$ and norms of these vectors tend to infinity, as 
$\eps \to 0.$ 
Nevertheless, no new resonant monomials can arise in the normal form for $\eps \ne 0$. Let $\eps > 0$ and the integrable system $X_{H^{\eps}}, F^{\eps}$ has at $O$ the equilibrium being a saddle-saddle being nondegenerate since quadratic parts $H^{\eps}, F^{\eps}$ are linearly independent and span a Cartan subalgebra. Hence, 
there are symplectic coordinates $(p_1,p_2,q_1,q_2)$ 
and a family of diffeomorphisms $(H^{\eps}, F^{\eps}) \to (\widetilde H^{\eps}, \widetilde F^{\eps}) = (h(H^{\eps}, F^{\eps}, \eps), f(H^{\eps}, F^{\eps}, \eps))$ in a neighbourhood of the point $(H^0(O), F^0(O))\in\mathbb R^2$
such that $\widetilde H^{\eps}, \widetilde F^{\eps}$ are given by their quadratic parts. In particular, this means that the coefficients at possible resonance monomials are all zero. Thus, the following theorem holds true.

\begin{theorem} \label {thm:norm:}
Let $H^{\eps}, F^{\eps}$ be an analytically integrable unfolding of a critical integrable system at $\eps = 0$ that has rank zero point at $O$ being in the real non-semisimple $1:1$-resonance. Then there is an 
$\eps_0>0$ small enough such that for all $|\eps|\le \eps_0$ the pair $H^{\eps}, F^{\eps}$ can be 
transformed by means of a symplectic transformation (depending on $\eps$) in a neighbourhood of
$O$ to the $H_2^0$- and $S$-normal form:
\begin{equation} \label {eq:norm}
\begin{array} {l} 
H^\eps = \lambda(\eps)S + X + a(\eps)Y + A(\eps)Y^2 + B(\eps)YS + C(\eps)S^2 + \\
+ A_1(\eps)Y^3 + B_1(\eps)Y^2S + C_1(\eps)YS^2 + D_1(\eps)S^3 + g^\eps(Y,S), \qquad
F^{\eps} = f^\eps(H^\eps,S),
\end{array}
\end{equation}
where function $g^\eps$ (depending on variables $Y,S$ and parameter $\eps$) begins with terms of order four and higher (in variables $Y,S$), and $f^\eps$ (depending on variables $H,S$ and parameter $\eps$) is an unfolding of the function $f$ from Theorem \ref {thm:norm}, so $f^0=f$.
\end{theorem}

\subsection {Can we compute coefficients in the local normal form?} \label{sec:comp}

Suppose that the functions $H^\eps,F^\eps$ have been already reduced to the form
\begin{equation} \label {eq:norm:comp}
H^\eps = X+\varphi^\eps(Y,S) + \psi^\eps_{2\beta}(S,X,Y,Z) + o_{2\beta}, \quad
F^\eps=S+o_{2\beta},
\end{equation}
where $\varphi^\varepsilon = \sum_{j=1}^{\beta-1}\varphi^\varepsilon_{2j}$ and $\varphi^\varepsilon_{2j} (S,Y)$ are homogeneous polynomials of degree $j$ in $S,Y$ (i.e., homogeneous polynomials of degree $2j$ in $x,y$), $\psi^\varepsilon_{2\beta} (S,X,Y,Z)$ denotes a homogeneous polynomial of degree $\beta$ in $S,X,Y,Z$. This form of $F^\eps$ can be achieved by means of a symplectic coordinate change $(x,y)\to(\tilde x,\tilde y)=(\tilde x^\eps(x,y),\tilde y^\eps(x,y))$ and a transformation $F^\eps \to F^\eps + g(H^\eps,F^\eps,\eps)$ where $g(h,f,\eps)$ is a polynomial in $h,f$ with coefficients depending on $\eps$, and begins with terms of order $2$ and higher in $h,f$. In fact, this is achieved by means of the Birkhoff transformation $(x,y)\to(\tilde x,\tilde y)=(\tilde x^\eps(x,y),\tilde y^\eps(x,y))$ reducing $H^\eps$ to $S$-normal form up to order $2\beta$ (one can prove that the truncations of $H^\eps$ and $F^\eps$ up to order $2\beta$ w.r.t. the new variables $(\tilde x,\tilde y)$ are in involution with each other.
So, after a transformation $F^\eps \to F^\eps + g(H^\eps,F^\eps,\eps)$, all homogeneous parts of $F^\eps$ of degree $k$ (w.r.t. the new variables $(\tilde x,\tilde y)$), $2 < k \le 2\beta$, vanish. After achieving the form of $F^\eps$ in \eqref {eq:norm:comp}, the form of $H^\eps$ in \eqref {eq:norm:comp} can be achieved by means of a symplectic coordinate change $(\tilde x,\tilde y)\to(\hat x,\hat y)=(\hat x^\eps(\tilde x,\tilde y),\hat y^\eps(\tilde x,\tilde y))$ bringing $H^\eps$ to $H_2^0$- and $S$-normal form up to order $2(\beta-1)$.

Can we compute some coefficients of the normal form \eqref {eq:norm} knowing coefficients of $\varphi^\eps$ (being the $H_2^0$- and $S$-normal form of order $2(\beta-1)$) and $\psi^\eps_{2\beta}$ (that is not reduced to the $H_2^0$- and $S$-normal form, since it depends on all variables $S,X,Y,Z$)?

As is known from theory of normal forms, $X+\varphi^\eps(Y,S)$ is the $H_2^0$- and $S$-normal form of order $2(\beta-1)$. Therefore the question is: which coefficients of the function $\psi^\eps_{2\beta}$ stay the same in the $H_2^0$- and $S$-normal form of order $2\beta$?

\begin{lemma} \label {lem:comp}
Suppose that functions $H^\eps, F^\eps$ are of the form \eqref {eq:norm:comp}. 
Then the $H_2^0$- and $S$-normal form \eqref {eq:norm} of $H^\eps$ has the form
$$ 
H^\eps = X + \varphi^\eps(Y,S) + \psi^\eps_{2\beta}(S,0,Y,0) +
O(Y^{\beta+1}) + O(Y^\beta S) + O(S^2),
$$
i.e., the coefficients of $Y^\beta$ and $Y^{\beta-1}S$ in $\psi^\eps_{2\beta}$ stay the same in the normal form \eqref {eq:norm}. In particular, the coeffecients $a(\eps)$ and $\lambda(\eps)$ (or $A(\eps)$ and $B(\eps)$, or $A_1(\eps)$ and $B_1(\eps)$, respectively) in the desired normal form \eqref {eq:norm} are the same as those in \eqref {eq:norm:comp} with $\beta=1$ (or $\beta=2$ or $\beta=3$, respectively).
\end{lemma}

\begin{proof}
Observe that the coefficients of $Y^\beta$ and $Y^{\beta-1}S$ in the homogeneous polynomial $\psi^\eps_{2\beta}$ have the following properties.

1) Note that the function $H^\eps$ may have different presentations as a function in $S,X,Y,Z$. However its coefficients in front of $Y^j,Y^jS$ are defined unambiguously (for each $j$), since these coefficients are preserved by adding to $H^\eps(S,X,Y,Z)$ any multiple of the syzygy $4XY-S^2+Z^2$ (see \eqref {eq:syzygy}) in the ring of converging power series.

2) By applying any symplectic $S$-preserving transformation of the form $(x,y)\mapsto(x+\xi^\eps_{2\beta}(x,y),y+\eta^\eps_{2\beta}(x,y))$ where $\xi^\eps_{2\beta}(x,y)$ and $\eta^\eps_{2\beta}(x,y)$ are homogeneous polynomials of degree $2\beta$ in $x_1,x_2,y_1,y_2$ (thus they are homogeneous polynomials of degree $\beta$ in $S,X,Y,Z$), the coefficients of $H^\eps$ in front of $Y^\beta,Y^{\beta-1}S$ are preserved, since the rows of the nilpotent matrix $\widetilde N$ in \eqref {eq:matrix} corresponding to the last rows of its diagonal blocks $A_0$ and $A_1$ are zero. 

These observations imply the desired property of the polynomial $\psi^\eps_{2\beta}(S,X,Y,Z)$.
\end{proof}

\subsection {Local smooth classification of bifurcations with $A\ne0$} \label {sec:proof:a}

Using the local normal form \eqref {eq:norm} and the additional first integral $S$, we prove here Theorems
\ref {thm:3}~(a) and 
\ref {thm:1}~(a).

Suppose that $A:=A(0)\ne0$ in \eqref {eq:1}, \eqref {eq:1:}. 
By Lemma \ref {lem:comp}, the coefficients $a(\eps)$, $A(\eps)$, $B(\eps)$, $A_1(\eps)$ are the same as in the normal form \eqref {eq:norm}.
Using \cite{K22} one can show that there exists a first integral having the form $S=x_1y_1+x_2y_2$ in some symplectic coordinates depending on $\eps$.
Therefore, our integrable system satisfies genericity assumptions (A1) and (A2) from \cite[Assumption 2.2]{KL}. 
Therefore, by \cite[Theorem~2.3 and Sec.~2.3]{KL}, the functions $H^\eps,F^\eps$ can be brought to the form 
$$
(H^\eps,F^\eps) = (h(G^{\delta(\eps)},S,\eps), f(G^{\delta(\eps)},S,\eps)), \qquad 
G^\delta = X+Y^2+\delta Y, 
$$
by some (non-linear, not necessarily symplectic) regular local coordinate transformation preserving the Hamiltonian vector field generated by the function $S$.
Here 
$h(G,S,\eps),f(G,S,\eps)$ and $\delta(\eps)$ are some real-analytic functions such that $h(0,0,0)=f(0,0,0)=\delta(0)=0$, $\frac{\partial(h,f)}{\partial(G,S)}(0,0,0)\ne0$.

Consider an asymptotics of the function $a(\eps)\sim b\eps^\ell$ (as in Theorem~\ref {thm:3}~(a)) and of the function $\delta(\eps)\sim b_1\eps^{\ell_1}$ (as in Theorem~ \ref {thm:1}~(a)).
One can check that $\ell=\ell_1$, $\sgn b=\sgn b_1$.

If $\ell$ is even then changing sign of $b$ changes behaviour of eigenvalues of the linearized system (see Fig.~\ref {fig:1}), so they are distinguished by presence of a focus-focus singularity.

Thus $(\sgn b)^{\ell+1}\ell$ is a local smooth invariant.

If $\ell$ is odd, then the transformation $\eps\to-\eps$ changes the sign of $b$.
Replacing $\delta(\eps)$ with $b\eps^{\ell}$ yields locally smoothly equivalent systems (Definition \ref {def:2} (b)), since there is a regular change of parameter $\eps=s(\mu)$ solving $\delta(\eps)=b\mu^{\ell}$.

Therefore the local smooth invariant $(\sgn b)^{\ell+1}\ell$ is complete.

Replacing $\delta(\eps)\sim b\eps^{2k-1}$ with $\eps$ (and getting a
$\mathcal{KL}_{1:1}$ bifurcation) yields locally topologically equivalent systems (Definition \ref {def:2} (a)) via the monotone change of parameter $\delta(\eps)=\mu$.
Similarly, replacing $\delta(\eps)\sim b\eps^{2k}$ with $b\eps^2$ (and getting a
$\mathcal{KL}_{1:1}^{\Sq}$ or $\mathcal{KL}_{1:1}^{-\Sq}$ bifurcation) yields locally topologically equivalent systems (Definition \ref {def:2} (a)), since there is a monotone change of parameter $\eps=s(\mu)$ solving $\delta(\eps)=b\mu^2$.

Therefore the bifurcation can be reduced via local topological equivalences to one of four bifurcations (having $k = 1$) $\mathcal{KL}_{1:1}$, $\mathcal{KL}_{1:1}^{\pm\Sq}$, $\mathcal{KL}_{1:1}^0$.

\begin{figure}[ht!]
\includegraphics[width=1.0\textwidth]{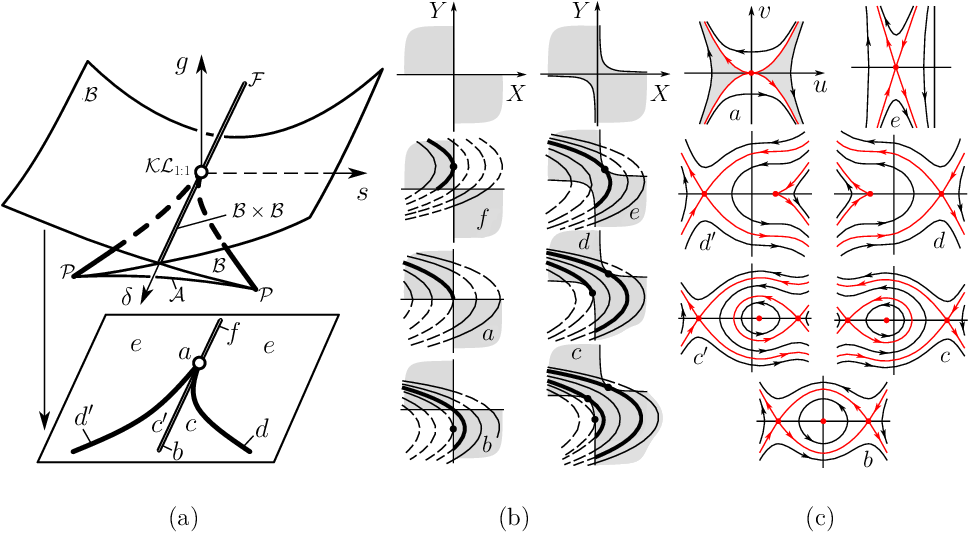}
\caption{The $\mathcal{KL}_{1:1}$ bifurcation:
(a) bifurcation diagram (a swallowtail surface with analytic continuation of its self-intersection line) in the space $(g,s,\delta)$ and caustic in the plane $(s,\delta)$;
local singularity types at the vertex ($\mathcal{KL}_{1:1}$), 
on edges ($\mathcal P$, $\mathcal B\times \mathcal B$ and $\mathcal F$)
and faces ($\mathcal A$ and $\mathcal B$);
(b) projections of the cone or hyperboloid $4XY + Z^2 = s^2$ on the plane $(X,Y)$ with its foliation by level lines of the fully reduced Hamiltonian $G^\delta|_{\{4XY + Z^2 = s^2\}}$ (see Remark~\ref {rem:pp}), depending on the subset $a,b,c,c',\dots,f$ of the plane to which the point $(s,\delta)$ belongs;
(c) phase portraits of the reduced Hamiltonian $G^\delta|_{\mathcal N_1^s}$}
\label{fig:2}
\end{figure}

The local bifurcation diagram $\Sigma$ in the $(h,s,\delta)$-space (Fig.~\ref {fig:2}a) was found in \cite[Sec.~2.3]{KL} in the case of $\ell=1$ (the $\mathcal{KL}_{1:1}$ bifurcation). It has the shape of a swallowtail unified with analytic continuation of its self-intersection line (Fig.~\ref {fig:2}a).

This yields the bifurcation diagram for any other $\delta(\eps)$, being the preimage of $\Sigma$ under the transformation $(h,s,\eps)\mapsto (h,s,\delta(\eps))$ near the origin.
All such bifurcation diagrams are exhausted by four bifurcation diagrams of the four bifurcations $\mathcal{KL}_{1:1}$, $\mathcal{KL}_{1:1}^{\pm\Sq}$, $\mathcal{KL}_{1:1}^0$.

This proves Theorems \ref {thm:3}~(a) and~\ref {thm:1}~(a).

Phase portraits of the fully reduced system (see Fig.~\ref {fig:2}b and Remark~\ref {rem:pp}), bifurcation diagram $\Sigma_1$ and phase portraits of the reduced system for $a(\eps)\sim b\eps$, $b\ne0$ (Fig.~\ref {fig:2}c) were also found in \cite[Sec.~2.3]{KL}. It is interesting to compare these portraits.

The reduced Hamiltonian $H^\eps|_{\mathcal N_1^s}$ for $a(\eps)\sim b\eps$, $b\ne0$, undergoes the subcritical swallowtail bifurcation $\mathcal W^-$ \cite{AKKO} given by a universal unfolding of the singularity $A_3$. Its bifurcation diagram $\Sigma_1$ has the shape of swallowtail, so $\Sigma$ is the union of the swallowtail $\Sigma_1$ and the analytic continuation of its self-intersection line.

\begin{remark} \label {rem:pp}
The phase space of the fully reduced system is defined by the equation $F=s^2$, where $F:=4XY+Z^2$, in the space $\mathbb R^3$ with coordinates $(X,Y,Z)$; this is either the cone $4XY + Z^2 = 0$ or the one-sheet hyperboloid $4XY + Z^2 = s^2 > 0$, whose projections on the plane $(X,Y)$ are the union of the second and fourth quadrants or the region between the branches of the hyperbola $4XY = s^2$ that contains the second and fourth quadrants (i.e., the region $4XY \le s^2$; see the upper part of Fig.~\ref {fig:2}b).
Following \cite[Sec.~2.3]{KL}, we fix the level of the fully reduced Hamiltonian $G^\delta|_{\{F=s^2\}} = g$.
Fixing $s$ and $\delta$ and varying $g$, we obtain a foliation of the surface $F=s^2$ by curves (trajectories of the fully reduced system). The foliation on the surface $F=s^2$ (i.e., the local phase portrait of the fully reduced system) is easy to reconstruct from the foliation of its projection on the plane $(X,Y)$ by the parabolas $X = g - Y^2 - \delta Y$ (see Fig.~\ref {fig:2}b). To this end, take two copies of the gray region with its foliation and glue them together along their common boundary (since the surface $F=s^2$ is the graph of the two-valued function $Z = \pm \sqrt{s^2-4XY}$, the two copies of the projection correspond to the two signs $\pm$, and the gluing line corresponds to the equality $Z = 0$ on the boundary of the projection).
\end{remark}

\subsection{Locally existing anti-canonical involutions near the equilibrium with non-semisimple hyperbolic $1:1$ resonance} \label {sec:invol}

Using the normal form \eqref {eq:norm},
we see that both functions $H^\eps$ and $F^\eps$ are functions in $S,X,Y$ only, so they do not depend on $Z$. In particular, they are even with respect to $Z$.

This local property of the momentum map yields its invariance (in the above coordinates) under the following pair of commuting anti-canonical involutions:
\begin{equation} \label {eq:tau}
\tau^\eps_\pm 
(x_1, x_2, y_1, y_2) = \pm (y_2, y_1, x_2, x_1).
\end{equation}
To see this, let us check how these involutions transform the Hilbert polynomials $S,X,Y,Z$:
$$
(S,X,Y,Z) \circ \tau_\pm = (S,X,Y,-Z).
$$
Hence, these involutions preserve any function of $S,X,Y,Z$ that is even with respect to the variable $Z$.

This means that the system is {\em reversible} with respect to any of the anti-canonical involutions $\tau_\pm$. 
Note that these involutions are local, i.e., they are defined in a small neighbourhood of the equilibrium $O$.

Now we can check how these commuting involutions act on the 1-dimensional orbits $\mathcal O_1,\dots,\mathcal O_4$ (forming the ``cross'' \eqref {eq:cross}, see below): exactly as it is stated in Sec.~\ref {sec:lin:orbits}.

\begin{remark} \label {rem:invol}
For higher order hyperbolic resonances \cite{KL} (with $(m+n)d\ge3$ and $\ne 4$ for simplicity), we can apply similar arguments to show the existence of two local anti-canonical involutions. More specifically, consider a bifurcation through a (semisimple) hyperbolic $m:n$ resonance, $0<m<n$, $\gcd(m,n)=1$ (for example, $\mathcal{KL}_{m:n}$ or $\mathcal{KL}_{m:n}^{\ell_1/d_1,\ell_2/d_2}$ with twisting, $\ell_i/d_i := (1-\eta_i)/4 \in \{0,1/2\}$, $\eta_1,\eta_2\in\{1,-1\}$, see \cite{KL}). Such bifurcation is given by two functions $H^\eps,F^\eps$ 
depending on $\eps$ and four polynomials
$$
B_1=p_1q_1, \quad B_2=p_2q_2, \quad
R_1=p_1^{nd}q_2^{md}, \quad
R_2=p_2^{md}q_1^{nd}
$$
which are Hilbert generators of the algebra of $\widehat\Psi$-invariant polynomials Poisson commuting with $S=mB_1+nB_2$ (the Birkhoff quadratic polynomials $B_1,B_2$ and resonans homogeneous polynomials $R_1,R_2$ of degree $(m+n)d\ge3$ called {\em resonance order}) \cite{KL}. Here
$d$ is {\em twisting order} defined by $d=2$ if $\eta_1^n\eta_2^m=-1$, $d=1$ otherwise. 
The functions $H^\eps,F^\eps$ can be brought (by means of a symplectic transformation depending on $\eps$) to a normal form 
$$
H^\eps = \lambda(\eps)S + \sigma(\eps) R + \varphi^\eps(S,Z,R),\qquad 
F^\eps = f^\eps(S,H^\eps)
$$ 
\cite[(2.12)]{KL}, provided that the origin is a degenerate rank-0 point satisfying some genericity assumption (A1) from \cite{KL}, where
$Z=mB_1-nB_2$,
$R=\frac12(R_1+\eta R_2)$,
$\widehat R=\frac12(R_1-\eta R_2)$, $\eta=\pm1$. 
In particular, $H^\eps,F^\eps$ are functions in $S,Z,R,\eps$ only. If we write 
$\eta=\zeta_1^n\zeta_2^m$ for some $\zeta_1,\zeta_2\in\{-1,1\}$ (which is always possible, since $m$ and $n$ are coprime, so one of them is odd), then the local involution $\tau_+$ defined by
$$
\tau_+(p_1,p_2,q_1,q_2) = (\zeta_1q_1,\zeta_2 q_2,\zeta_1p_1,\zeta_2 p_2)
$$
is anti-canonical, preserves $S,Z$ and transforms 
$(R_1,R_2)\to \eta (R_2,R_1)$, so 
$(R,\widehat R) \to (R,-\widehat R)$, so it preserves $S,Z,R$.
One easily shows that there are exactly two such involutions, denoted by $\tau_+$ and $\tau_-$, they commute, and their composition is
$$
\tau_+\circ\tau_-(p_1,p_2,q_1,q_2)=((-1)^mp_1,(-1)^np_2,(-1)^mq_1,(-1)^nq_2).
$$
Therefore, locally the system is always reversible with respect to any of these involutions $\tau_\pm$.
Since the involutions $\tau_\pm$ are anti-canonical, they transform all stable 1-dimensional orbits at $O$ (which always exist for 
$\mathcal{KL}_{m:n}^{\ell_1/d_1,\ell_2/d_2}$, see Remark \ref {rem:orbits} below) to unstable ones, and vice versa.
\end{remark}

\subsection{One-dimensional local orbits and local structure of the singular fiber near them}
\label {sec:near:orbits}

Using the local normal form \eqref {eq:norm}
and the additional first integral $S$, let us find
action orbits of rank 1 and 2 in a neighborhood of the rank 0 point $O$ at $\eps=0$.
Since $S=0$, we can modify 
\begin{equation} \label {eq:unpert}
H_1 = X + \varphi(Y,0) = X + AY^2 + A_1Y^3 + O(Y^4) = X + \varphi_0(Y), \quad \varphi_0(Y)\sim \alpha Y^k
\end{equation}
for some $\alpha\in\R$ and $k\ge2$.

The common level set 
$$
L^0 = \{H_1=0, S=0\}
$$
(the singular fiber) contains the subset given by $S=X=Y=Z=0$, which coincides with $(x_1^2+x_2^2)(y_1^2+y_2^2)=0$. Thus, in the level $L^0$ locally near the point $O$, two pieces of two Lagrangian planes 
\begin{equation} \label {eq:W}
W^u=\{x_1=x_2=0\}, \qquad W^s=\{y_1=y_2=0\}
\end{equation}
exist (local unstable and stable manifolds of the equilibrium $O$ for the vector field $ad_S$, see below).

The Hamiltonian vector fields generated by $S,X,Y,H_1$ are
$$
ad_S = \sum_{i=1,2} (y_i\partial_{y_i} - x_i\partial_{x_i}), \
ad_X =  y_2\partial_{y_1} - x_1\partial_{x_2}, \
ad_Y =  y_1\partial_{y_2} - x_2\partial_{x_1}, \
ad_{H_1} = ad_X + \varphi_0'(Y) ad_Y.
$$

On the planes $W^s$ and $W^u$ (see \eqref {eq:W}), we have $\varphi_0'(Y)=0$, hence $ad_{H_1}=ad_X$ on each plane. This yields the pair of commuting vector fields on the plane $W^s$
\begin{equation} \label {eq:Ws}
ad_S |_{W^s} = - (x_1\partial_{x_1} + x_2\partial_{x_2}), \quad
ad_{H_1}|_{W^s} = ad_X|_{W^s} = - x_1\partial_{x_2},
\end{equation} 
so the orbits of $ad_S|_{W^s}$ are rays directed towards the origin $O$ (so, this plane is a local stable manifold of $O$ for $ad_S$), 
while the orbits of $ad_{H_1}|_{W^s}$ are lines parallel to the $x_2$-axis with the same direction in the half-plane $x_1<0$ and with the opposite direction in the other half-plane.
Similarly, on the plane $W^u$
\begin{equation} \label {eq:Wu}
ad_S |_{W^u} = y_1\partial_{y_1} + y_2\partial_{y_2} , \quad
ad_{H_1}|_{W^u} = ad_X|_{W^u} = y_2\partial_{y_1} ,
\end{equation}
so the orbits of $ad_S|_{W^u}$ are rays directed outwards the origin  (so, this plane is a local unstable manifold of $O$ for $ad_S$), 
while the orbits of $ad_{H_1}|_{W^u}$ are lines parallel to the $y_1$-axis with the same direction in the half-plane $y_2>0$ and with the opposite direction in the other half-plane.

Thus, the singular points (at which $dH_1$ and $dS$ are linearly dependent) in these planes $W^s,W^u$ (see \eqref {eq:W}) 
form the ``cross'' 
\begin{equation} \label {eq:cross}
\{x_1=y_2=x_2y_1=0\} = \{O\}\cup \mathcal O_1\cup\dots\cup\mathcal O_4
\end{equation}
made up of two segments of the local 1-dimensional orbits $\mathcal O_j$ 
lying on $x_2$-axis (two incoming local orbits $\mathcal O_1,\mathcal O_4$ at $O$, as in Sec.~\ref {sec:lin:orbits}) and $y_1$-axis (two outgoing local orbits $\mathcal O_2,\mathcal O_3$ at $O$, as in Sec.~\ref {sec:lin:orbits}).
The complement of this ``cross'' in the union of these planes consists of four half-planes $W^u_\pm, W^s_\pm$,
\begin{equation} \label {eq:WW}
W^u_\eta := W^u\cap\{\eta y_2>0\}, \quad
W^s_\eta := W^s \cap\{\eta x_1>0\}, \qquad \eta=\pm1,
\end{equation}
which are 2-dimensional local orbits near $O$.

But these two planes $W^s,W^u$ (see \eqref {eq:W}) do not exhaust the level set $L^0$.

\begin{lemma} \label {lem:L}
Suppose that $\varphi_0(Y)\not\equiv0$ in \eqref {eq:unpert} (thus $\alpha\ne0$). Then the set of singular points in the common level set $L^0$ coincides with the ``cross'' \eqref {eq:cross}. Thus, all points of the set 
$$
L_1 := U\cap L^0\setminus (W^s \cup W^u)
$$
belong to two-dimensional action orbits (where $U$ is a small neighbourhood of $O$). This set is parametrized by $(x_2,y_1)$ as
\begin{equation} \label {eq:X}
x_1 = \pm \sqrt{\frac{\varphi_0(Y)}{Y}} x_2, \quad
y_2 = \mp \sqrt{\frac{\varphi_0(Y)}{Y}} y_1, \qquad Y=x_2y_1,
\end{equation}
whenever $Y\ne0$ (or, equivalently, $Z\ne0$), $Y\varphi_0(Y)=(Z/2)^2>0$, $\pm = \sgn(YZ)$. The Hamiltonian vector fields $ad_S|_{L_1}, ad_{H_1}|_{L_1}$ have the form
\begin{equation} \label {eq:L0}
Pr_* (ad_S|_{L_1}) = y_1\partial_{y_1} - x_2\partial_{x_2}, \quad
Pr_* (ad_{H_1}|_{L_1})
= \mp \sqrt{\frac{\varphi_0(Y)}Y} (y_1 \partial_{y_1} + x_2\partial_{x_2})
\end{equation}
where $\pm = \sgn(YZ)$, and $Pr$ denotes the projection to the plane $(x_2,y_1)$.
\end{lemma}

\begin{proof}
By the syzygy relation \eqref {eq:syzygy} we have $4XY = - Z^2$.
Let us express all variables in terms of $x_2,y_1$ (and $Y=x_2y_1$) on the common level set $
L^0$:
\begin{equation} \label {eq:Z}
X = -\varphi_0(Y), 
\quad
Z^2 = - 4XY = 4Y\varphi_0(Y) \ge 0, 
\quad
2x_1y_1 = Z = \pm 2 \sqrt{Y\varphi_0(Y)}.
\end{equation}
Thus the remaining subset $L_1:=L^0\setminus(W^s\cup W^u)$ of the common level set $L^0$ can be written as 
\begin{equation} \label {eq:LY}
L_1 = L^0\cap \{Y\ne0,\ Y\varphi_0(Y)\ge0 \}.
\end{equation}
Using $X=x_1y_2$, $Y=x_2y_1$ and $Z=2x_1y_1$, we get 
$$
- \frac{x_1}{x_2} = \frac{y_2}{y_1} = 2\frac XZ = \mp \sqrt{\frac{\varphi_0(Y)}{Y}}, 
$$
whenever $Y=x_2y_1\ne0$ (which is equivalent to $Z\ne0$, due to \eqref {eq:Z} and 
$\varphi_0\not\equiv0$), yielding \eqref {eq:X}.

Since the projection of the vector fields $\partial_{y_2}$, $\partial_{x_1}$ and $ad_Y$ to the $(x_2,y_1)$-plane is zero, they will not contribute to 
$Pr_* (ad_S |_{L_1})$ and
$Pr_* (ad_{H_1}|_{L_1})$. 
The level $L^0$ is an invariant set, so
we get the pair of commuting vector fields on $L_1$ given by \eqref {eq:L0}.

Thus the orbits of $Pr_*(ad_{H_1}|_{L_1})$ are rays directed towards or outwards the origin (depending on whether $YZ>0$ or $YZ<0$), while the vector field $ad_S|_{L_1}$ has a saddle behaviour. 
Hence, these vector fields are linearly independent on $L_1$.
\end{proof}

Depending on the parity of $k$ and the sign of $\alpha$, we obtain four cases.

{\em Case 1:} 
$k$ is odd (i.e., $Y\varphi_0(Y)$ is an even function) and $\alpha>0$ (so $Y\varphi_0(Y)\ge0$, which means that $Z$ in \eqref {eq:Z} is real for any $Y$). 
Then the set $L_1$ consists of four parts distinguished by the signs of $Y=x_2y_1$ and $Z = 2x_1y_1$:
\begin{equation} \label {eq:LL:odd}
L_1^{\eta_1,\eta_2} = L_1\cap \{ \eta_1 Y>0,\ \eta_2 Z>0 \}, \qquad \eta_1,\eta_2\in\{\pm1\},
\end{equation}
where each $L_1^{\eta_1,\eta_2}$ consists of two 2-dimensional local orbits near $O$, which can be obtained from each other by the local symplectic involution $\tau_+\circ\tau_-$ of the system.

{\em Case 2:} 
$k$ is odd (i.e., $Y\varphi_0(Y)$ is an even function) and $\alpha<0$ (so $Y\varphi_0(Y)\le0$, which means that $Z$ in \eqref {eq:Z} is real only for $Y=0$). Hence, $L_1$ is empty.

{\em Case 3:} 
$k$ is even (i.e., $Y\varphi_0(Y)$ is an odd function) and $\alpha>0$. Then $Z$ in \eqref {eq:Z} is real only for $Y>0$.
Thus the set $L_1$ consists of two parts distinguished by the sign of $Z = 2x_1y_1$:
\begin{equation} \label {eq:LL:even}
L_1^\eta = L_1\cap \{ \eta Z>0 \}, \qquad \eta = \pm1,
\end{equation}
where each $L_1^\eta$ consists of two 2-dimensional local orbits near $O$, which can be obtained from each other by the local symplectic involution $\tau_+\circ\tau_-$ of the system.

{\em Case 4:} 
$k$ is even (i.e., $Y\varphi_0(Y)$ is an odd function) and $\alpha<0$. 
The transformation $(X,Y)\to-(X,Y)$ or $(x_1,y_1)\to-(x_1,y_1)$ changes the signs of $\alpha$ and $H_1$; i.e., we get Case 3.
Lemma is proved.

Thus, by Lemma \ref {lem:L}, four rays $\mathcal O_1,\dots,\mathcal O_4$ in the ``cross'' \eqref {eq:cross} 
are two stable and two unstable 1-dimensional local orbits at $O$ for the vector field $ad_S$.
Furthermore, near each 1-dimensional local orbit $\mathcal O_i$ ($i=1,2,3,4$), we have the following 2-dimensional local orbits in $L^0$: two half-planes $W^s_\pm$ or $W^u_\pm$ (see \eqref {eq:WW}), and either four 2-dimensional local orbits $L_1^{\pm,\pm}$ (if $k$ is odd and $\alpha>0$) or two 2-dimensional local orbits $L_1^{\pm}$ (if $k$ is even), see \eqref {eq:LL:odd}, \eqref {eq:LL:even}.

\begin{remark} \label {rem:orbits}
One can similarly describe stable and unstable 1-dimensional orbits at $O$ for higher order hyperbolic resonances from Remark \ref {rem:invol}, as well as the action of the anti-canonical involutions $\tau_\pm$ on them. In fact, using 
normal form (see Remark \ref {rem:invol}), we can write $H^\eps=\lambda(\eps)S + H_*^\eps+h.o.t.$, where $H_*^\eps$ is the truncated Hamiltonian.

(a) For resonance order $(m+n)d=3$ (i.e., hyperbolic $m:n=1:2$ resonance with $d=1$), we have $H_*^0=R$. There are two invariant under the flow of $\lambda S+R$ Lagrangian planes 
$p_1=p_2=0$ (with the dynamics $\dot q_2=2\lambda q_2+\frac\eta2 q_1^2$, $\dot q_1=\lambda q_1$) and 
$q_1=q_2=0$ (with the dynamics $\dot p_2=-2\lambda p_2-\frac12 p_1^2$, $\dot p_1=-\lambda p_1$). 
In the first plane, we have the unstable 1-dimensional manifold $q_1=p_1=p_2=0$ (the $q_2$ axis consisting of two outgoing orbits $\mathcal O_2,\mathcal O_3$), whereas 
in the second plane, we have the stable 1-dimensional manifold $p_1=q_1=q_2=0$ (the $p_2$ axis consisting of two incoming orbits $\mathcal O_1,\mathcal O_4$). 
All four orbits are invariant under the flows generated by $H^0_*,S$.
They lie in the symplectic plane $p_1=q_1=0$ which is unmoved by the canonical involution $\tau_+\circ\tau_-$, furthermore each $\tau_\pm$ switches
$\mathcal O_1 \longleftrightarrow\mathcal O_2$ and 
$\mathcal O_3 \longleftrightarrow\mathcal O_4$. 

(b) If resonance order $(m+n)d>4$, then $H_*^0=R + aZ^2$ with leading term $aZ^2$ if $a\ne0$.
So, we have (if we ignore $R$ and higher order terms for the moment) two invariant symplectic planes $p_1=q_1=0$ and $p_2=q_2=0$ (and they remain invariant with the same dynamics when taking $R$ into account, except for the case of $m:n=1:n$ with $d=1$, which will be considered in (c)). 
Since we have saddle dynamics in both planes, all $4$ coordinate axes are stable and/or unstable 1-dimensional manifolds, forming 4 stable and 4 unstable orbits.
The action of the involutions $\tau_\pm$ on them depends on the pair of signs $(-1)^m,(-1)^n$ only.

(c) The remaining case ($1:n$ with $d=1$) is similar to the case of 
$1:2$ resonance with $d=1$, see (a) from above. So, we have 2 stable and 2 unstable orbits $\mathcal O_1,\dots,\mathcal O_4$ as those in (a), with the same action of the involutions $\tau_\pm$ on them.
\end{remark}

\subsection {Reduced systems for the local 1-dimensional orbits} \label {sec:reduc}

Let us investigate the structure of the common level set $L^0$ near the ``cross'' \eqref {eq:cross}. To that end, we perform a local symplectic reduction with respect to the local Hamiltonian action generated by the function $S$. More specifically, we choose four local $3$-dimensional cross-sections (denoted by $\mathcal N_1,\dots,\mathcal N_4$): 
$x_2 = \pm d$, $y_1 =\pm d$, with $d > 0$ small enough (we equip each cross-section with the index of the corresponding local one-dimensional orbit $\mathcal O_i$, so 
$\mathcal O_i\cap\mathcal N_i\ne\varnothing$).
The intersection of the cross-section $\mathcal N_i$ with the level set $\{S=s\}$ is a 
symplectic 2-disk
$$
\mathcal N_i^s := \mathcal N_i\cap\{S=s\}
$$
with coordinates $(x_1,y_1)$ or $(x_2,y_2)$ (in dependence on $i=1,\dots,4$). On this 2-disk, we have a reduced one-degree-of-freedom Hamiltonian system given by the reduced Hamilton function $H^\eps|_{\mathcal N_i^s}$.
We want to study its level curves $H^\eps|_{\mathcal N_i^s}=h$, especially the singular level curve (with $h=s=\eps=0$).

The intersection of the set $H^0=0$ at $\eps=0$ with the 2-disk $\mathcal N_1^0 = \{x_2 = d,\ S=0\}$ is given in coordinates $(x_1,y_1)$, taking into accout $x_2=d$, $y_2 = -x_1y_1/d$, as follows:
\begin{equation} \label {eq:fiber}
y_1(-x_1^2 + Ad^3y_1 + A_1d^4y_1^2 +\cdots)=0.
\end{equation}
So, if $A>0$ then in symplectic coordinates $(x_1,y_1)$ on the level $S=0$ on the cross-section (i.e., on the symplectic 2-disk $\mathcal N_1^0$) one gets two segments $y_1=0$ (the trace of the stable
two-dimensional manifold $W^s$ of the equilibrium $O$) and $y_1 = x_1^2/Ad^3 + O(x_1^3)$ (the traces of 1-dimensional orbit $\mathcal O_1$ at $x_1=0$ and two
2-dimensional orbits $L_1^-$ with $x_1<0$ and $L_1^+$ with $x_1>0$, see \eqref {eq:LL:even}).
Each of these segments is divided by the origin (which is the equilibrium of the reduced system) into two half-segments, which are separatrices for the reduced system (and traces of local 2-dimensional orbits of the original system). These four separatrices are attached to the origin in the following cyclic order (counter-clockwise):
\begin{equation} \label {eq:star:1}
L_1^+,\quad 
L_1^-,\quad
W^s_-,\quad
W^s_+,
\end{equation}
where the corresponding 2-dimensional local orbits are listed (see \eqref {eq:WW} and \eqref {eq:LL:even}).

If $A=0$ and $A_1>0$ then the equation \eqref {eq:fiber} gives the line $y_1=0$ (the trace of the stable two-dimensional manifold $W^s$) and two regular curves $x_1=\pm y_1\sqrt{A_1}d^2 + O(y_1^2)$ (the traces of 1-dimensional orbit $\mathcal O_1$ and four 2-dimensional orbits $L_1^{\sgn(x_2y_1),\sgn(x_1y_1)}$, see \eqref {eq:LL:odd}). Thus, six separatrices are attached to the origin in the following cyclic order (counter-clockwise):
\begin{equation} \label {eq:star:1:triag}
L_1^{+,+},\quad 
L_1^{+,-},\quad
W^s_-,\quad
L_1^{-,+},\quad 
L_1^{-,-},\quad
W^s_+.
\end{equation}

If $\widehat{\mathcal N}_i\subset \mathcal N_i$ is a neighbourhood of the point $\mathcal O_i\cap \mathcal N_i$ in the cross-section $\mathcal N_i$, consider the smaller 2-disk
\begin{equation} \label {eq:cross:}
\widehat{\mathcal N}_i^s := \widehat{\mathcal N}_i\cap \{S=s\}
\end{equation}
in the 2-disk $\mathcal N_i^s$ ($i=1,2,3,4$).

\section {Studying reversibility of the reduced system corresponding to a homoclinic orbit}

In order to understand how two-dimensional local orbits (in the singular fiber $L^0$) 
near four cross-sections are connected when passing 
outside of a neighborhood of the singular point $O$, we use solutions of the Hamiltonian system $X_S$ lying on the level $S=0$. 

Using the normal form \eqref {eq:norm}, write it as
$$
H^\eps = X + \varphi^\eps(Y,S) 
= \lambda(\eps)S + X + a(\eps)Y + A(\eps) Y^2 + B(\eps)SY + C(\eps)S^2 + A_1(\eps) Y^3 + \dots.
$$

Suppose that there exists a homoclinic orbit $\mathcal O$ at the point $O$, so it contains a stable local orbit ($\mathcal O_1$ or $\mathcal O_4$) and an unstable local orbit ($\mathcal O_2$ or $\mathcal O_3$). Two cases are possible.

{\it Case 1:} the homoclinic orbit starts at $\mathcal O_2$ and terminates at $\mathcal O_1$ (or it starts at $\mathcal O_3$ and terminates at $\mathcal O_4$, which differs by $\tau_+\circ\tau_-$-symmetry).

We have two cross-sections $\mathcal N_1$ and $\mathcal N_2$ intersecting this homoclinic orbit $\mathcal O$. Consider the reduced Hamiltonians $H^\eps|_{\mathcal N_i^s}$ on the symplectic 2-disks $\mathcal N_i^s$ ($i=1,2$) in these cross-sections (see Sec.~\ref {sec:reduc}).

\begin{lemma} \label {lem:revers}
Suppose that there is a homoclinic 1-dimensional orbit containing the incoming local orbit $\mathcal O_1$ and outgoing local orbit $\mathcal O_2$. Then the reduced Hamiltonian $H^\eps|_{\widehat{\mathcal N}_1^s}$ corresponding to the local orbit $\mathcal O_1$ is invariant under some anti-canonical self-map $\Phi^{s,\eps}:\widehat{\mathcal N}_1^s \to \mathcal N_1^s$, which is defined on a smaller 2-disk \eqref {eq:cross:}
(for some neighbourhood $\widehat{\mathcal N}_1\subset \mathcal N_1$ of the point $\mathcal O_1\cap \mathcal N_1$ in $\mathcal N_1$), smoothly depends on $s,\eps$ and 
leaves the point $\mathcal O_1\cap \mathcal N_1$ fixed at $s=\eps=0$.

Conversely, if the reduced Hamiltonian $H^\eps|_{\widehat{\mathcal N}_1^s}$ is invariant under some anti-canonical self-map $\Phi^{s,\eps}:\widehat{\mathcal N}_1^s \to \mathcal N_1^s$, then there exist a neighbourhood $U$ of $O$, an integrable system $(\widetilde M,\widetilde \Omega,\widetilde H^\eps,\widetilde F^\eps)$ and a symplectic embedding $j^\eps:U\to\widetilde M$ (depending on $\eps$ close to $0$) such that there is a homoclinic orbit containing the local orbits $j^0(\mathcal O_1\cap U)$ and $j^0(\mathcal O_2\cap U)$.
\end{lemma}

\begin{proof}
1) Since the cross-sections $\mathcal N_1$ and $\mathcal N_2$ are joined by a segment of the orbit $\mathcal O$ between them, we can consider the Poincar\'e map 
\begin{equation} \label {eq:Poincare}
\Psi^{s,\eps}:\widehat{\mathcal N}_2^s \to \mathcal N_1^s
\end{equation}
(depending on two parameters $s,\eps$) sending every point $x\in \widehat{\mathcal N}_2^s$ to the first intersection point of the trajectory starting at $x$ with $\mathcal N_1^s$.
The Poincar\'e map $\Psi^{s,\eps}$ is a symplectomorphism preserving the functions $H^\eps,S$. Hence it is well-defined and transforms $H^\eps|_{\mathcal N_1^s}$ to $H^\eps|_{\mathcal N_2^s}$.

Recall (see Sec.~\ref {sec:invol}) that the system is reversible with respect to the anti-canonical (locally existing) involution $\tau_+(x_1,x_2,y_1,y_2)=(y_2,y_1,x_2,x_1)$, and this involution switches the local orbits $\mathcal O_1$ and $\mathcal O_2$.
So, this anti-canonical involution transforms the cross-section $\mathcal N_2$ back to the cross-section $\mathcal N_1$ and vice versa (see Sec.~\ref {sec:invol}).
By composing $\tau_+$ with $\Psi^{s,\eps}$ and choosing a smaller cross-section $\widehat{\mathcal N}_1\subset\mathcal N_1$, we get the anti-canonical self-map 
$$
\Phi^{s,\eps} = \Psi^{s,\eps} \circ \tau_+:\widehat{\mathcal N}_1^s \to \widehat{\mathcal N}_1^s
$$
which is 
defined on a 2-disk centered at the origin (of a small enough radius which does not depend on $s,\eps$) in the $(x_1,y_1)$-plane, and
preserves the function $H^\eps|_{\mathcal N_1^s}$.
At $s=\eps=0$, this self-map $\Phi^{0,0}$ is anti-canonical and has a fixed point at the origin (being a unique critical point of $H^0|_{\mathcal N_1^0}$).

2) 
The converse statement can be proved similarly to \cite[Sec.~6, Steps~4 and~5]{K25}. To this end, note that the (locally existing) involution $\tau_+$ exists always (see Sec.~\ref {sec:invol}). Hence, the existence of an anti-canonical system-preserving self-map 
$\Phi^{s,\eps}:\widehat{\mathcal N}_1^s \to \widehat{\mathcal N}_1^s$ is equivalent to the existence of a symplectic system-preserving map 
$\Psi^{s,\eps}:\widehat{\mathcal N}_2^s \to \mathcal N_1^s$. The latter implies the existence of the required system $\widetilde H^\eps,\widetilde F^\eps$ and the symplectic embedding $j^\eps$ into it.
\end{proof}

\begin{remark} \label {rem:revers}
(a) Thus, by Lemma \ref {lem:revers}, the existence of a homoclinic orbit guarantees that the reduced system is {\em reversible} with respect to some anti-canonical self-map $\Phi^{s,\eps}:\widehat{\mathcal N}_1^s \to \mathcal N_1^s$ (which is an involution by Lemmas \ref {lem:D2}, \ref {lem:D3} below), for all parameter values $(s,\eps)$ close to $(0,0)$. 

(b) Recall that the (locally existing and system-preserving) involutions $\tau_+,\tau_-$ commute and permute the four orbits from the ``cross'' \eqref {eq:cross} in such a way that each of them is mapped to any other.
This implies that reversibility of the reduced system corresponding to a local orbit does not depend on the choice of the local orbit. In other words, reversibility holds (or does not hold) simultaneously for all local orbits $\mathcal O_1,\dots,\mathcal O_4$ at the equilibrium. This is a general property of equilibria with non-semisimple hyperbolic $1:1$ resonance.
\end{remark}

{\it Case 2:} the homoclinic orbit starts at $\mathcal O_3$ and terminates at $\mathcal O_1$ (or it starts at $\mathcal O_2$ and terminates at $\mathcal O_4$, which differs by $\tau_+\circ\tau_-$-symmetry). This implies, due to Lemma \ref {lem:revers}, reversibility of the reduced system corresponding to one of the local orbits $\mathcal O_i$, and by Remark \ref {rem:revers} to any of them. 

Thus, due to Lemma \ref {lem:revers}, the existence of a homoclinic orbit implies (in both cases 1 and 2 from above) that the reduced system corresponding to 
one of the local orbits $\mathcal O_i$ is reversible. By Remark \ref {rem:revers}, the same holds for any 
of these local orbits, so it suffices to consider one of them, say the orbit $\mathcal O_1$.

\begin{lemma} \label {lem:lin}
Suppose that $\Phi^{s,\eps} : (x,y) \mapsto (\tilde x,\tilde y) = (\tilde x^{s,\eps}(x,y),\tilde y^{s,\eps}(x,y))$ is a family of local self-diffeomorphisms of the $2$-disk such that $\Phi^{0,0}$ leaves the origin $O=(0,0)$ fixed. 
Suppose that a family of functions $f^{s,\eps}(x,y)$ is invariant under $\Phi^{s,\eps}$.
Suppose that 
$$
f^{s,\eps}(x,y) = \sum_{i=1}^k f_i^{s,\eps}(x,y) + h.o.t., \quad
f^{0,0}(x,y) = f_k(x,y) + h.o.t.
$$
where $f_i^{s,\eps}$ is a homogeneous polynomial of degree $i\le k$ in $(x,y)$, $k\ge2$.
If $k=2$, suppose for the part \mbox{$($b$)$}
that $\Phi^{s,\eps}(0,0)=(0,0)$ for all $(s,\eps)$ small enough $($for example, the origin $O$ is fixed under all $\Phi^{s,\eps})$.
Then the linearization 
$$
D\Phi^{0,0}: 
\begin{pmatrix}
x \\ y
\end{pmatrix}
\mapsto 
A
\begin{pmatrix}
x \\ y
\end{pmatrix}
, \qquad
A = \begin{pmatrix}
a_{11} & a_{12} \\ 
a_{21} & a_{22}
\end{pmatrix}
:= 
\begin{pmatrix}
\partial_x\tilde x^{0,0}(0,0) & \partial_y\tilde x^{0,0}(0,0) \\ 
\partial_x\tilde y^{0,0}(0,0) & \partial_y\tilde y^{0,0}(0,0) 
\end{pmatrix}
,
$$
of the map $\Phi^{0,0}$ at the fixed point $O$
preserves the following functions:

\mbox{$($a$)$} the homogeneous polynomial $f_k(x,y)$ of degree $k$,

\mbox{$($b$)$} the bilinear part $f_{11}^{s,\eps}(x,y) := b_{11} sx + b_{12} sy + b_{21} \eps x + b_{22} \eps y$ of 
$f_1^{s,\eps}(x,y)$, where
$(b_{11},b_{12},b_{21},b_{22}) := 
(\partial^2_{sx} f^{0,0}, \partial^2_{sy} f^{0,0}, \partial^2_{\eps x} f^{0,0}, \partial^2_{\eps y} f^{0,0})|_{x=y=s=\eps=0}$.
\end{lemma}

\begin{proof} (a) 
We will denote $o((x^2+y^2)^\beta)$ by $o_{2\beta}$.
The invariance condition at $s=\eps=0$ yields the equation
$f^{0,0}(x,y) = f^{0,0} (\tilde x^{0,0}(x,y),\tilde y^{0,0}(x,y))$.
Since $O$ is a fixed point of $\Phi^{0,0}$, we have
$\tilde x^{0,0}(x,y) = a_{11} x + a_{12}y + o_1$,
$\tilde y^{0,0}(x,y) = a_{21} x + a_{22}y + o_1$.
Substituting this into the equation and taking terms of order $k$, we get exactly (a).

(b) The invariance condition yields
\begin{equation} \label {eq:invar}
f^{s,\eps}(x,y) = f^{s,\eps}(\tilde x^{s,\eps}(x,y),\tilde y^{s,\eps}(x,y)) .
\end{equation}
Differentiating this equality by $s$ at $s=\eps=0$ yields
$$
\partial_s f^{0,0}(x,y)
= \partial_s f^{0,0} ( \tilde x^{0,0}(x,y), \tilde y^{0,0}(x,y) ) 
+ \partial_x f^{0,0} ( \tilde x^{0,0}(x,y), \tilde y^{0,0}(x,y) ) \partial_s \tilde x^{0,0}(x,y) 
$$
$$
+ \partial_y f^{0,0} ( \tilde x^{0,0}(x,y), \tilde y^{0,0}(x,y) ) \partial_s \tilde y^{0,0}(x,y) .
$$
Differentiating by $x$ at the origin $x=y=0$ yields
$$
b_{11} = \partial^2_{sx} f^{0,0}
=
\partial^2_{sx} f^{0,0} \partial_x \tilde x^{0,0}
+ \partial^2_{sy} f^{0,0} \partial_x \tilde y^{0,0}
+ (\partial^2_{xx} f^{0,0} \partial_x \tilde x^{0,0} 
+ \partial^2_{xy} f^{0,0} \partial_x \tilde y^{0,0}) \partial_s \tilde x^{0,0} 
$$
$$
+ \partial_x f^{0,0} \partial^2_{sx} \tilde x^{0,0}
+ (\partial^2_{yx} f^{0,0} \partial_x \tilde x^{0,0} 
+ \partial^2_{yy} f^{0,0} \partial_x \tilde y^{0,0} ) \partial_s \tilde y^{0,0}
+  \partial_y f^{0,0} \partial^2_{sx} \tilde y^{0,0} 
$$
$$
= 
b_{11} a_{11}
+ b_{12} a_{21}
+ (\partial^2_{xx} f^{0,0} \partial_s \tilde x^{0,0} ) a_{11} 
+ (\partial^2_{xy} f^{0,0} \partial_s \tilde x^{0,0} ) a_{21}
$$
\begin{equation} \label {eq:ba}
+ \partial_x f^{0,0} \partial^2_{sx} \tilde x^{0,0}
+ (\partial^2_{yx} f^{0,0} \partial_s \tilde y^{0,0} ) a_{11} 
+ (\partial^2_{yy} f^{0,0} \partial_s \tilde y^{0,0} ) a_{21}
+  \partial_y f^{0,0} \partial^2_{sx} \tilde y^{0,0} .
\end{equation}
In the resulting sum, all expressions in parentheses equal $0$, due to the assumption concerning the case of $k=2$ (for example, if $\partial^2_{xx} f^{0,0}(0,0)\ne0$ then $k=2$, hence $\partial_s \tilde x^{0,0}(0,0)$). 
Since $k\ge2$, we have $\partial_x f^{0,0}(0,0)=\partial_y f^{0,0}(0,0) = 0$.
This yields
$$
b_{11} = 
b_{11} a_{11}
+ b_{12} a_{21},
$$
which is equivalent to invariance of the bilinear function $f_{11}^{s,\eps}(x,y)$ under the linear map $D\Phi^{0,0}$. Lemma is proved.
\end{proof}

Now we want to compute the linear part of the self-map $\Phi^{0,0}$ at its fixed point $(x_1,y_1)=(0,0)$.
On the symplectic 2-disk $\mathcal N_1^s$, we have local coordinates $(x_1,y_1)$, so we can express other variables through them (and the parameter $s$):
$$
x_2=d, \quad 
y_2=\frac1d(s-x_1y_1), \quad
X = x_1y_2 = \frac1d x_1(s-x_1y_1), \quad
Y = x_2y_1 = y_1 d, \quad
S=s.
$$
Substituting these expressions into the normal form $H^\eps = X + \varphi^\eps(Y,S)$, see \eqref {eq:norm}, we get the reduced Hamiltonian
$$
H^\eps|_{\mathcal N_1^s} 
= \frac1d x_1(s - x_1y_1) + \varphi^\eps(y_1 d,s)
$$
\begin{equation} \label {eq:reduc}
= \frac1d x_1(s - x_1y_1) + \lambda(\eps)s + a(\eps)y_1 d + A(\eps) (y_1 d)^2 + B(\eps)s(y_1 d) + 
A_1(\eps) (y_1 d)^3 + \dots .
\end{equation}

\section {Semi-global structure, $A\ne0$}

\subsection {Computing linearization of anti-symplectic symmetry of the reduced Hamiltonian}

Denote the reduced Hamiltonian \eqref {eq:reduc} by $H^{s,\eps}:=H^\eps|_{\mathcal N_1^s}$, so it has the form
$$
H^{s,\eps}
= \frac1d x_1(s - x_1y_1) + \lambda(\eps)s + a(\eps)y_1 d + A(\eps) (y_1 d)^2 + B(\eps)s(y_1 d) + 
A_1(\eps) (y_1 d)^3 + \dots .
$$

Suppose that $A:=A(0)\ne0$. 
Note that the transformation $(X,Y)\to-(X,Y)$ or $(x_1,y_1)\to-(x_1,y_1)$ changes the sign of $A$; i.e., we can assume that $A>0$ (see also~\cite[Sec.~2.3]{KL}).

Consider the following symplectic change of variables $(x_1,y_1) \to (u,v)$ (from \cite[Sec.~2.3]{KL}) on the 2-disk $\mathcal N_1^0 = \{x_2=d,\ S=0\}$:
$$
(u,v):=(\frac1d A(\eps)^{-1/3} x_1, A(\eps)^{1/3} y_1  d + \frac12(a(\eps)A(\eps)^{-2/3} - u^2)),
$$ 
and write the reduced Hamiltonian $H^{s,\eps}$ in the new variables:
$$
H^{s,\eps}(u,v) = A(\eps)^{1/3} [v^2 - \frac14 u^4 + \frac12a(\eps)A(\eps)^{-2/3} u^2 + su - \frac14 a(\eps)^2A(\eps)^{-4/3}] + R^{s,\eps}(u,v),
$$
$$
R^{s,\eps}(u,v) = \lambda(\eps)s + [B(\eps)s(y_1 d) + 
A_1(\eps) (y_1 d)^3 + \dots]|_{y_1 = A(\eps)^{-1/3}v/d - (a(\eps)A(\eps)^{-1} - A(\eps)^{-1/3}u^2)/(2d)}.
$$

\begin{lemma} \label {lem:D2}
Suppose that $A:=A(0)\ne0$ and there is a homoclinic orbit. 
Then the linearization of the local system-preserving anti-symplectic self-map $\Phi^{0,0}:\widehat N^{0}_1 \to N^0_1$ $($existing by Lemma \ref {lem:revers} and Remark \ref {rem:revers}~$($\mbox{b}$))$ at the rank-$1$ point $\mathcal O_1\cap N^{0,0}_1$ has the following form in the coordinates $(u,v)$:
$$
D\Phi^{0,0} =
\begin{pmatrix}
1 & \beta \\ 
0 & -1
\end{pmatrix}, 
\qquad 
\begin{pmatrix}
u \\ 
v
\end{pmatrix} 
\mapsto 
\begin{pmatrix}
\tilde u \\ 
\tilde v
\end{pmatrix} 
=
\begin{pmatrix}
u + \beta v \\ 
-v
\end{pmatrix} 
$$
for some $\beta\in\R$. The self-map $\Phi^{s,\eps}$ is an involution, i.e., $\Phi^{s,\eps}\circ\Phi^{s,\eps}=\id_{\mathcal N_1^s}$, for all $(s,\eps)$ close to $(0,0)$. 
The fixed point set of the involution $\Phi^{0,0}$ is a regular curve $\Fix(\Phi^{0,0})=\Gamma=\{v=V(u)\}$ (for some smooth function $V(u)$) tangent to the line $v=0$ and to both branches (``parabolas'') of the curve $H^{0,0}(u,v)=0$ at the origin. 
\end{lemma}

\begin{proof}
Write the leading terms (of degree $4$) of $H^{0,0}(u,v)$ at $s=\eps=0$ as in Lemma~\ref {lem:lin}~(a) with $k=2$:
$$
H^{0,0}(u,v) = A^{1/3} v^2 + o(u^2+v^2),
$$
and write the ``bilinear part'' of $H^{s,\eps}(u,v)$ at the origin as in Lemma~\ref {lem:lin}~(b):
\begin{equation} \label {eq:bilin}
f_{1,1}^{s,\eps}(u,v) = A^{1/3} su + A^{-1/3}B sv , \quad \Longrightarrow \quad 
b_{11} = A^{1/3},\ 
b_{12} = A^{-1/3}B, \ 
b_{21}=b_{22}=0.
\end{equation}

By Lemma~\ref {lem:lin}~(a), the linear map given by the matrix
$$
D\Phi^{0,0}
= 
\begin{pmatrix}
\partial_u\tilde u^{0,0}(0,0) & \partial_v\tilde u^{0,0}(0,0) \\ 
\partial_u\tilde v^{0,0}(0,0) & \partial_v\tilde v^{0,0}(0,0) 
\end{pmatrix}
=: \begin{pmatrix}
a_{11} & a_{12} \\ 
a_{21} & a_{22}
\end{pmatrix}
=: \begin{pmatrix}
\alpha & \beta \\ 
\gamma & \delta
\end{pmatrix}
$$
preserves the quadratic function $H^{0,0}_2(u,v) = A^{1/3} v^2$, which
means $v^2 = (\gamma u + \delta v)^2$, thus $\delta^2=1$, $\gamma=0$. Since the self-map $\Phi^{0,0}$ is anti-symplectic, we have $\alpha\delta-\beta\gamma=-1$ yielding
$$
\begin{pmatrix}
\alpha & \beta \\ 
\gamma & \delta
\end{pmatrix}
=
\begin{pmatrix}
\pm1 & \beta \\ 
0 & \mp1
\end{pmatrix}.
$$

In order to find the sign of $\alpha=\pm1$, let us use the proof of Lemma~\ref {lem:lin}~(b) and take into account that $\partial^2_{uu}H^{0,0}=\partial^2_{uv}H^{0,0}=0$. Then the relation
\eqref {eq:ba} yields
$$
b_{11} = b_{11} a_{11} + (b_{12} + \partial^2_{vv} H^{0,0} \partial_s \tilde v^{0,0}) a_{21}.
$$
Using $a_{21}=\gamma=0$ (see above) and $b_{11}=A^{1/3}\ne0$ (see \eqref {eq:bilin}), we get $a_{11}=\alpha = 1$.

Thus, the line $v=0$ is a fixed-point set of the linear operator $D\Phi^{0,0}$ (and the reflection w.r.t. this line preserves the reduced Hamiltonian, $H^{0,0}(u,v)=H^{0,0}(u,-v)$ if $R^{0,0}(u,v)=0$).
This line is tangent to both branches of the singular level curve $H^{0,0}(u,v)=0$ having the shape of two tangent ``parabolas'' $v=\pm u^2/2 + O(u^3)$.
Thus, the anti-symplectic map $\Phi^{0,0}$ switches these two branches (``parabolas'') and preserves their orientation at their tangency point at the origin. 
This implies that the region $C^+:=\{H^{0,0}(u,v)<0,\ u>0\}$ (which is one of the connected components of $\{H^{0,0}(u,v)<0\}=C^+\sqcup C^-$) is invariant under $\Phi^{0,0}$ (since $D\Phi^{0,0}$ preserves $u$).
Hence each level curve $H^{0,0}(u,v)=h$ in $C^+$ (with $h<0$ close to $0$) is invariant under $\Phi^{0,0}$ with reversing orientation, so it contains a unique fixed point $P_h^+\in C^+$. Similarly, we get a fixed point $P_h^-\in C^-$. Varying $h<0$, we get a curve segment $\Gamma$ parametrized as $\Gamma(t):=P_t^+$ for $t>0$, $\Gamma(t):=P_{-t}^-$ for $t<0$, $\Gamma(0):=O$. By construction, this curve is the fixed point set of $\Phi^{0,0}:(u,v)\mapsto(\tilde u(u,v),\tilde v(u,v))$. To show that this curve is regular, note that it lies in the set given by the equation $\tilde v(u,v)=v$. This equation defines a regular curve $v=V(u)$ (for some smooth function $V(u)$) by the implicit function theorem. This curve contains $\Gamma$, hence coincides with it. 
Since $\Gamma\subset C^-\cup \{O\}\cup C^+$, it is squeezed between two tangent ``parabolas'' $v=\pm u^2/2 + O(u^3)$, so it is tangent to them at the tangency point.

Let us prove that $\Fix(\Phi^{s,\eps})$ is a regular curve $\Gamma_{s,\eps}$ close to $\Gamma$ (for any point $(s,\eps)$ close to $(0,0)$).
To this end, consider the family of curves $H^{0,0}=h$ in the regions $C^+,C^-$ (see above). Each of these curves is invariant under $\Phi^{0,0}$ with reversing orientation, so one of its points is fixed under $\Phi^{0,0}$. 
Hence we have a similar family of curves $H^{s,\eps}=h$ with similar properties for any $(s,\eps)$ close to $(0,0)$. 
In particular, we get two pieces (open segments) of curves $\Gamma^+_{s,\eps}\subset C^+$ and $\Gamma^-_{s,\eps}\subset C^-$ consisting of fixed points of $\Phi^{s,\eps}$. 
Since the fixed point set of $\Phi^{0,0}$ is a regular curve $\Gamma$ given by $\tilde v(u,v)=v$, a similar equation $\tilde v^{s,\eps}(u,v)=v$ defines a regular curve $\Gamma_{s,\eps}$ containing both segments $\Gamma^\pm_{s,\eps}$. By uniqueness of analytic continuation, all points of this curve $\Gamma_{s,\eps}$ are fixed under $\Phi^{s,\eps}$, hence 
$\Gamma_{s,\eps}=\Fix(\Phi^{s,\eps})$.

To show that $\Phi^{s,\eps}$ is an involution, note that its square $\Phi^{s,\eps}\circ\Phi^{s,\eps}$ is a symplectomorphism preserving the reduced Hamiltonian $H^{s,\eps}$, furthermore it leaves the curve $\Gamma_{s,\eps}$ unmoved. Hence, it is the identity on each trajectory passing through this curve. Hence, it is the identity everywhere by uniqueness of analytic continuation.
Lemma is proved.
\end{proof}

\begin{remark} \label {rem:parabolas}
These two ``parabolas''  $v=\pm u^2/2 + O(u^3)$ in the symplectic 2-disk $\mathcal N_1^0 = \{x_2=d,\ S=0\}$ are traces of the following 2-dimensional orbits near $O$ described in Sec.~\ref {sec:near:orbits}.

(a) The lower ``parabola'' $v=-u^2/2 + O(u^3)$, when considered in the initial coordinates $(x_1,y_1)$ on the 2-disk $\mathcal N_1^0 = \{x_2=d,\ S=0\}$, is the straight line $y_1=0$, which implies $S=Y=0$, and hence $X=Z=0$ (due to \eqref {eq:Z}). So, it lies in the set
$\{S=X=Y=Z=0\} = W^s\cup W^u$ (see \eqref {eq:W}).
Hence, it lies in the stable plane $W^s= \{y_1=y_2=0\}$. 
Two halfs of this ``parabola'' (outside the origin) are traces of two 
half-planes given by $x_1>0$ and $x_1<0$, i.e., of two half-planes $W^s_+$ and $W^s_-$ (see \eqref {eq:WW}). 

(b) On the upper ``parabola'' $v=u^2/2 + O(u^3)$, we have $y_1>0$ outside the origin, hence $Y = x_2y_1 = y_1 d > 0$. Therefore, both halfs of it are traces of $L_1$, which consists of two sheets (denoted by $L_1^{\sgn Z}$) distinguished by the sign of $Z = 2x_1y_1$
which coincides with $\sgn x_1$ (since $y_1>0$) and with $\sgn u$. So, two halfs (with $u>0$ and $u<0$) of the upper ``parabola'' $v=u^2/2 + O(u^3)$ are the traces of the 2-dimensional orbits $L_1^+$ and $L_1^-$, respectively (see \eqref {eq:LL:even}).
\end{remark}

\subsection {Proof of Theorem \ref {thm:2}~(a)} \label {sec:proof:thm:2a}

We will prove Theorem \ref {thm:2}~(a) in four steps.

{\em Step 1.} In this step, we add one more ray to the ``star'' \eqref {eq:star:1} of four separatrices of the reduced system in the 2-disk $\mathcal N_1^0=\{x_2=d, S=0\}$, and describe similar ``stars'' in the other 2-disks $\mathcal N_i^0$ ($i=2,3,4$).

Consider the ``positive half'' of the curve $\Gamma=\Fix(\Phi^{0,0})$, i.e., $\Gamma^+ := \{v=V(u), u>0\}$ (the positive ray of the reflection line).
This curve $\Gamma^+$ and four separatrices of the reduced system on the 2-disk $\mathcal N_1^0$ (see \eqref {eq:star:1:}) are attached to the origin in the following cyclic order (counter-clockwise):
\begin{equation} \label {eq:star:1:}
\Gamma^+, \quad 
L_1^+,\quad 
L_1^-,\quad
W^s_-,\quad
W^s_+.
\end{equation}

Now we can apply the involutions $\tau_\pm$ to the $2$-disk $\mathcal N_1^0$ containing the curves \eqref {eq:star:1:}. We will get all other $2$-disks $\mathcal N_i^0$ ($i=2,3,4$) together with the corresponding curves (the images of the curves \eqref {eq:star:1:}). 

For example, let us apply $\tau_+$ to \eqref {eq:star:1:}. Then the curve $\tau_+(\Gamma^+)$ and four separatrices of the reduced system on the 2-disk $\mathcal N_2^0 = \tau_+(\mathcal N_1^0)$ are attached to the origin in the following cyclic order (counter-clockwise):
\begin{equation} \label {eq:star:2:}
\tau_+(\Gamma^+),\quad 
W^u_+,\quad
W^u_-,\quad
L_1^+,\quad
L_1^-.
\end{equation}
Here we took into account that $L_1^{\sgn Z}$, $W^s_{\sgn x_1}$, $W^u_{\sgn y_2}$,
furthermore $\tau_+$ preserves $S,X,Y$, sends $Z$ to $-Z$ 
and switches $(x_1,x_2)\longleftrightarrow(y_2,y_1)$. 
Since $\tau_+$ reverses orientation of the 2-disks, we changed the cyclic order to the opposit after applying $\tau_+$ to \eqref {eq:star:1:}.

Now we apply the symplectic involution $\tau_+\circ\tau_-$ to \eqref {eq:star:2:}. It preserves $S,X,Y,Z$. 
So, the curve $\tau_+\circ\tau_-(\tau_+(\Gamma^+)) = \tau_-(\Gamma^+)$ and four separatrices of the reduced system on the 2-disk $\mathcal N_3^0=\tau_+\circ\tau_-(\mathcal N_2^0)$ are attached to the origin in the following cyclic order (counter-clockwise):
\begin{equation} \label {eq:star:3:}
\tau_-(\Gamma^+),\quad 
W^u_-,\quad
W^u_+,\quad
L_1^+,\quad
L_1^-.
\end{equation}
Similarly, we apply the same symplectic involution $\tau_+\circ\tau_-$ to \eqref {eq:star:1:}. Then the curve $\tau_+\circ\tau_-(\Gamma^+)$ and four local separatrices of the reduced system on the 2-disk $\mathcal N_4^0=\tau_+\circ\tau_-(\mathcal N_1^0)$ are attached to the origin in the following cyclic order (counter-clockwise):
\begin{equation} \label {eq:star:4:}
\tau_+\circ\tau_-(\Gamma^+), \quad 
L_1^+,\quad 
L_1^-,\quad
W^s_+,\quad
W^s_-.
\end{equation}
In \eqref {eq:star:3:} and \eqref {eq:star:4:}, we took into account that $\tau_+\circ\tau_-:(x,y)\to-(x,y)$, so it preserves each $L_1^\eta$ and switches $W^s_+\longleftrightarrow W^s_-$ and $W^u_+\longleftrightarrow W^u_-$. We did not change the cyclic order to the opposit, since $\tau_+\circ\tau_-$ is a symplectomorphism, so it preserves orientation of the 2-disks.

\begin{lemma} \label {lem:stars}
Two-dimensional local orbits (in the singular fiber $L^0$) near four $2$-disks 
$\mathcal N_1^0,\dots,\mathcal N_4^0$ (i.e., $\{x_2=\pm d, S=0\}$, $\{y_1=\pm d, S=0\}$)
are connected to each other when passing outside of a neighborhood of the singular point $O$ by identifying the ``stars'' \eqref {eq:star:1:}--\eqref {eq:star:4:} in the corresponding $2$-disks $\mathcal N_1^0,\dots,\mathcal N_4^0$.
\end{lemma}

\begin{proof}
Suppose that there is a homoclinic orbit $a$ containing $\mathcal O_2$ with $\mathcal O_1$.
When we start from the 2-disk $\{y_1=d, S=0\}$ (i.e., $\mathcal N_2^0$) and move along trajectories of $ad_S$ following the homoclinic $a$ untill the 2-disk $\{x_2=d, S=0\}$ (i.e., $\mathcal N_1^0$), we connect each point $P\in\mathcal N_2^0$ with its image $Q\in\mathcal N_1^0$ under the Poincar\'e map $\Psi^{0,0}$, see \eqref {eq:Poincare}. So, 
$Q = \Psi^{0,0}(P) = \Psi^{0,0}\circ\tau_+(\tau_+(P)) = \Phi^{0,0}(\tau_+(P))$, thus
$P = \tau_+((\Phi^{0,0})^{-1}(Q))$.
By Lemma~\ref {lem:D2}, $\Phi^{0,0}$ is an involution behaving as a ``reflection'' w.r.t.\ the curve $\Gamma$, so it leaves its positive ray $\Gamma^+$ fixed and pairwise switches the other curve segments, so it acts on the ``star'' \eqref {eq:star:1:} as a reflection w.r.t. $\Gamma^+$.
So, it does not change the union of curves forming the ``star'' \eqref {eq:star:1:}.
Thus, acting on them by $\tau_+\circ(\Phi^{0,0})^{-1}$ is the same as acting on them first by the involution $\tau_+$, and then reflecting w.r.t.\ $\tau_+(\Gamma^+)$. 
This is exactly the way how we constructed \eqref {eq:star:2:} from \eqref {eq:star:1:}.
Applying the symplectic symmetry $\tau_+\circ\tau_-$ to \eqref {eq:star:1:} and \eqref {eq:star:2:}, we will get stars \eqref {eq:star:4:} and \eqref {eq:star:3:}.

Suppose that there is a homoclinic orbit $a$ containing $\mathcal O_3$ with $\mathcal O_1$. Instead of $\Phi^{s,\eps}$, let us use $\widetilde\Phi^{s,\eps}$, which is the anti-symplectic involution corresponding to the Poincar\'e map ${\widetilde\Psi}^{s,\eps}:\widehat{\mathcal N}_3^s\to \mathcal N_1^s$, i.e., ${\widetilde\Phi}^{s,\eps} = {\widetilde\Psi}^{s,\eps} \circ \tau_-: \widehat{\mathcal N}_1^s\to \mathcal N_1^s$. 
Then the linear part of $\widetilde\Phi^{0,0}$ is described by Lemma \ref {lem:D2}, yielding a curve $\widetilde\Gamma=\Fix(\widetilde\Phi^{0,0})$ whose positive part $\widetilde\Gamma^+$ has the same location as in the ``star'' \eqref {eq:star:1:}.
As we proved above, we should apply $\tau_-\circ(\widetilde\Phi^{0,0})^{-1}$ to \eqref {eq:star:1:}, in order to get \eqref {eq:star:3:}. This is the same as applying the composition
$(\tau_+\circ\tau_-)\circ\tau_+\circ(\widetilde\Phi^{0,0})^{-1}$ to \eqref {eq:star:1:}, 
so the same as applying $\tau_+\circ\tau_-$ to \eqref {eq:star:2:}, which is exactly the way how we constructed \eqref {eq:star:3:} from \eqref {eq:star:2:}.
Lemma is proved.
\end{proof}

{\em Step 2.} 
In this step, we study the semi-global structure of the singular fiber $L^0 = \{H^0=0,\ S=0\}$ near its 1-dimensional orbits $a,b$, which are homoclinic orbits. Using Lemma~\ref {lem:stars}, we will describe the way how 2-dimensional (semi-global) orbits (oriented with the bi-vectorfield $ad_S\wedge ad_X$) are attached to the homoclinic orbits. 

We have two cases.

{\em Case $(-)$:} homoclinic orbits $a,b$ satisfy $a\supset \mathcal O_1 \cup \mathcal O_2$, $b\supset \mathcal O_3 \cup \mathcal O_4$. 

Let us take a 2-dimensional local orbit, say $W^u_-$, take its (semi-global) orbit near the 2-disk $y_1=d, S=0$ (i.e., $\mathcal N_2^0$), and walk along its boundary untill coming back. As we will see, this path will consist of four parts:
at first, we will walk along a trajectory of $ad_S$, 
then along a trajectory of $ad_X$, 
then along a trajectory of $-ad_S$, 
then along a trajectory of $-ad_X$, and eventually come back.

More specifically:

1) We start from a point $P_0\in W^u_-\cap \mathcal N_2^0$, and walk along the trajectory of $ad_S$ following the homoclinic $a$ untill a point $P_1\in \mathcal N_1^0$.
By Lemma~\ref {lem:stars}, this point $P_1$ should lie on such a 2-dimensional local orbit attached to the orbit $\mathcal O_1$ whose ``cyclic distance'' in the star \eqref {eq:star:1:} to the positive ray $\Gamma^+$ of the reflection line 
is the same as that from $W^u_- \ni P_0$ to $\tau_+(\Gamma^+)$ in the star \eqref {eq:star:2:}. 
Hence, $P_1\in L_1^-\cap \mathcal N_1^0$.
From the point $P_1$, we continue walking along the trajectory of $ad_S$ 
(whose projection to the $(x_2,y_1)$-plane is a segment of a hyperbola $x_2y_1=\const>0$) untill a point $P_2 \in L_1^- \cap \mathcal N_2^0$.
From the point $P_2$, we continue walking along the trajectory of $ad_S$ following the homoclinic $a$ untill a point $P_3 \in \mathcal N_1^0$.
By Lemma~\ref {lem:stars}, this point should lie on such a 2-dimensional local orbit attached to the orbit $\mathcal O_1$ whose ``cyclic distance'' in the star \eqref {eq:star:1:} to the positive ray $\Gamma^+$ of the reflection line is the same as that from $L_1^- \ni P_2$ to $\tau_+(\Gamma^+)$ in the star \eqref {eq:star:2:}. 
Hence, $P_3\in W^s_+\cap \mathcal N_1^0$, so $x_1>0$ at this point (see \eqref {eq:WW}).

2) At the point $P_3$, we see that, if we continue walking along the orbit of $ad_S$, then we will fall to the equilibrium $O$ (walking on its stable manifold $W^s$ with the flow). So, for preventing this, we turn ``left'' at the point $P_3$, and start walking along the trajectory of $ad_X$ untill a point $P_4\in \mathcal N_4^0$ with $x_1>0$, so $P_4\in W^s_+\cap \mathcal N_4^0$.

3) At the point $P_4$, we turn ``left'', and start walking along the trajectory of $-ad_S$ following the homoclinic $b^{-1}$ untill a point $P_5\in \mathcal N_3^0$. By Lemma~\ref {lem:stars}, this point $P_5$ should lie on such a 2-dimensional local orbit attached to the orbit $\mathcal O_3$ whose ``cyclic distance'' in the star \eqref {eq:star:3:} to the positive ray $\tau_-(\Gamma^+)$ of the reflection line 
is the same as that from $W^s_+ \ni P_4$ to $\tau_+\circ\tau_-(\Gamma^+)$ in the star \eqref {eq:star:4:}. 
Hence, $P_5\in L_1^+\cap \mathcal N_3^0$.
From the point $P_5$, we continue walking along the trajectory of $-ad_S$ (whose projection to the $(x_2,y_1)$-plane is a segment of a hyperbola $x_2y_1=\const>0$) untill a point $P_6 \in L_1^+\cap \mathcal N_4^0$. 
From the point $P_6$, we continue walking along the trajectory of $-ad_S$ following the homoclinic $b^{-1}$ untill a point $P_7 \in \mathcal N_3^0$, which is the preimage of $P_6$ under the Poincar\'e map, so  
$P_7 = \tau_-\circ\Phi^{0,0}(\tau_+\circ\tau_-(P_6))$. By Lemma~\ref {lem:stars}, this point should lie on such a 2-dimensional local orbit attached to the orbit $\mathcal O_3$ whose ``cyclic distance'' in the star \eqref {eq:star:3:} to the positive ray $\tau_-(\Gamma^+)$ of the reflection line is the same as that from $L_1^+ \ni P_6$ to $\tau_+\circ\tau_-(\Gamma^+)$ in the star \eqref {eq:star:4:}. 
Hence, $P_7\in W^u_-\cap \mathcal N_3^0$, so $y_2<0$ at this point (see \eqref {eq:WW}).

4) At the point $P_7$, we see that, if we continue walking along the orbit of $-ad_S$, then we will fall to the equilibrium $O$ (walking on its unstable manifold $W^u$ against the flow). So, for preventing this, we turn ``left'' at the point $P_7$, and start walking along the trajectory of $-ad_X$ untill a point $P_8\in \mathcal N_2^0$ with $y_2<0$, so $P_8\in W^u_-\cap \mathcal N_2^0$ where the starting point $P_0$ lies. 
So, we came back to the starting point, $P_8=P_0$ (then we should turn ``left'' if we want to walk once more along the same path).

We can describe the closed path from above by the following (cyclic) schema:\\
1) $W^u_-\cap \mathcal N_2^0$, $ad_S$, homoclinic $a$,
$L_1^-\cap \mathcal N_1^0$, $ad_S$,
$L_1^-\cap \mathcal N_2^0$, $ad_S$, homoclinic $a$, \\
2) $W^s_+\cap \mathcal N_1^0$, turn left, $ad_X$, turn left, \\
3) $W^s_+\cap \mathcal N_4^0$, $-ad_S$, homoclinic $b^{-1}$,
$L_1^+\cap \mathcal N_3^0$, $-ad_S$,
$L_1^+\cap \mathcal N_4^0$, $-ad_S$, homoclinic $b^{-1}$, \\
4) $W^u_-\cap \mathcal N_3^0$, turn left, $-ad_X$, turn left,\\
yielding the (cyclic) quadratic word $a^2b^{-2}$. 

Note that the above path (describing a boundary circle of a 2-dimensional orbit) intersects the 2-disk $\mathcal N_2^0$ only twice (see item 1), when walking along 2-dimensional local orbits $W^u_-, L_1^-$.

Choosing one of the other two 2-dimensional local orbits $W^u_+, L_1^+$ near the same 2-disk $\mathcal N_2^0$ (see \eqref {eq:star:2:}), say $W^u_+$, let us perform a similar walking along the boundary circle of a 2-dimensional orbit. 
We will get a closed path 
realizing the following (cyclic) schema:\\
1) $W^u_+\cap \mathcal N_2^0$, $ad_S$, homoclinic $a$,
$L_1^+\cap \mathcal N_1^0$, $ad_S$,
$L_1^+\cap \mathcal N_2^0$, $ad_S$, homoclinic $a$, \\
2) $W^s_-\cap \mathcal N_1^0$, turn right, $-ad_X$, turn right, \\
3) $W^s_-\cap \mathcal N_4^0$, $-ad_S$, homoclinic $b^{-1}$,
$L_1^-\cap \mathcal N_3^0$, $-ad_S$,
$L_1^-\cap \mathcal N_4^0$, $-ad_S$, homoclinic $b^{-1}$, \\
4) $W^u_+\cap \mathcal N_3^0$, turn right, $ad_X$, turn right,\\
yielding the (cyclic) quadratic word which is inverse to the previous one, i.e., $(a^2b^{-2})^{-1} = b^2a^{-2}$. 
To see this, we note that we walked along $-ad_X$ in item 2, and along $ad_X$ in item 4 (in contrast to the previous case). This forced us to turn right (rather than turning left), hence we walked clockwise along the second boundary circle (rather than counterclockwise).

{\em Case $(+)$:} homoclinic orbits $a,b$ satisfy $a\supset \mathcal O_1 \cup \mathcal O_3$ and $b\supset \mathcal O_2 \cup \mathcal O_4$.

As in the previous case, we take a 2-dimensional local orbit, say $W^u_+$, take its (semi-global) orbit near the 2-disk $y_1=-d, S=0$ (i.e., $\mathcal N_3^0$), and walk along its boundary untill coming back. We will get a closed path 
(describing the boundary circle of the 2-dimensional orbit) 
realizing the following (cyclic) schema:\\
1) $W^u_+\cap \mathcal N_3^0$, $ad_S$, homoclinic $a$,
$L_1^-\cap \mathcal N_1^0$, $ad_S$,
$L_1^-\cap \mathcal N_2^0$, $ad_S$, homoclinic $b$, \\
2) $W^s_-\cap \mathcal N_4^0$, turn left, $ad_X$, turn left, \\
3) $W^s_-\cap \mathcal N_1^0$, $-ad_S$, homoclinic $a^{-1}$,
$L_1^+\cap \mathcal N_3^0$, $-ad_S$,
$L_1^+\cap \mathcal N_4^0$, $-ad_S$, homoclinic $b^{-1}$, \\
4) $W^u_+\cap \mathcal N_2^0$, turn left, $-ad_X$, turn left,\\
yielding the (cyclic) quadratic word $aba^{-1}b^{-1}$. 

Choosing one of the other two 2-dimensional local orbits $W^u_-, L_1^-$ near the same 2-disk $\mathcal N_3^0$ (see \eqref {eq:star:3:}), say $W^u_-$, let us perform a similar walking along the boundary circle of a 2-dimensional orbit. 
We will get a closed path realizing the following (cyclic) schema:\\
1) $W^u_-\cap \mathcal N_3^0$, $ad_S$, homoclinic $a$,
$L_1^+\cap \mathcal N_1^0$, $ad_S$,
$L_1^+\cap \mathcal N_2^0$, $ad_S$, homoclinic $b$, \\
2) $W^s_+\cap \mathcal N_4^0$, turn right, $-ad_X$, turn right, \\
3) $W^s_+\cap \mathcal N_1^0$, $-ad_S$, homoclinic $a^{-1}$,
$L_1^-\cap \mathcal N_3^0$, $-ad_S$,
$L_1^-\cap \mathcal N_4^0$, $-ad_S$, homoclinic $b^{-1}$, \\
4) $W^u_-\cap \mathcal N_2^0$, turn right, $ad_X$, turn right,\\
yielding the (cyclic) quadratic word which is inverse to the previous one, i.e., 
$(aba^{-1}b^{-1})^{-1} = bab^{-1}a^{-1}$.
To see this, we note that we walked along $-ad_X$ in item 2, and along $ad_X$ in item 4 (in contrast to the previous case). This forced us to turn right (rather than turning left), hence we walked clockwise along the second boundary circle (rather than counterclockwise).

Step 3. 
Let us show that 2-dimensional orbits are open 2-disks.
Thus, the union of 2-dimensional (semi-global) orbits in $L^0$ is a smooth 2-surface $S$ which is obtained from a closed 2-surface $\overline S$ by removing two points (punctures).
We want to show that $S$ is the disjoint union of two open 2-disks.
Since $S$ has two tangent vector fields which are linearly independent everywhere, it is orientable. 
It is enough to prove that $\chi(S) = 2$ (this will imply that $S$ is not connected, since otherwise $\chi(S) \le 0$; thus it consists of two connected components $S_1,S_2$, each having a unique puncture, thus $\chi(S_i) \le 1$ implying $\chi(S_i)=1$, so $S_i$ is an open 2-disk).
We know the behaviour of the vector fields near the boundary: as two standard basis vector fields on the disjoint union of two open squares 
with boundary $a_ib_ia_i^{-1}b_i^{-1}$ in the plane ($i=1,2$). 
Let us add two boundary edges $a_1,a_1^{-1}$ and glue them with each other; then add the boundary circles $b_1,b_1^{-1}$ and glue them with each other; and do the same with $i=2$. Then the resulting closed surface has Euler characteristic $\chi(S)-2$. On the other hand, it is a smooth surface having a smooth tangent vector field without zeros, so its Euler characteristic vanishes. Thus $\chi(S)-2=0$, as desired.

{\em Step 4.} Suppose that we have two semi-global bifurcations with the same $A(0)\ne0$ and $\delta_i(\eps)\sim b_i\eps^\ell$, $b_1b_2>0$. Assume that homoclinic orbits of both systems satisfy 
$a_i\supset \mathcal O_1\cup\mathcal O_2$ and 
$b_i\supset \mathcal O_3\cup\mathcal O_4$ ($i=1,2$).
We will show (similarly to \cite{Zung96,KO22,K25}) that these bifurcations are semi-globally $C^\infty$-smoothly equivalent.
By Theorem~\ref {thm:1}~(a), each of these bifurcations is locally smoothly equivalent to the standard one with $\delta_0(\eps):=(\sgn b_1)\eps^\ell$. So, there are local real-analytic regular transformations of the small parameter $\eps_i\to\tilde\eps_i$ and the first integrals 
$$
(H_i^{\eps_i},F_i^{\eps_i})\to(G^{\delta_0(\tilde\eps_i)},S)=(h_i(H_i^{\eps_i},F_i^{\eps_i},\eps_i),f_i(H_i^{\eps_i},F_i^{\eps_i},\eps_i)),
$$
after which there is a (non-linear, non-symplectic) momentum-preserving transformation (depending on $\eps$) of a neighborhood $U_i$ of the singular rank-$0$ point to a neighborhood $U$ of $O$ in the $(x_1,x_2,y_1,y_2)$-space. Using these transformations, let us identify the small parameters $\tilde\eps_i$ with $\eps$, the first integrals $(H_i^{\eps_i},F_i^{\eps_i})$ with $(G^{\delta_0(\eps)},S)$, and the neighbourhoods $U_1,U_2$ with $U$. Denote by $\tau_\pm$ the local involutions for the standard local bifurcation.
The involutions $\Phi^{s,\eps}_i$ of the 2-disk $\mathcal N_1^s$ coincide up to the time-1 map of a vectorfield $f^{s,\eps} X_{G^{s,\eps}}$ (for some smooth function $f^{s,\eps}$ on $\mathcal N_1^s$), since $\Phi^{s,\delta}_2 \circ \Phi^{s,\delta}_1$ preserves orientation and the reduced Hamiltonian $G^{s,\eps}:=G^{\delta_0(\eps)}|_{\mathcal N_1^s}$. Hence, the Poincar\'e maps $\Psi^{s,\eps}_i:\mathcal N_2^s\to \mathcal N_1^s$ ($i=1,2$) coincide up to the time-1 map of a similar vectorfield. Therefore we can extend the transformation $U_1\to U_2$ to a momentum-preserving $C^\infty$-smooth (not necessarily analytic) diffeomorphism $U_1 \cup U_1^a \to U_2\cup U_2^a$, where $U_i^a$ is a neighborhood of the homoclinic $a_i$. Similarly, we can extend it to a momentum-preserving diffeomorphism $U_1 \cup U_1^a \cup U_1^b \to U_2\cup U_2^a \cup U_2^b$, where $U_i^b$ is a neighborhood of the homoclinic $b_i$. Finally, one can extend the latter diffiomorphism to a momentum-preserving diffeomorphism 
$U_1 \cup U_1^a \cup U_1^b \cup V_1\cup W_1 \to U_2\cup U_2^a \cup U_2^b\cup V_2\cup W_2$, where $V_i,W_i$ are small neighborhoods of 2-dimensional orbits lying in the singular fiber $L^0_i$.

Theorem \ref {thm:2}~(a) is proved.

\section {Semi-global structure, $A=0$}

\subsection {Computing interrelations between coefficients and linearization of anti-symplectic symmetry of the reduced Hamiltonian} 

Here we start proving Theorem \ref {thm:3}~(b).

Suppose that $A:=A(0)\ne0$ and $A'(0)\ne0$. Denote $B:=B(0)$, $A_1:=A_1(0)$.

Similarly to the previous case, denote $(x,y):=(x_1,y_1)$, denote the reduced Hamiltonian \eqref {eq:reduc} by $H^{s,\eps}(x,y):=H^\eps|_{\mathcal N_1^s}(x,y)$ and write it:
$$
H^{s,\eps}(x,y) = \frac1d x(s - xy) + \lambda(\eps)s + a(\eps)y d 
+ A(\eps) (y d)^2 
+ B(\eps)s(y d) + 
A_1(\eps) (y d)^3 + \dots .
$$
In particular, at $s=\eps=0$, it has the form
$$
H^{0,0}(x,y) = - \frac1d x^2y + A_1 (y d)^3 + \dots .
$$

\begin{lemma} \label {lem:D3}
Suppose that $A:=A(0)=0$, and there is a homoclinic orbit in the common level $H^0=0, S=0$. 
Then $B\ne0$, 
$A_1=B^2>0$, $a'(0)=0$, $a''(0)=A'(0)^2/(2B^2)$, and the linearization of the local system-preserving anti-symplectic self-map $\Phi^{0,0}:\widehat N^{0}_1 \to N^0_1$ (existing by Lemma \ref {lem:revers} and Remark \ref {rem:revers}~(b)) at the rank-$1$ point $\mathcal O_1\cap N^{0,0}_1$ has the following form in the coordinates $(x_1,y_1)$:
$$
D\Phi^{0,0} =
\begin{pmatrix}
1/2 & 3Bd^2/2 \\ 
1/(2Bd^2) & -1/2
\end{pmatrix}, 
\qquad 
\begin{pmatrix}
x_1 \\ 
y_1
\end{pmatrix} 
\mapsto 
\begin{pmatrix}
\tilde x_1 \\ 
\tilde y_1
\end{pmatrix} 
=D\Phi^{0,0}
\begin{pmatrix}
x_1 \\ 
y_1
\end{pmatrix} .
$$
After the linear symplectic transformation
$$
\begin{pmatrix}
x_1 \\ 
y_1
\end{pmatrix} 
=
\begin{pmatrix}
3/2 & -\widetilde B/2 \\ 
1/(2\widetilde B) & 1/2
\end{pmatrix} 
\begin{pmatrix}
u \\ 
v
\end{pmatrix} 
+
\frac \mu 2
\begin{pmatrix}
1 \\ 
-1/\widetilde B
\end{pmatrix} , \qquad \widetilde B := Bd^2,\quad \mu =\frac{A'(0)d}{4B}\eps, 
$$
the self-map $\Phi^{0,\eps}$ has the form $(u,v)\mapsto(u,-v)+O(u^2+v^2+\eps^2)$, whereas
the reduced Hamiltonian has the form 
$$
H^{s,\eps}(x_1,y_1) = \frac1d\left[\widetilde B v^2u - \frac1{\widetilde B} u^3 + \widetilde\mu \left(v^2 + \frac{u^2}{\widetilde B^2} \right) + \left(2s + \frac{\widetilde\mu^2}{\widetilde B^3}\right)u - \frac{\widetilde\mu^3}{\widetilde B^4}\right] +
$$
$$
+ (O(\eps)+O(s)+O(y_1))y_1^3 + O(\eps^3+\eps^2s+s^2)y_1, \qquad \widetilde\mu:=\frac14A'(0)\eps d^3.
$$
The self-map $\Phi^{s,\eps}$ is an involution, i.e., $\Phi^{s,\eps}\circ\Phi^{s,\eps}=\id_{\mathcal N_1^s}$, for all $(s,\eps)$ close to $(0,0)$.
The fixed point set of the involution $\Phi^{0,0}$ is a regular curve $\Fix(\Phi^{0,0})=\Gamma=\{v=V(u)\}$ (for some smooth function $V(u)$) tangent to the line $v=0$. 
\end{lemma}

\begin{proof}
By Lemma~\ref {lem:lin} for $k=3$, the linear map given by the matrix
$$
D\Phi^{0,0}
= 
\begin{pmatrix}
\partial_x\tilde x^{0,0}(0,0) & \partial_y\tilde x^{0,0}(0,0) \\ 
\partial_x\tilde y^{0,0}(0,0) & \partial_y\tilde y^{0,0}(0,0) 
\end{pmatrix}
=: \begin{pmatrix}
a_{11} & a_{12} \\ 
a_{21} & a_{22}
\end{pmatrix}
=: \begin{pmatrix}
\alpha & \beta \\ 
\gamma & \delta
\end{pmatrix}
$$
preserves the cubic function $H^{0,0}_3(x,y) = - \frac1d x^2y + A_1 (y d)^3$ and
the bilinear function $H_{1,1}^{s,\eps}(x,y) = \frac1d xs + a'(0)\eps y d + (Bd) s y$.

{\em Step 1.}
Invariance of the bilinear function is equivalent to invariance of both its parts $\frac1d xs + (Bd) s y$ and $a'(0)\eps y d$ (containing only $s$ or $\eps$, respectively). This yields the system of two identities
$x + Bd^2 y \equiv \alpha x + \beta y + Bd^2(\gamma x + \delta y)$ and 
$a'(0) y \equiv a'(0)(\gamma x + \delta y)$. 
Equating the coefficients in front of both $x,y$, we get the system of equations
$$
1 - \alpha = Bd^2 \gamma,\quad
Bd^2 (1-\delta) = \beta ,\quad
0 = a'(0)\gamma,\quad
a'(0) (1-\delta)=0, \quad
\alpha\delta-\beta\gamma=-1,
$$
where the latter equation follows from anti-symplecticity of the self-map $\Phi^{0,0}$. 

We have $a'(0)=0$ (since otherwise the third and fourth equations yield $\gamma=0$, $\delta=1$, then the fifth equation yields $\alpha=-1$, contradicting the first equation).

If $B\ne0$ then multiplying the first two equations yields 
$(1-\alpha) (1-\delta) = \beta\gamma$. Using the fifth equation, we get 
$\alpha+\delta = 0$, so we can express all coefficients $\alpha,\beta,\delta$ in terms of $\gamma$:
\begin{equation} \label {eq:sol}
\alpha = -\delta = 1 - Bd^2 \gamma, \quad \beta = Bd^2(2-Bd^2\gamma) .
\end{equation}
If $B=0$ then we have 
the same formulas \eqref {eq:sol} for the solution.

{\em Step 2.}
Invariance of the cubic function means 
$$
- x^2y + A_1d^4 y^3  \equiv 
- (\alpha x+\beta y)^2 (\gamma x + \delta y) + A_1 d^4 (\gamma x + \delta y)^3.
$$
Equating the coefficients in front of $x^3, x^2y, xy^2, y^3$, we get the system of four equations
\begin{equation} \label {eq:eq}
\begin{array}{ll}
0 = -\alpha^2\gamma + A_1d^4 \gamma^3, & \ \ \,
-1 = -2\alpha\beta \gamma - \alpha^2\delta + 3 A_1 d^4 \gamma^2 \delta, \\
0 = -\beta^2 \gamma -2\alpha\beta \delta + 3 A_1 d^4 \gamma \delta^2, &
A_1 d^4 = - \beta^2 \delta + A_1 d^4 \delta^3.
\end{array}
\end{equation}
Multiplying the third equation by $\gamma$ and subtracting the second equation multiplied by $\delta$, we get
$\delta = \alpha^2 \delta^2 - \beta^2 \gamma^2 
= (\alpha \delta - \beta \gamma) (\alpha \delta + \beta \gamma)$.
Taking into account that $\alpha \delta - \beta \gamma = -1$ and $\alpha=-\delta$ (see \eqref {eq:sol}), we get the quadratic equation 
$-\alpha = 2 \alpha^2 - 1$.
It has two roots, $\alpha=-1$ or $\alpha=1/2$.
The first root yields a contradiction (if $\alpha = -1$, then $\delta = 1$, so the fourth equation in~\eqref {eq:eq} implies $\beta=0$, so the third equation implies $A_1\gamma=0$, so the first equation yields $\gamma=0$, which contradicts \eqref {eq:sol}). 
Using the second root yields
$\alpha=1/2$, 
$\delta = - \alpha = -1/2$, 
$\beta \gamma = \alpha\delta + 1 = 3/4$, 
so $\gamma\ne0$, hence the first equations in~\eqref {eq:sol} and \eqref {eq:eq} yield
$$
Bd^2\gamma = \frac12, \quad
A_1 d^4 \gamma^2 = \frac14, \quad \Longrightarrow \quad A_1=B^2>0, \quad B\ne0.
$$
Substituting into \eqref {eq:sol} yields a unique solution
$$
\begin{pmatrix}
\alpha & \beta \\ 
\gamma & \delta
\end{pmatrix}
=
\begin{pmatrix}
1/2 & 3Bd^2/2 \\ 
1/(2Bd^2) & -1/2
\end{pmatrix}.
$$

{\em Step 3.}
Consider the function $H^s(x_1,y_1,\eps) := H^{s,\eps}(x_1,y_1)$ in three variables $x_1,y_1,\eps$ and the parameter $s$. The linear and quadratic parts of $H^0(x_1,y_1,\eps)$ vanish:
$H^0_1 (x,y,\eps) = 0$, since $a(0)=0$;
$H^0_2 (x,y,\eps) = 0$, since $a'(0)=0$ by Step~1.
By Lemma~\ref {lem:lin}~(a) for $k=3$, its cubic part 
$$
H^0_3 (x,y,\eps) = - \frac1d x^2 y + \frac12 a''(0) \eps^2 yd + A'(0) \eps y^2 d^2 + B^2 y^3 d^3
$$ 
is invariant under the linear map 
$$
(x,y,\eps) \mapsto (\alpha x + \beta y + P \eps, \gamma x + \delta y + Q \eps, \eps) 
= \frac12(x+3Bd^2 y + 2P\eps, \frac x{Bd^2} - y + 2Q\eps, 2\eps)
$$ 
for some $P,Q\in\R$ (here we substituted $A_1=B^2$, see Step~2). 

We want to express $P,Q$, $a''(0)$ in terms of $B$, $A'(0)$.
To this end, denote $z:=yBd^2$, $R := QBd^2$, $a_1 := \frac12 a''(0)d^2$, $A' := A'(0)d/B$. Then the cubic part
$$
Bd^3 \cdot H^0_3 (x,\frac z{Bd^2},\eps) = - x^2 z + a_1 \eps^2 z + A' \eps z^2 + z^3 
$$ 
is invariant under the linear map 
$$
(x,z,\eps) \mapsto 
\frac12(x+3 z + 2P\eps, x - z + 2R\eps, 2\eps).
$$ 
This yields the identity 
\begin{equation} \label {eq:id}
\begin{array} {l}
- x^2 z + a_1 \eps^2 z + A' \eps z^2 + z^3
\equiv
- \frac18 (x+3 z + 2P\eps)^2 (x - z + 2R\eps) \\
+ \frac12 a_1 \eps^2 (x - z + 2R\eps) 
+ \frac14 A' \eps (x - z + 2R\eps)^2 
+ \frac18 (x - z + 2R\eps)^3 .
\end{array}
\end{equation}
Differentiating this identity by $\eps$ at $\eps=0$ yields the identity
$$
A' z^2 \equiv - \frac P2 (x+3z) (x-z) - \frac R4 (x+3z)^2 + \frac14 A'(x-z)^2 + \frac{3R}4 (x-z)^2,
$$
which is equivalent to the identity
$$
0 \equiv - \frac P2 (x^2 + 2 xz - 3z^2)
+ \frac R2 (x^2 - 6 xz - 3 z^2)
+ \frac14 A' (x^2 - 2xz - 3 z^2).
$$
Equating the coefficients in front of $x^2, xz, z^2$ yields the system of three equations
$$
-P/2+R/2+A'/4 = 0, \quad
-P - 3R - A'/2=0, \quad
3P/2 - 3R/2 - 3A'/4 = 0,
$$
with a unique solution 
\begin{equation} \label{eq:PQ}
P=-R = A'/4.
\end{equation}

Equating the coefficients in front of $x\eps^2, z\eps^2$ in the identity~\eqref {eq:id} yields the system of two equations
$$
0 = -PR - \frac12P^2 + \frac{a_1}{2} + A'R + \frac32 R^2, \quad
a_1 = - 3 PR + \frac12 P^2 - \frac{a_1}2  - A'R  - \frac32 R^2.
$$
Substituting the values \eqref {eq:PQ} gives 
$a_1 = (A')^2/4$, yielding the desired expressions
$$
P = \frac{A'(0)d}{4B}, \quad 
Q = - \frac{A'(0)}{4B^2d}, \quad 
a''(0) = \frac{2a_1}{d^2} = \frac{A'(0)^2}{2B^2}.
$$

{\em Step 4.} 
One readily computes eigenvectors of the linear map 
$$
\begin{pmatrix}
x\\y\\ \eps
\end{pmatrix}
\mapsto 
\begin{pmatrix}
\alpha & \beta & P \\
\gamma & \delta & Q \\
0 & 0 & 1
\end{pmatrix}
\begin{pmatrix}
x\\y\\ \eps
\end{pmatrix}
= 
\begin{pmatrix}
1/2 & 3Bd^2/2 & A'(0)d/(4B) \\
1/(2Bd^2) & -1/2 & -A'(0)/(4B^2d) \\
0 & 0 & 1
\end{pmatrix}
\begin{pmatrix}
x\\y\\ \eps
\end{pmatrix} 
$$
with eigenvalues $1,-1,1$, namely, the columns of the matrix $M$ given below. 
This gives us the desired anti-symplectic linear change of coordinates $(x,y)\to(u,v)$
$$
\begin{pmatrix}
x\\y\\ \eps
\end{pmatrix}
=
M
\begin{pmatrix}
u\\v\\ \eps
\end{pmatrix},
\qquad 
M = \begin{pmatrix}
3/2 & -Bd^2/2 & A'(0)d/(8B) \\
1/(2Bd^2) & 1/2 & -A'(0)/(8B^2d) \\
0 & 0 & 1
\end{pmatrix},
$$
in which the self-map $\Phi^{0,\eps}$ transforms to the desired form 
$(u,v)\mapsto(u,-v)+O(u^2+v^2+\eps^2)$. 

Let us add the following function $R=R(y_1,\eps)$ to the reduced Hamiltonian:
$$
R=R(y_1,\eps) = \left(B(\eps)^2-A_1(\eps)\right) y_1^3 d^3
+ \left(\frac{A(\eps)^2}{4B(\eps)^2} - a(\eps)\right) y_1d 
= O(\eps) y_1^3 + O(\eps^3)y_1 
$$ 
(which has this estimate, due to the relations between coefficients, see above), and write the result in two coordinate systems
$$
(x,z) := (x,yB(\eps)d^2) = (x_1,y_1B(\eps)d^2) = \frac12 (3u-w+\mu,u+w-\mu), \ (u,w) := (u,v B(\eps)d^2),
$$
with parameters 
$$
(\sigma,\eps) := (sB(\eps)d^2, \eps), \qquad \mu  := \frac{A(\eps)d}{4B(\eps)}, \quad \widetilde B=B(\eps)d^2, \quad \widetilde\mu=\frac14A(\eps) d^3=\mu \widetilde B
$$
(where $B(0)\ne0$ by Step~2, $A(0)=0$ by assumption). We will get
$$
B(\eps)d^3 \cdot \left[ H^{s,\eps} (x,y) + R(y_1,\eps) \right] 
= - x^2 z + \sigma (x+z) + 4 \mu ^2 z + 4\mu  z^2 + z^3 + R_1
$$ 
$$
= w^2u - u^3 + \mu  (u^2 + w^2) + (2\sigma + \mu ^2) u - \mu ^3 + R_1, 
$$
$$
R_1 = O(y_1^4) + O(s y_1^2) + O(s^2) = O((u^2+v^2)^2) + O(\sigma(u^2+v^2)) + O(\sigma^2).
$$
Therefore the reduced Hamiltonian takes the desired form
$$
B(\eps)d^3 \cdot H^{s,\eps} (x,y) = w^2u - u^3 + \mu  (w^2 + u^2) + (2\sigma + \mu ^2) u - \mu ^3 
+ R_1 - B(\eps)d^3 \cdot R,
$$
$$
H^{s,\eps} (x,y) = \frac1d \left[ \widetilde B v^2u - \frac{u^3}{\widetilde B} + 
\widetilde\mu \left(v^2 + \frac{u^2}{\widetilde B^2}\right) + \left(2 s + \frac{\widetilde\mu^2}{\widetilde B^3}\right) u - \frac{\widetilde\mu^3}{\widetilde B^4} 
+ \frac{R_1}{\widetilde B} \right] - R,
$$
$$
R_1 - B(\eps)d^3 \cdot R = O(y_1^4) + O(s y_1^2) + O(s^2)
+ O(\eps y_1^3) + O(\eps^3 y_1), 
$$
and it is invariant under the self-map
$\Phi^{s,\eps}: (u,v)\mapsto (u,-v)+O(u^2+v^2+\eps^2)$.

{\em Step 5.}
Thus, the line $v=0$ is a fixed-point set of the linear operator $D\Phi^{0,0}$, and the reflection w.r.t. this line preserves the cubic part $H^{0,0}_3=w^2u - u^3$ of the reduced Hamiltonian (being even w.r.t. $w$).
The anti-symplectic self-map $\Phi^{0,0}$ leaves invariant each level curve $H^{0,0}=h$, in particular the singular level curve $H^{0,0}=0$, which consists of six separatrices emanating from the origin $O$ and dividing the 2-disk into six regions (sectors). Clearly, this self-map leaves invariant two of these sectors (denoted by $C^+,C^-$) containing the line $v=0$, and switches pairwise four other sectors. Let $C^+$ be the sector containing the ray $\{v=0, u>0\}$.
Hence, each level curve $H^{0,0}=h$ in this sector $C^+$ (with $h<0$ close to $0$) is connected, and it is invariant under $\Phi^{0,0}$ with reversing orientation, so it contains a unique fixed point $P_h^+\in C^+$. Similarly, we get a fixed point $P_h^-\in C^-$ (with $h>0$ close to $0$). Varying $h$, we get a curve segment $\Gamma$ parametrized as $\Gamma(t):=P_t^+$ for $t<0$, $\Gamma(t):=P_{t}^-$ for $t>0$, $\Gamma(0):=O$. By construction, this curve is the fixed point set of $\Phi^{0,0}:(u,v)\mapsto(\tilde u(u,v),\tilde v(u,v))$. 
To show that this curve is regular, note that it lies in the set given by the equation $\tilde v(u,v)=v$. This equation defines a regular curve $v=V(u)$ (for some smooth function $V(u)$) by the implicit function theorem. This curve contains $\Gamma$, hence coincides with it. 
Hence $\Gamma=\Fix(\Phi^{0,0})$, so its tangent vector at $O$ belongs to the fixed point set of the operator $D\Phi^{0,0}$, which is the line $v=0$. Hence $\Gamma$ is tangent to this line at $O$. 

As in the proof of Lemma \ref {lem:D2}, one shows that $\Gamma_{s,\eps} := \Fix(\Phi^{s,\eps})$ is a regular curve close to $\Gamma$, and $\Phi^{s,\eps}$ is an involution for any $(s,\eps)$ close to $(0,0)$. Lemma is proved.
\end{proof}

\subsection {Proof of Theorem \ref {thm:3}~(b)} \label {sec:proof:thm:3b}

For completing the proof of Theorem \ref {thm:3}~(b), let us study the bifurcation 
of the reduced Hamiltonian $H^{s,\eps}(x_1,y_1)$, which by Lemma~\ref {lem:D3} is reversible w.r.t. the involution $\Phi^{s,\eps}$.

{\em Step 1.}
By Lemma \ref {lem:D3}, we have $A_1=B^2>0$ in the unperturbed function 
$H^{0,0}(x,y) = -\frac1d x^2y + A_1 y^3 d^3$. So, it has an elliptic umbilic singularity $D_4^+$ at the origin, so it can be reduced to the form $f(u,w) = w^2u-u^3$ by a regular change of variables $(x,y)\to(u,w)$. This singularity has a 3-parameter universal unfolding (see, e.g., \cite[Proposition~7.4]{K06})
\begin{equation} \label {eq:unfold}
f^{\mu_1,\mu_2,\mu_3}(u,w) = w^2u - u^3 + \mu_1 (w^2 + u^2) + \mu_2 u + \mu_3 w,
\end{equation}
and we expressed (in Lemma \ref {lem:D3}) the reduced Hamiltonian through it:
\begin{equation} \label {eq:star} 
\begin{array} {l} \displaystyle
H^{s,\eps} (x_1,y_1) := H^\eps|_{\mathcal N_1^s} = \frac1B  G^{s_1,\delta_1} (u_1,w_1) + h.o.t., \\ \displaystyle
G^{s_1,\delta_1} (u_1,w_1) := f^{\delta_1/2, 2s_1 + \delta_1^2/4, 0} (u_1,w_1) = w_1^2u_1 - u_1^3 + \frac{\delta_1}2 (w_1^2+u_1^2) + (2s_1 + \frac{\delta_1^2}4) u_1,
\end{array}
\end{equation}
after some coordinate change $(x_1,y_1)\to(u_1,w_1)$ on the $2$-disk $x_2=d, S=0$ depending on the parameters $(s_1,\delta_1) := (s B, A(\eps) / (2B))$, where $u_1 := u/d$, $w_1 := w/d$. Note that $s_1 = \sigma / d^2$, $\delta_1 \sim A'(0)\eps / (2B) = 2\mu / d$.

{\em Step 2.}
Take a point $(s,\eps)=(s,0)$ close to the origin. Let us describe all critical points of $H^{s,0}$ and show how they are permuted by the anti-canonical involution $\Phi^{s,0}$.

All critical points of $H^{s,0}$ are given by the system of two equations $\partial_xH^{s,0}(x,y)=0$, $\partial_yH^{s,0}(x,y)=0$, i.e.,  
$$
-2x z + \sigma = 0, \quad
-x^2 + \sigma + 3z^2(1+R(z,\sigma)) = 0
$$
where $R(z,\sigma)=O(z)+O(\sigma)$.
The first equation gives $\sigma = 2xz$. Substituting into the second equation gives
$-x^2 + 2xz + 3z^2(1 + R(z,\sigma)) = 0$, i.e., 
$-(x-z)^2 + z^2(4 + 3R(z,\sigma))=0$. 
Using $R(0,0)=0$, we can write $x = z (1 \pm \sqrt{4+3R(z,\sigma)}).$
Substituting into the first equation yields
\begin{equation} \label {eq:sigma}
2z^2(1 \pm \sqrt{4+3R(z,\sigma)}) = \sigma, \quad
x = z (1 \pm \sqrt{4+3R(z,\sigma)})
\end{equation}
(with the same sign $\pm$). We have two cases.

{\em Case 1:} $\sigma = \widetilde Bs > 0$.
On one hand, the function $H^{s,0}|_{\Gamma_{s,0}}$ is close to $-u^3+2\sigma u$, so it has two critical points, denoted by $P_{s,0}^\pm$, which are automatically critical points of $H^{s,0}$ itself, since they lie on the ``symmetry axis'' $\Gamma_{s,0}$.
On the other hand, we have $\pm=+$ in \eqref {eq:sigma}, yielding exactly two critical points (thereby coinciding with $P_{s,0}^\pm \in \Gamma_{s,0} = \Fix(\Phi^{s,0})$):
\begin{equation} \label {eq:P}
z \sqrt{2+2\sqrt{4+3R(z,\sigma)}} = \pm \sqrt{\sigma}, \quad 
x = z (1 + \sqrt{4+3R(z,\sigma))}.
\end{equation}
These critical points are saddles, so similar pair of saddles $P_{s,\eps}^\pm$ exists and lies on the ``perturbed symmetry axis'' $\Gamma_{s,\eps} = \Fix(\Phi^{s,\eps})$ for any point $(s,\eps)$ belonging to some neighbourhood of the ray $\eps=0, Bs>0$.

{\em Case 2:} $\sigma = \widetilde Bs < 0$.
On one hand, the function $H^{s,0}|_{\Gamma_{s,0}}$ is close to $-u^3+2\sigma u$,
so it is strictly monotone (because its derivative is close to $-3u^2+2\sigma<0$), and hence it does not contain critical points of $H^{s,0}$, so all its critical points (if any) are not fixed under $\Phi^{s,0}$.
On the other hand, we have $\pm=-$ in \eqref {eq:sigma}, yielding exactly
two critical points denoted by $Q_{s,0}^\pm$:
\begin{equation} \label {eq:Q}
z \sqrt{2\sqrt{4+3R(z,\sigma)} - 2} = \pm \sqrt{-\sigma}, \quad  
x = z (1 - \sqrt{4+3R(z,\sigma)})
\end{equation}
(one can check that they are saddles). 
Hence, these two saddles lie outside the curve $\Gamma_{s,0}=\Fix(\Phi^{s,0})$.
So, they are switched by the involution $\Phi^{s,0}$.
Hence $H^{s,0}$ takes the same values at these two saddles.

Therefore similar pair of saddles $Q_{s,\eps}^\pm$ exists for any point $(s,\eps)$ belonging to some neighborhood of the ray $\eps=0, Bs<0$, moreover these saddles are switched by the involution $\Phi^{s,\eps}$, and hence satify the equality 
\begin{equation} \label {eq:QQ}
H^{s,\eps}(Q_{s,\eps}^+) = H^{s,\eps}(Q_{s,\eps}^-).
\end{equation}
This equality defines the following relation between the parameters $\mu_1,\mu_2,\mu_3$ of the universal unfolding \eqref {eq:unfold}:
\begin{equation} \label {eq:unfold:}
\mu_3=0,
\end{equation}
yielding a 2-parameter unfolding $f^{\mu_1,\mu_2,0}(u,w)$ of $D_4^+$ (with two parameters $\mu_1,\mu_2$). This unfolding is an even function w.r.t. the variable $w$, so it is reversible w.r.t. to the involution $(u,w)\mapsto(u,-w)$. Actually, it is a universal reversible unfolding of $D_4^+$ (see \cite{Hans} for another universal reversible unfolding of $D_4^+$).

{\em Step 3.}
Suppose that at least one of the inequalities $A'(0)\ne0$ and $a''(0)\ne0$ holds.
By Lemma~\ref {lem:D3}, these inequalities are equivalent (so, they simultaneously hold or don't hold). Then the change of parameters 
$(s,\eps)\to(s_1,\delta_1) = (Bs, A(\eps)/(2B(\eps))) \to (\mu_1,\mu_2) = 
(\delta_1/2,2s_1+\delta_1^2/4)$ is regular. So, the reduced Hamiltonian $H^{s,\eps}$ (see \eqref {eq:star}) is obtained from the universal reversible unfolding $G^{s_1,\delta_1}(u_1,v_1) = f^{\delta_1/2,2s_1+\delta_1^2/4,0}(u_1,v_1)$ of $D_4^+$ (see \eqref {eq:unfold}, \eqref {eq:unfold:}) by some local diffeomorphic transformations of parameters and variables.

Theorem \ref {thm:3}~(b) is proved.

\subsection{Bifurcation diagrams, phase portraits and structural stability} \label {sec:BD}

\begin{figure}[ht!]
\includegraphics[width=1.0\textwidth]{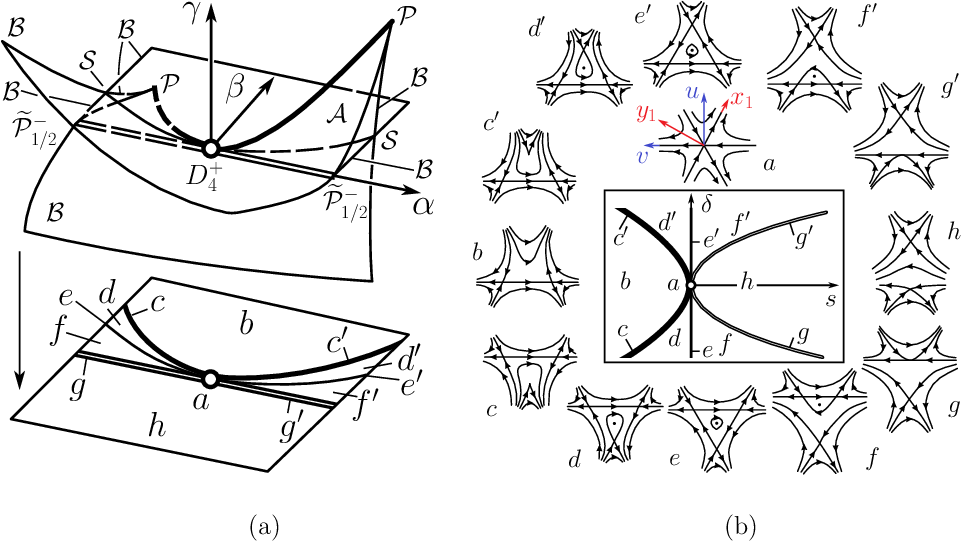}
\caption{The universal reversible unfolding $G^{s,\delta}(u,v)$ of the elliptic reversible umbilic $D_4^+$ (exhibited by the reduced Hamiltonian \eqref {eq:star} at the 1-dimensional orbit $\mathcal O_1$): 
(a) local bifurcation diagram (a ``triangle flip'') in the space $(\alpha,\beta,\gamma)=(\delta,\delta^2-2s,g+\delta s)$ and caustic in the plane $(\alpha,\beta)$;
local singularity types at the vertex ($D_4^+$), 
on edges ($\mathcal P, \widetilde{\mathcal P}_{1/2}^-$ and $\mathcal S$)
and faces ($\mathcal A$ and $\mathcal B$);
(b) local phase portraits depending on the subset $a,b,c,c',\dots,h$ of the plane to which the point $(s,\delta)$ belongs; a saddle connection exists for all $(s,\delta)\in b$}
\label{fig:3}
\end{figure}

The local bifurcation diagram in the $(g,s,\delta)$-space for the reduced system, i.e., for the reversible unfolding $G^{s,\delta}(u,v)$ of $D_4^+$, see~\eqref {eq:star}, is shown in Fig.~\ref {fig:3}a. It has the shape of a ``triangle flip''.

Phase portraits for the reversible unfolding of $D_4^+$ were constructed in \cite{Hans}, see Fig.~\ref {fig:3}b, depending on the point $(s,\eps)$.
In these phase portraits, we see four families of critical points \eqref {eq:P}, \eqref {eq:Q} described in Sec.~\ref {sec:proof:thm:3b}: a pair of symmetric saddles $Q_{s,\eps}^\pm$ (switched by $\Phi^{s,\eps}$) and at most two critical points $P_{s,\eps}^\pm$ lying on the symmetry axis $\Gamma_{s,\eps} = \Fix(\Phi^{s,\eps})$. So, there are no other critical points of the reduced system.

In the plane $(s,\delta)$, Fig.~\ref {fig:3}b shows the caustic (the catastrophe set) of $G^{s,\delta}$, which consists of points at which the phase portrait of the reduced Hamiltonian $G^{s,\delta}$ changes. This caustic is the union of the parabolas 
$\{s=\delta^2/2\}=\{\beta=0\}$ (a Hamiltonian hyperbolic pitchfork bifurcation), 
$\{s=0\}$ (three saddles on one level of the reduced Hamiltonian, the self-intersection line of the bifurcation diagram, a rank-0 saddle-saddle at $\delta\ne0$), and
$\{s=-\delta^2/6\}$ (a parabolic singularity~\cite{BGK}, the projection of the cuspidal edge of the bifurcation diagram to the $(s,\delta)$-plane).

Let us prove properties of their local bifurcation diagrams stated after Theorem~\ref {thm:1}.
For $\mathcal{KL}_{1:1}$ they are proved in \cite[Sec.~2.3]{KL}. So, we further consider $\mathcal{KL}_{1:1}^\triangle$.

We have four reduced systems, for the four orbits $\mathcal O_i$. 
Their bifurcation diagrams $\Sigma_i$ coincide ($\Sigma_1 = \dots = \Sigma_4$), since the (locally existing) involutions $\tau_\pm$ commute and permute the four orbits $\mathcal O_i$ in such a way that each of them is mapped to any other.
We want to check that these bifurcation diagrams $\Sigma_i$ coincide with the bifurcation diagram $\Sigma$ of the momentum map $(H^\eps,F^\eps)$. 
Obviously $\Sigma \supseteq \Sigma_1$.
So, it suffices to check the inverse inclusion $\Sigma \subseteq \Sigma_1$.
To this end, suppose that $F^\eps=S$, so $H^\eps$ is a function of $(S,X,Y,Z)$. Then $\Sigma$ is the union of $\Sigma_1$ and the image of the set $\{S=X=Y=Z=0\}$ under the momentum map. The latter coincides with the image of the origin $O$, i.e., with the line $h=s=0$ in the $(h,s,\eps)$-space. But this line is the self-intersection line of $\Sigma_1$, hence the desired inclusion $\Sigma\subseteq\Sigma_1$ holds true.

\begin{figure}[ht!]
\includegraphics[width=1.0\textwidth]{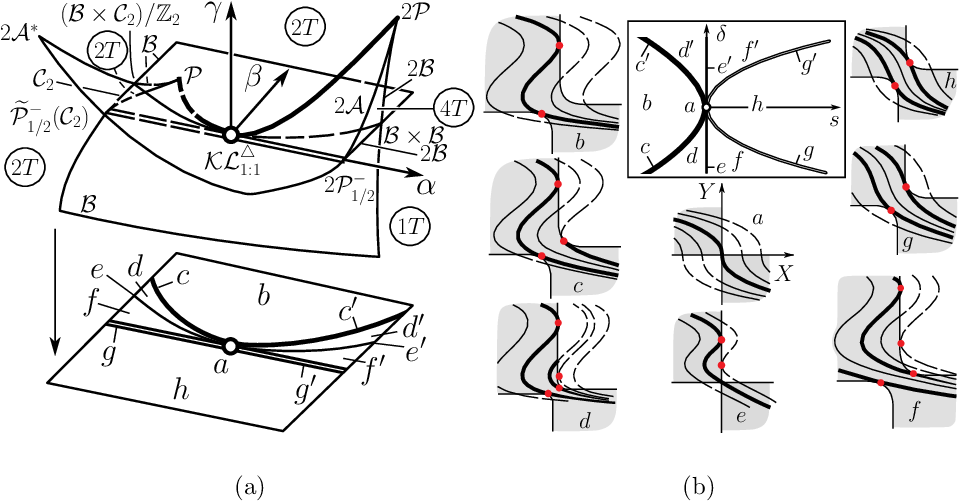}
\caption{The $\mathcal{KL}_{1:1}^\triangle$ bifurcation:
(a) bifurcation diagram $\Sigma$ (a ``triangle flip'') in the space $(\alpha,\beta,\gamma)=(\delta,\delta^2-2s,g+\delta s)$ and caustic in the plane $(\alpha,\beta)$;
semi-global singularity types at the vertex ($\mathcal{KL}_{1:1}^\triangle$), 
on edges ($\mathcal P, \mathcal P_{1/2}^-, \widetilde{\mathcal P}_{1/2}^-(\mathcal C_2)$, $\mathcal B\times \mathcal B$ and $(\mathcal B\times\mathcal C_2)/\mathbb Z_2$)
and faces ($\mathcal A, \mathcal B, \mathcal A^*$ and $\mathcal C_2$);
the number of Liouville tori (e.g., ``$2T$'' inside a circle) in the preimage of a point $(\alpha,\beta,\gamma)\not\in\Sigma$ from each ``chamber'' in the complement of the bifurcation diagram;
(b) projections of the cone or hyperboloid $4XY + Z^2 = s^2$ on the plane $(X,Y)$ with its foliation by level curves of the fully reduced Hamiltonian $G^\delta|_{\{4XY + Z^2 = s^2\}}$ (see Remark~\ref {rem:pp}), depending on the subset $a,b,c,c',\dots,h$ of the plane to which the point $(s,\delta)$ belongs} 
\label{fig:4}
\end{figure}

Thus, for the $\mathcal{KL}_{1:1}^\triangle$ bifurcation, the bifurcation diagram $\Sigma$ in the $(g,s,\delta)$-space of the standard momentum map $(x_1,x_2,y_1,y_2,\delta)\mapsto(G^\delta,S,\delta)$ coincides with the bifurcation diagram $\Sigma_1$ of the reduced system. So, it has the shape of a ``triangle flip'' 
(see Fig.~\ref {fig:3}a). In Fig.~\ref {fig:4}a, we show the bifurcation diagram $\Sigma$ decorated with semi-global singularity types on its vertex, edges and faces, as well as the number of Liouville tori in the preimage of any point $(g,s,\delta)\not\in\Sigma$ under the momentum map.

Fig.~\ref {fig:4}b shows projections of the cone or hyperboloid $4XY + Z^2 = s^2$ on the plane $(X,Y)$ with its foliation by level lines of the fully reduced Hamiltonian $G^\delta|_{\{4XY + Z^2 = s^2\}}$, and thereby provides phase portraits of the fully reduced system (see Remark~\ref {rem:pp}). It is interesting to compare these phase portraits with the portraits constructed above (see Fig.~\ref {fig:3}b).

For justifying Theorem~\ref {thm:1}~(b), denote $\delta_1 = \delta_1(\eps) := A(\eps)/(2B)$ as in~\eqref {eq:star}. 
By Theorem~\ref {thm:3}~(b), we have the relations $A_1=B^2>0$ and $a(\eps)\sim \delta_1(\eps)^2$ as $\eps\to0$. 
We can and will assume that $B>0$ (see Sec.~\ref {sec:proof:global}, Step~1). 
Using the scaling change of variables $(\widetilde S,\widetilde X,\widetilde Y,\widetilde Z)=B\cdot(S,X,Y,Z)$ (or $\widetilde x_i=Bx_i$) and $\widetilde H^\eps = B(H^\eps-\lambda(\eps)S - C(\eps)S^2-D_1(\eps)S^3)$, $\widetilde F^\eps = BF^\eps$, we obtain 
$$
\widetilde H^\eps = B[X + a(\eps)Y + A(\eps)Y^2 + BSY + A_1(\eps)Y^3 + \dots]
= H_*^\eps + O(\widetilde Y^2\widetilde S) + O(\widetilde Y\widetilde S^2) + o_6, \
\widetilde F^\eps = \widetilde S + o_6
$$
where the truncated Hamiltonian has the desired form 
$$ 
H_*^\eps=\widetilde X + \delta_1^2 \widetilde Y + 2\delta_1\widetilde Y^2 + \widetilde S \widetilde Y + \widetilde Y^3 
= \widetilde X + (\widetilde Y + \delta_1)^2 \widetilde Y + \widetilde S \widetilde Y 
= G^{\delta_1} (\widetilde Y,\widetilde S).
$$
One checks that the reduced Hamiltonian $H^\eps_*|_{\mathcal N_1^s}$ corresponding to the truncated momentum map $(H_*^\eps,S)$ satisfies the condition \eqref {eq:QQ} (so, it is reversible, see Lemma \ref {lem:revers}). Hence its bifurcation diagram and phase portraits are homeomorphic to those corresponding to the reversible unfolding of $D_4^+$ (see Fig.~\ref {fig:3}), so they are topologically the same as those for the 
reduced Hamiltonian $H^\eps|_{\mathcal N_1^s}$ itself.
As we showed, the bifurcation diagram of the momentum map coincides with that of the reduced system.
One easily checks that phase portraits of the fully reduced system are topologically the same for the momentum map $(H^\eps,F^\eps)$ and for the truncated momentum map $(H^\eps_*,S)$ (see Fig.~\ref {fig:4}b and Remark \ref {rem:pp}). The rest of the proof is similar to~\cite{Meer,Meer96}, \cite[Sec.~A.4]{KL}. 
More specifically, one shows that there exist analytic regular changes of parameter $\eps\to\delta(\eps)$ (in fact, $\delta(\eps) \sim \delta_1(\eps)$ as $\eps\to0$), variables (preserving the Hamiltonian vector field $X_S$ generated by $S$) and the momentum map $(H^\eps,F^\eps)\to(h(H^\eps,F^\eps,\eps),f(H^\eps,F^\eps,\eps))$ transforming the momentum map $(H^\eps,F^\eps)$ to the desired standard form $(G^\delta,S)$.

Structural stability of (local or semi-global) bifurcations $\mathcal{KL}_{1:1}$ with $\ell=1$ and semi-global bifurcation $\mathcal{KL}_{1:1}^\triangle$ follows from their local and semi-global descriptions in Theorems \ref {thm:1} and \ref {thm:2}.

\subsection {Proof of Theorem \ref {thm:2}~(b)} \label {sec:proof:global}

We will prove Theorem \ref {thm:2}~(b) in four steps.

{\em Step 1.}
Suppose that $A=0$ and there exists a homoclinic orbit.
By Lemma~\ref {lem:D3}, we have $B\ne0$. Note that the the anti-symplectic transformation 
$(S,Z)\to-(S,Z)$ or $(x_1,y_2)\to-(x_1,y_2)$ changes the sign of $B$; i.e., we
can assume that $B > 0$.

Consider the ``positive half'' of the curve $\Gamma=\Fix(\Phi^{0,0})$ from Lemma \ref {lem:D3}, i.e., $\Gamma^+ := \{v=V(u), u>0\}$ (the positive ray of the reflection line). By this lemma, it is directed along the vector $\partial_u = \frac32\partial_{x_1} + \frac1{2B}\partial_{y_1}$.
This curve $\Gamma^+$ and six separatrices of the reduced system on the 2-disk $\mathcal N_1^0=\{x_2=d, S=0\}$ (see \eqref {eq:star:1:triag}) are attached to the origin in the following cyclic order (counter-clockwise):
\begin{equation} \label {eq:star:1:triag:}
\Gamma^+, \quad
L_1^{+,+},\quad 
L_1^{+,-},\quad
W^s_-,\quad
L_1^{-,+},\quad 
L_1^{-,-},\quad
W^s_+ 
\end{equation}
forming a ``star'' on the 2-disk $\mathcal N_1^0$.
Now we apply the involutions $\tau_\pm$ to the $2$-disk $\mathcal N_1^0$ containing the ``star'' \eqref {eq:star:1:triag:}. 
We will get all other $2$-disks $\mathcal N_i^0$ ($i=2,3,4$) together with the corresponding ``stars'' (the images of the ``star'' \eqref {eq:star:1:triag:}) 
in the following cyclic order (counter-clockwise):
\begin{equation} \label {eq:star:2:triag:}
\tau_+(\Gamma^+), \quad 
W^u_+,\quad
L_1^{-,+},\quad
L_1^{-,-},\quad 
W^u_-,\quad
L_1^{+,+},\quad
L_1^{+,-}
\end{equation}
forming the ``star'' on the 2-disk $\mathcal N_2^0$;
\begin{equation} \label {eq:star:3:triag:}
\tau_-(\Gamma^+), \quad 
W^u_-,\quad
L_1^{-,+},\quad
L_1^{-,-},\quad 
W^u_+,\quad
L_1^{+,+},\quad
L_1^{+,-}
\end{equation}
forming the ``star'' on the 2-disk $\mathcal N_3^0$;
\begin{equation} \label {eq:star:4:triag:}
\tau_+\circ\tau_-(\Gamma^+), \quad 
L_1^{+,+},\quad 
L_1^{+,-},\quad
W^s_+,\quad
L_1^{-,+},\quad 
L_1^{-,-},\quad
W^s_-
\end{equation}
forming the ``star'' on the 2-disk $\mathcal N_4^0$.

To get \eqref {eq:star:2:triag:} from \eqref {eq:star:1:triag:}, we took into account that 
$L_1^{\sgn Y,\sgn Z}$, 
$W^s_{\sgn x_1}$, 
$W^u_{\sgn y_2}$, furthermore $\tau_+$ preserves $S,X,Y$, sends $Z$ to $-Z$ and switches 
$(x_1,x_2)\longleftrightarrow(y_2,y_1)$, so it switches 
$L_1^{\eta,+}\longleftrightarrow L_1^{\eta,-}$ and 
$W^s_\eta\longleftrightarrow W^u_\eta$ (for each $\eta=\pm$). Since $\tau_+$ reverses orientation of the 2-disks, we changed the cyclic order to the opposit after applying $\tau_+$ to \eqref {eq:star:1:triag:}.

To get \eqref {eq:star:3:triag:}, \eqref {eq:star:4:triag:} from \eqref {eq:star:2:triag:}, \eqref {eq:star:1:triag:}, we took into account that 
$\tau_+\circ\tau_-:(x,y)\to-(x,y)$ preserves each $L_1^{\eta_1,\eta_2}$ and
switches $W^s_+\longleftrightarrow W^s_-$ and $W^u_+\longleftrightarrow W^u_-$.

Similarly to Case $A\ne0$, an analog of Lemma~\ref {lem:stars} holds true for \eqref {eq:star:1:triag:}--\eqref {eq:star:4:triag:}.

{\em Step 2.}
Let us study the semi-global structure of the singular fiber $L^0 = \{H^0=0,\ S=0\}$ near its 1-dimensional orbits $a,b$, which are homoclinic orbits. 
Using the analog of Lemma~\ref {lem:stars} for \eqref {eq:star:1:triag:}--\eqref {eq:star:4:triag:}, we will describe the way how 2-dimensional (semi-global) orbits (oriented with the bi-vectorfield $ad_S\wedge ad_X$) are attached to the homoclinic orbits. 

We have two cases.

{\em Case $(-)$:} homoclinic orbits $a,b$ satisfy $a\supset \mathcal O_1 \cup \mathcal O_2$, $b\supset \mathcal O_3 \cup \mathcal O_4$.

Let us take a 2-dimensional local orbit, say $W^u_-$, take its (semi-global) orbit near the 2-disk $y_1=d, S=0$ (i.e., $\mathcal N_2^0$), and walk along its boundary untill coming back. We will get a closed path (describing a boundary circle of the 2-dimensional orbit) 
realizing the following (cyclic) schema:\\
1) $W^u_-\cap \mathcal N_2^0$, $ad_S$, homoclinic $a$,
$L_1^{-,+}\cap \mathcal N_1^0$, $ad_S$,
$L_1^{-,+}\cap \mathcal N_3^0$, $ad_S$, homoclinic $b$, 
$L_1^{+,-}\cap \mathcal N_4^0$, $ad_S$, 
$L_1^{+,-}\cap \mathcal N_3^0$, $ad_S$, homoclinic $b$, \\
2) $W^s_-\cap \mathcal N_4^0$, turn right, $-ad_X$, turn right, \\
3) $W^s_-\cap \mathcal N_1^0$, $-ad_S$, homoclinic $a^{-1}$,
$L_1^{-,-}\cap \mathcal N_2^0$, $-ad_S$,
$L_1^{-,-}\cap \mathcal N_4^0$, $-ad_S$, homoclinic $b^{-1}$, 
$L_1^{+,+}\cap \mathcal N_3^0$, $-ad_S$, 
$L_1^{+,+}\cap \mathcal N_4^0$, $-ad_S$, homoclinic $b^{-1}$, \\
4) $W^u_-\cap \mathcal N_3^0$, turn right, $ad_X$, turn right,\\
yielding the (cyclic) word $ab^2a^{-1}b^{-2}$.

Choosing one of the other four 2-dimensional local orbits $W^u_+, L_1^{-,+}, L_1^{+,-}, L_1^{+,+}$ near the same 2-disk $\mathcal N_2^0$ (see \eqref {eq:star:2:triag:}), say $W^u_+$, let us perform a similar walking along the boundary circle of a 2-dimensional orbit. 
We will get a closed path 
realizing the following (cyclic) schema:\\
1) $W^u_+\cap \mathcal N_2^0$, $ad_S$, homoclinic $a$,
$L_1^{+,+}\cap \mathcal N_1^0$, $ad_S$,
$L_1^{+,+}\cap \mathcal N_2^0$, $ad_S$, homoclinic $a$, 
$L_1^{-,-}\cap \mathcal N_1^0$, $ad_S$, 
$L_1^{-,-}\cap \mathcal N_3^0$, $ad_S$, homoclinic $b$, \\
2) $W^s_+\cap \mathcal N_4^0$, turn right, $-ad_X$, turn right, \\
3) $W^s_+\cap \mathcal N_1^0$, $-ad_S$, homoclinic $a^{-1}$,
$L_1^{+,-}\cap \mathcal N_2^0$, $-ad_S$,
$L_1^{+,-}\cap \mathcal N_1^0$, $-ad_S$, homoclinic $a^{-1}$, 
$L_1^{-,+}\cap \mathcal N_2^0$, $-ad_S$, 
$L_1^{-,+}\cap \mathcal N_4^0$, $-ad_S$, homoclinic $b^{-1}$, \\
4) $W^u_+\cap \mathcal N_3^0$, turn right, $ad_X$, turn right,\\
yielding the (cyclic) word $(a^2ba^{-2}b^{-1})^{-1} = ba^2b^{-1}a^{-2}$ (we took the inverse, since we turned right, meaning that we walked clockwise, rather than counter-clockwise).

{\em Case $(+)$:} homoclinic orbits $a,b$ satisfy $a\supset \mathcal O_1 \cup \mathcal O_3$, $b\supset \mathcal O_2 \cup \mathcal O_4$.

As in the previous case, we take a 2-dimensional local orbit, say $W^u_+$, take its (semi-global) orbit near the 2-disk $y_1=-d, S=0$ (i.e., $\mathcal N_3^0$), and walk along its boundary untill coming back. We will get a closed path 
(describing the boundary circle of the 2-dimensional orbit) 
realizing the following (cyclic) schema:\\
1) $W^u_+\cap \mathcal N_3^0$, $ad_S$, homoclinic $a$,
$L_1^{-,+}\cap \mathcal N_1^0$, $ad_S$,
$L_1^{-,+}\cap \mathcal N_3^0$, $ad_S$, homoclinic $a$, 
$L_1^{+,-}\cap \mathcal N_1^0$, $ad_S$, 
$L_1^{+,-}\cap \mathcal N_2^0$, $ad_S$, homoclinic $b$, \\
2) $W^s_-\cap \mathcal N_4^0$, turn left, $ad_X$, turn left, \\
3) $W^s_-\cap \mathcal N_1^0$, $-ad_S$, homoclinic $a^{-1}$,
$L_1^{-,-}\cap \mathcal N_3^0$, $-ad_S$,
$L_1^{-,-}\cap \mathcal N_1^0$, $-ad_S$, homoclinic $a^{-1}$, 
$L_1^{+,+}\cap \mathcal N_3^0$, $-ad_S$, 
$L_1^{+,+}\cap \mathcal N_4^0$, $-ad_S$, homoclinic $b^{-1}$, \\
4) $W^u_+\cap \mathcal N_2^0$, turn left, $-ad_X$, turn left,\\
yielding the (cyclic) word $a^2ba^{-2}b^{-1}$.

Choosing one of the other four 2-dimensional local orbits $W^u_-, L_1^{-,+}, L_1^{+,-}, L_1^{+,+}$ near the same 2-disk $\mathcal N_3^0$ (see \eqref {eq:star:3:}), say $W^u_-$, let us perform a similar walking along the boundary circle of a 2-dimensional orbit. 
We will get a closed path realizing the following (cyclic) schema:\\
1) $W^u_-\cap \mathcal N_3^0$, $ad_S$, homoclinic $a$,
$L_1^{+,+}\cap \mathcal N_1^0$, $ad_S$,
$L_1^{+,+}\cap \mathcal N_2^0$, $ad_S$, homoclinic $b$, 
$L_1^{-,-}\cap \mathcal N_4^0$, $ad_S$, 
$L_1^{-,-}\cap \mathcal N_2^0$, $ad_S$, homoclinic $b$, \\
2) $W^s_+\cap \mathcal N_4^0$, turn right, $-ad_X$, turn right, \\
3) $W^s_+\cap \mathcal N_1^0$, $-ad_S$, homoclinic $a^{-1}$,
$L_1^{+,-}\cap \mathcal N_3^0$, $-ad_S$,
$L_1^{+,-}\cap \mathcal N_4^0$, $-ad_S$, homoclinic $b^{-1}$, 
$L_1^{-,+}\cap \mathcal N_2^0$, $-ad_S$, 
$L_1^{-,+}\cap \mathcal N_4^0$, $-ad_S$, homoclinic $b^{-1}$, \\
4) $W^u_-\cap \mathcal N_2^0$, turn right, $ad_X$, turn right,\\
yielding the (cyclic) word $(ab^2a^{-1}b^{-2})^{-1} = b^2ab^{-2}a^{-1}$ (we took the inverse, since we turned right, meaning that we walked clockwise, rather than counter-clockwise).

{\em Step 3.} Now, we should determine topology of the 2-dimensional (semi-global) orbits in the singular fiber $L^0=\{H^0=0, S=0\}$. By the same arguments as in the proof of Theorem~\ref {thm:2}~(a), Step 3 (see Sec.~\ref {sec:proof:thm:2a}), they are homeomorphic to the open 2-disk.

{\em Step 4.} Finally, if we have two semi-global bifurcations with $\delta(\eps)\sim b_i\eps$, $b_i\ne0$, then they are semi-globally $C^\infty$-smoothly equivalent. This is derived from Theorem~\ref {thm:1}~(b) similarly to Step 4 of the proof of Theorem \ref {thm:2}~(a).

Theorem \ref {thm:2}~(b) is proved.

\section{Kovalevskaya top}\label{Koval}

As is known \cite{Khar,O,BF}, the classical Kovalevskaya case of integrability of a rigid body movement with a fixed
point is described by the following Hamiltonian system on the Lie algebra
$e(3)^*$. Consider the motion of a rigid body with a fixed
point in the gravity field. Lie algebra $e(3)^*$ is represented as the vector space
$\mathbb R^6$ with coordinates $(S_1,S_2,S_3, r_1,r_2,r_3)$ and the Poisson
brackets
$$
\{S_i, S_j\} = e_{ijk}S_k,\; \{r_i, r_j\} = 0,\; \{S_i, r_j\} = \{r_i, S_j\} = e_{ijk}r_k,
$$
where $\{i,j,k\} = \{1,2,3\}$, and $e_{ijk}$ is either the sign of the permutation
$(i, j, k)$, if all the $i, j, k$ are different, or zero otherwise. If the principle moments
of inertia $(I_1, I_2, I_3)$ of the rigid body are proportional to the vector $(2, 2, 1)$
and the center of masses lies in the plane perpendicular to the symmetry axis, the rigid body
is called the Kovalevskaya top. The corresponding Hamiltonian system is integrable, with first
integrals
\begin{equation}\label{int}
\begin{array}{l}
H = \frac12(S_1^2 + S_2^2 + 2S_3^2) + r_1, \;\displaystyle{
K = \left(\frac{S_1^2 - S_2^2}{2} - r_1\right)^2 + (S_1S_2 - r_2)^2},\\f_1 = r_1^2 + r_2^2 + r_3^2,\;
f_2 = S_1r_1 + S_2r_2 + S_3r_3.
\end{array}
\end{equation}
Using these coordinates the related Hamiltonian equations $\dot X = J\nabla H$
with the matrix $J$ of the Poisson structure in $\mathbb R^6=\{(S,r)\}$ is written
down as
\begin{equation}\label{Kov}\begin{array}{l}
\dot S_1 = -S_2S_3,\;\dot S_2 = S_1S_3 - r_3,\;\dot S_3 = r_2,\\
\dot r_1 = r_3S_2 - 2r_2S_3,\;\dot r_2 = 2r_1S_3 - r_3S_1,\;\dot r_3 = r_2S_1 - r_1S_2,\\
\mbox{where\;}J = \begin{pmatrix}L(S)&L(r)\\L(r)&0\end{pmatrix},\;L(x)=
\begin{pmatrix}0&x_3&-x_2\\-x_3&0&x_1\\x_2&-x_1&0\end{pmatrix}.
\end{array}
\end{equation}
Here $H$ is the Hamilton function, $K$ is an additional first integral, $f_i,$ $i=1,2,$ are
Casimir functions of the Poisson structure $\{G,f_i\} \equiv 0$ for any function $G$.
Joint levels of the Casimir functions 
$$
M^4_g = \{f_1 = 1,\; f_2 = g\}
$$
are invariant symplectic
submanifolds, where $g\in \mathbb R$ is the so-called ``area constant'' regarded as a parameter of
the system. Any such manifold is diffeomorphic to the manifold $T^*S^2$ (cotangent space over
the sphere $S^2$) and also, in a standard way, to $TS^2$ (tangent space over the sphere $S^2$).
This identification is the most transparent for $g=0$, when the standard inclusion of $TS^2$
into $\R^6 = \R^3\times\R^3$ is achieved by identifying $TS^2$ with the set of all
tangent planes to the standard unit sphere in $\R^3$ with coordinates $(r_1,r_2,r_3)$
under the standard Riemannian metric given by the coordinates.
For $g\ne 0$ the identification with the case $g=0$ is given by the projection of the plane
$S_1r_1+S_2r_2+S_3r_3 = g$ to the tangent plane at the same $T_rS^2 \subset \R^3$ along
the normal unit vector $r$.

\subsection{Global involutions $i_2,i_3$ and equilibria of the Kovalevskaya top} \label {sec:6:1}

The Hamiltonian system obtained is also reversible on any $M^4_g$ w.r.t. two commuting
involutions:
$$\begin{array}{l}
i_2: (S_1,S_2,S_3, r_1,r_2,r_3)\to (S_1,-S_2,S_3, r_1,-r_2,r_3),\\
i_3: (S_1,S_2,S_3, r_1,r_2,r_3)\to (S_1,S_2,-S_3, r_1,r_2,-r_3),
\end{array}$$
the involution fixed point set for them is either the submanifold $S_2 = 0, r_2 =0$ or
$S_3 = 0, r_3 =0$. The composition $i_2\circ i_3$ is an involutory symmetry of the system.
The intersections of $M^4_g$ with these submanifolds are cylinders that
can be seen in coordinates $(S_1,S_2,0,r_1,r_2,0)$, using relations $f_1 = 1$ and $f_2 = g$,
hence coordinates $(\theta, b)$ on the cylinder for $i_3$ are given as
$$
r_1 = \cos\theta,\;r_2=\sin\theta,\;S_1=g\cos\theta - b\sin\theta,\;S_2=g\sin\theta +
b\cos\theta,
$$
and $i_2$ acts on this cylinder as $(\theta,b)\to(2\pi-\theta,-b)$.
The similar holds true for the other cylinder. The intersection of these cylinders 
consists of two points 
\begin{equation} \label {eq:P:pm}
P_\pm = (\pm g,0,0,\pm 1,0,0)
\end{equation}
(the signs are either both upper or both lower ones), which are fixed under both involutions, hence being rank-0 points.

Let us find first equilibria of the system. They belong to the invariant
leaf $f_1=1, f_2 =g$ and are zeroes of the r.h.s. Thus, we get that they are
given as $r_2=0$ and either $S_3 =0,$ then $r_3=S_2=0$ and $r_1 = \pm 1, S_1 = \pm
g$, or $S_2 =0, S_3\ne 0$, then we come to the system
$$
\frac14 S_1^4 + S_1^2S_3^2 = 1,\;\frac12 S_1^3 + S_1S_3^2 =g,
$$
from where we obtain the equation $S_1^4 -4gS_1 + 4 =0$ and the inequality $S_1^2\le2$. The number of its
real roots depends on $g$. The multiple roots can exist if $g=\pm g_*$ where $g_*^2 =
8/(3\sqrt{3}).$ The equation preserves under the transformation $(S_1,g) \to
-(S_1,g)$, hence we may consider $g\ge 0.$ Thus, we see that no real roots
exist if $0\le g < g_*$, and two real simple roots exist if $ g > g_*$, furthermore both roots satisfy the inequality $S_1^2\le2$ if $g_* < g < \sqrt2$, whereas only one root satisfies it if $g > \sqrt2$. 
So, we come to the conclusion:
\\
{\it there are always two equilibria $P_\pm$ (see \eqref {eq:P:pm}), their types depend on $g$; no other equilibria exist at $g^2 < g_*$, but four new equilibria arise when $g_*^2 < g^2 < 2$, and two of them remain and the other two disappear when $g^2>2$.}
In particular, the topology of the levels $H=h$ do not change when $h$ varies within intervals whose extreme points correspond to critical levels of $H$.

\begin{figure}[ht!]
\includegraphics[width=1.0\textwidth]{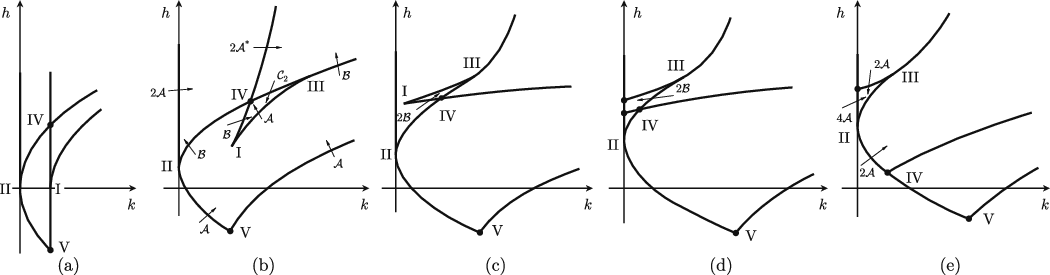}
\caption{Bifurcation diagrams in the plane $(k,h)$ and singularity types for the Kovalevskaya top with 
(a) $g=0$, 
(b) $0<g^2<1$,
(c) $1<g^2<8/(3\sqrt3)$,
(d) $8/(3\sqrt3)<g^2<2$,
(e) $g^2>2$.
A triangle-flipping bifurcation $\mathcal{KL}_{1:1}^\triangle$ at $g=1$ (bifurcation b $\to$ c)}
\label{fig:5}
\end{figure}

Bifurcation diagrams and their changes (moves) under varying the value $g$ were first described by M.P.~Kharlamov \cite{Khar83,Khar} (see Fig.~\ref {fig:5}). There all bifurcation values of $g$ were marked but no a description of the phase portraits and explanations of these bifurcations were presented. The transitions through values $g=1$, $g=g_*$ and $g=\sqrt{2}$ definitely require such explanations.

\subsection {Determining types of equilibria. Bifurcation through $g=g_*$} \label{sec:6:2}

Let us determine the types of equilibria $P_\pm$. 

The equilibrium $P_-$ ($H(P_-)= g^2/2 - 1,$ $K(P_-)= (g^2/2 +1)^2$) is an elliptic point
(with eigenvalues $\pm i\sqrt{2+g^2},\pm i$) for all $g$. The point $P_-$ is the minimum
point for $H$ on the manifold $M^4_g$ (its image $(H(P_-),K(P_-))$ under the momentum map is the point V in Fig.~\ref {fig:5}). 

Two pairs of symmetric equilibria $R^\pm_k$ ($R^\pm_k = i_2(R^\pm_k)$, $R^-_k = i_3(R^+_k)$), $k=1,2,$
which arise at $g = g_*$ (on the level $H = \sqrt{3}$, $K=0$) from two equilibria
$(S,r)=((4/3)^{1/4},0,\pm 3^{-1/4}, 3^{-1/2}, 0,\pm\sqrt{2/3}) =: R^\pm$ having a pair of zero eigenvalues (a symmetric pair for involution $i_3$), are center-centers $R^\pm_2$ and saddle-centers $R^\pm_1$ for $g_* < g < \sqrt2$. 
One can show that: 
\\
{\em the pair of functions $H,K$ can locally near the equilibrium $R^+$ when the parameter $g$ passes through $g=g_*$ be reduced, by some (non-linear, not necessarily symplectic) regular local coordinate transformation (depending on $\eps:=g-g_*$), to the form 
\begin{equation} \label {eq:HK}
(H,K) = (h(G^{\delta(\eps)},S,\eps), k(G^{\delta(\eps)},S,\eps))
\end{equation}
for some real-analytic functions $h(G,S,\eps),k(G,S,\eps)$ and $\delta(\eps)$ such that $h(0,0,0)=k(0,0,0)=\delta(0)=0$, $\frac{\partial(h,k)}{\partial(G,S)}(0,0,0)\ne0$,
where $G^\delta$ is the following standard function:
$$
G^\delta = p_1^2 + q_1^3 + (S-\delta) q_1, \qquad S = \frac12(p_2^2+q_2^2),
$$
$\delta$ is a detuning parameter, which should be replaced with the analytic function $\delta(\eps)$. The anti-canonical involution $i_2$ has the form 
$$
i_2(p_1,p_2,q_1,q_2)=(-p_1,-p_2,q_1,q_2).
$$
}
So, this is a local bifurcation through a {\em non-semisimple elliptic $0:1$-resonance} at $R^+$ \cite{KL}, which is closely related to a {\em normally elliptic parabolic} singularity~\cite{BCKV}, \cite[Sec.~5]{KL} of 3-degree-of-freedom integrable systems (more specifically, it is obtained from such a singularity by quotienting out the angular coordinate $\varphi$ and denoting $\delta:=J$) \cite{BRF, AKKO}.
The equilibria $R_k^+$ ($k=1,2$) are given by $p_1=p_2=q_2=0$, $q_1=\pm\sqrt{\delta/3}$ ($\delta>0$). 
This local bifurcation corresponds to a unique (up to topological equivalence) semi-global bifurcation, whose singular fiber $H=\sqrt3, K=0$ at $g=g_*$ consists of the equilibrium $R^+$ and its ({\em normally elliptic}) homoclinic orbit invariant under $i_2$.
The symmetric pair of saddle-centers $R^\pm_1$ coalesce with $P_+$ at $g^2 = 2.$

The equilibrium $P_+$ ($H(P_+)= g^2/2 + 1$, $K(P_+)= (g^2/2 -1)^2$, its image $(H(P_+),K(P_+))$ under the momentum map is the point IV in Fig.~\ref {fig:5}) has eigenvalues $\pm\sqrt{2-g^2}$, $\pm 1$, which pass through each other with non-zero speed as $g$ passes through $g=1$ (see Fig.~\ref {fig:1}b). Hence it is a saddle-saddle
for $0\le g < \sqrt{2}$, except for $g^2 = 1$ being a bifurcation value: at this point real
eigenvalues $\pm 1$ become double and non semi-simple ones and a global bifurcation in the
system occurs. The equilibrium $P_+$ is a saddle-center for $g > \sqrt{2}$ (at $g^2 = 2$ this equilibrium has
double non semi-simple zeroth eigenvalue and simple $\pm 1$).

\subsection {Local normal form of order two at $P_+$ respecting the global involutions $i_2,i_3$ for $0<g<\sqrt2$. Bifurcation through $g=1$} \label {sec:koval:P}

It is worth remarking
that the transition through $g = 1$ is not generic: at both sides of $g=1$ the equilibrium
is the saddle-saddle though at a generic transition it has to change its type from
saddle-saddle to focus-focus.
In fact, one can prove that near the point $P_+$ at $0<g<\sqrt2$ one can introduce symplectic coordinates $(x,y)$ centered at $P_+$ and new 
first integrals $G,F$ instead of $H,K$ 
such that the quadratic parts $G_2, F_2$ of these first integrals look as follows:
\begin{equation} \label {eq:GF:koval}
G_2 = \lambda(\eps)S + X + \eps^2 Y, \quad
F_2 = S, \qquad 
|\eps|<\frac14(\sqrt{17}-1),
\end{equation}
where $G = 4(1-\eps^2)(1+u)H$, $F=8(K + u(2+u)H) / (u(u+1))$,
$\lambda(\eps) = 2(1-\eps^2)(u+1)^2$, $u=\sqrt{2-g^2}$,
\begin{equation} \label {eq:GF:koval:}
S = x_1 y_1 + x_2 y_2, \quad
X = x_1 y_2, \quad
Y = x_2 y_1, \quad
Z = x_1 y_1 - x_2 y_2, \qquad 
2(g^2-1) = \frac \eps {1-\eps^2},
\end{equation}
and the commuting involutions $i_2$, $i_3$ in these local variables 
have the form similar to \eqref {eq:tau}:
$$
(x_1,x_2,y_1,y_2) \circ i_2 = (y_2,y_1,x_2,x_1) + o_1, \quad
(x_1,x_2,y_1,y_2) \circ i_3 = -(y_2,y_1,x_2,x_1) + o_1.
$$
This is verified investigating the linearization at the equilibrium $P_+$ for $0<g<\sqrt2$.
This implies that the locally existing involutions $\tau_\pm$, see \eqref {eq:tau}, coincide with $i_2,i_3$ up to quadratic terms, i.e., $\tau_+=i_2+o_1$, $\tau_-=i_3+o_1$.
By \eqref {eq:GF:koval}, we have a non-semisimple hyperbolic $1:1$ resonance at $P_+$, $g=1$. We do not know the coefficient $A(\eps)$ of $Y^2$, but using Theorem~\ref {thm:1}~(a) and the local bifurcation diagram (Fig.~\ref {fig:5}, bifurcation b $\to$ c) we conclude that $A(0)=0$, since otherwise the local bifurcation diagram at $P_+$, $g=1$,
would look (in view of Theorem \ref {thm:1}~(a), which we derived from Lemma~\ref {lem:comp} and~\cite[Theorem 2.3]{KL}) as in Fig.~\ref {fig:2}a  or would be its preimage under a map $(h,k,g) \mapsto (h,k,\delta(g))$, where $\delta(g)$ is an analytic function with $\delta(1)=0$. Using \eqref {eq:GF:koval} we conclude that $a''(0)\ne0$, so the eigenvalues at $P_+$ are real and pass through each other with a non-zero speed (see Fig.~\ref {fig:1}b) when $g$ passes through $g=1$. By Theorem~\ref {thm:1}~(b) the bifurcation type is $\mathcal{KL}_{1:1}^\triangle$, i.e., the triangle flipping bifurcation. 
Its semi-global description is given by Theorem~\ref {thm:2}~(b), see also Fig.~\ref {fig:4}.

\subsection{Local structure of the singular fiber near one-dimensional homoclinic orbits at $P_+$ at $g=1$} \label {sec:6:4}

The study of the normal form for this case (see Sec.~\ref {sec:invol}, \ref {sec:near:orbits}) shows that there are only four one-dimensional local action
orbits for such integrable system, they belong pair-wisely to respectively
stable and unstable manifolds of the saddle degenerate point $P_+$ of
the vector field $X_H$.
The continuations of these orbits outside the neighborhood of the
equilibrium provide two entire one-dimensional orbits forming two loops (their closures
form two simple closed curves), each of them contains two local one-dimensional orbits from
the stable and unstable manifolds. For the Kovalevskaya system these are homoclinic orbits
$\Gamma_1,\Gamma_2$ of the equilibrium $P_+$ which can be found using the study \cite{Khar} of the degeneration set. The corresponding expressions for $\Gamma_1$ are as follows
\begin{equation}\label{homo}
S_1 = 1,\;S_2 = 0,\;S_3 = \frac{1}{\cosh(t)},\;r_1 = \tanh^2(t),\;r_2 =
-\frac{\tanh(t)}{\cosh(t)},\;r_3 = S_3 = \frac{1}{\cosh(t)},
\end{equation}
and the loop $\Gamma_2 = i_3(\Gamma_1)$ is obtained by the action of the involution
$i_3.$ Observe that both loops are symmetric w.r.t the action of $i_2:$
$\Gamma_i = i_2(\Gamma_i),$ $i=1,2$ (corresponding to Case ($-$) of Theorem~\ref {thm:2}).
At $g=1$ both these homoclinic orbits belong in $M^4_g$ to the two-dimensional level:
$H = H(P_+) = 3/2$, $K = K(P_+) = 1/4.$ It is easily checked
that the limits, as $t\to \pm \infty$, of the normalized tangent vector
for the solution, corresponding to the orbit, is proportional to the eigenvector of $Jd^2H(P_+)$ with eigenvalue $\lambda = 1$ (and, respectively, $-1$).

It is useful to understand a local structure of the common level $H(P_+) = 3/2,
K(P_+) = 1/4$ near the one-dimensional orbits. To exploit proper coordinates, we investigate
the structure separately in a neighborhood of $P_+$ and near some point on the one-dimensional
orbit. Near $P_+$, where $r_1=1$, we use coordinates $(S_2,S_3,r_2,r_3)$ expressing
$$
S_1 = \frac{1-r_2S_2 - r_3S_3}{\sqrt{1- r_2^2 - r_3^2}},\; r_1 = \sqrt{1- r_2^2 - r_3^2}.
$$
In these coordinates the equalities $H=3/2$, $K=1/4$ are written as
$$\begin{array}{l}
S_2^2 + 2S_3^2 + \displaystyle{\frac{(1-r_2S_2 - r_3S_3)^2}{1- r_2^2 - r_3^2}}  =
3 - 2\sqrt{1- r_2^2 - r_3^2},\\
(S_1^2+S_2^2)^2 - 4\sqrt{1-r_2^2-r_3^2}(S_1^2-S_2^2)+3-4r_3^2 -8r_2S_1S_2 = 0.
\end{array}
$$
To investigate the structure, we shall find its intersection with
the three-dimensional cross-section given by the disk $D: r_2=0,$ this disk
contains the point $q = (1,0,1,0,0,1)$ of that loop \eqref {homo} at $t=0$ which corresponds
to the loop with $r_3 > 0$. Near this point $\dot r_2 < 0$, i.e. the nearby orbits, close
to the loop, intersect the disk transversely.

The disk is foliated into 2-dimensional levels $H=c$ near $c = 3/2$, the intersection of the
2-dimensional disk $D_{3/2}$ with the level $K=1/4$ gives us needed curves through the point
$q.$ Coordinates on the disk $D$ are $(S_1,S_2,r_1).$ Indeed, near the point $q$
the manifold $M^4_1 \subset \R^6$ can be written as the graph
$$
S_3 = \frac{1-r_1S_1 - r_2S_2}{\sqrt{1- r_1^2 - r_2^2}},\; r_3 = \sqrt{1- r_1^2 - r_2^2}.
$$
The intersection of the joint level of two integrals $H=H(P_+)=3/2,$ $K= K(P_+)=1/4$
with the disk $r_2=0$ is given as
$$
S_1^2+S_2^2 + 2\frac{(1-r_1S_1)^2}{1- r_1^2} = 3 - 2r_1 > 0,\;
(S_1^2+S_2^2)^2 - 4r_1(S_1^2-S_2^2)+ 4r_1^2 = 1.
$$
Solving the second equation w.r.t. $r_1$ near the point $q$ we get the
representation of the level $K= K(P_+)$ near the point $q$ on the
cross-section
$$
r_1 = \frac{S_1^2-S_2^2}{2}- \frac12\sqrt{1 - 4S_1^2S_2^2} = R(S_1,S_2) =
$$
$$
= S_1-1 +\frac12[(S_1-1)^2+S_2^2]+ 2(S_1-1)S_2^2 + (S_1-1)^2S_2^2 + O(S_2^4).
$$
Inserting this function into the first equation we get the implicit
function $F(S_1,S_2) = 0:$
$$
F = S_1^2+S_2^2 + 2\frac{(1- S_1R(S_1,S_2))^2}{1- R^2(S_1,S_2)} - 3 + 2R(S_1,S_2) = 0.
$$
Function $F$ has a degenerate critical point $(S_1,S_2)=(1,0)$: $\partial_{S_1}F(1,0)= \partial_{S_2}F(1,0) =
0,$ all second derivatives vanish but the third and fourth derivatives at the critical point
are as follows
$$
\frac{\partial^3F}{\partial S_1^3} = 12,\; \frac{\partial^3F}{\partial S_1^2\partial S_2}= 0,\;
\frac{\partial^3F}{\partial S_1\partial S_2^2}= -4,\; \frac{\partial^3F}{\partial S_2^3} = 0.
$$
$$
\frac{\partial^4F}{\partial S_1^4} = 24,\; \frac{\partial^4F}{\partial S_1^3\partial S_2}= 0,\;
\frac{\partial^4F}{\partial S_1^2\partial S_2^2}= 24,\;\frac{\partial^4F}{\partial S_1\partial S_2^3} = 0,\;
\frac{\partial^4F}{\partial S_2^4} = -24.
$$
Thus, we have the following expansion near the critical point
$$
F = 2(S_1-1)^3 - 2(S_1-1)S_2^2 + (S_1-1)^4 + 6(S_1-1)^2S_2^2 - S_2^4 + O_5(S_1-1,S_2).
$$
If this expansion is truncated till the third order terms, we get three
straight-lines through the critical point: $S_1 = 1$ and $S_1 = 1\pm S_2$.
The truncation up to fourth order terms shows approximate the same picture
but slightly deformed (agreeing with the model in Theorem~\ref {thm:1}~(b)). This shows that the local structure of the Liouville foliation near one-dimensional orbit is more complicated,
than it occurs near a non-degenerate or even for a codimension one degenerate orbit.
Here there are locally six two-dimensional orbits instead of fours. Since these orbits
are extended in a neighborhood of the equilibrium $P_+$, this suggests the structure of
the Liouville foliation near this equilibrium be also more
complicated and this is described in Theorem~\ref {thm:2}~(b) in a small saturated neighbourhood of this equilibirum.

Recall that the system (the Kovalevskaya top) is reversible w.r.t. the anti-symplectic involution $i_2$ and is invariant w.r.t. the symplectic involution $i_2\circ i_3.$ 
Recall that the system is also reversible w.r.t. a local anti-symplectic involution $\tau_+$ and is invariant w.r.t. a local symplectic involution $\tau_+\circ \tau_-$, which exist locally near $P_+$ for $0<g<\sqrt2$ and preserve the local normal form (see Sec.~\ref {sec:invol}). In Sec.~\ref {sec:koval:P} we gave a good evidence for equalities $i_2=\tau_+$ and $i_3 = \tau_-$. So, reversibility of the Kovalevskaya top under $i_2$ and $i_3$ is expected to pose no additional restrictions to the bifurcation near the equilibrium $P_+$ when $g$ passes through $g=1$.

\subsection{Bifurcation through $g=\sqrt{2}$ near the equilibrium $P_+$} \label {sec:6:5}

As was mentioned above, when $g$ passes inscreasing through $\sqrt{2}$, two saddle-centers
$R^+_{1}$ and $R^-_{1}$ which are permutted by the involution $i_3$ get stuck at $P_+$ and change their type from saddle-saddle to saddle-center. The equilibrium $P_+$ becomes degenerate at $g=\sqrt{2}$: it has a double zero non-semisimple eigenvalue and two reals $\pm 1.$ 
One can show that: \\
{\em the pair of functions $H,K$ can locally near the point $P_+$ when the parameter $g$ passes through $g=\sqrt2$ be reduced, by some (non-linear, not necessarily symplectic) regular local coordinate transformation (depending on $\eps:=g-\sqrt2$), to the form \eqref {eq:HK}
for some real-analytic functions $h(G,S,\eps),k(G,S,\eps)$ and $\delta(\eps)$ such that $h(0,0,0)=k(0,0,0)=\delta(0)=0$, $\frac{\partial(h,k)}{\partial(G,S)}(0,0,0)\ne0$,
where $G^\delta$ is the following standard function:
$$
G^\delta = p_1^2 + q_1^4 + (\delta + S) q_1^2, \qquad S = p_2q_2,
$$
$\delta$ is a detuning parameter, which should be replaced with the analytic function $\delta(\eps)$. The anti-canonical involutions $i_2,i_3$ have the form 
$$
i_2(p_1,p_2,q_1,q_2)=(p_1,q_2,q_1,p_2), \quad 
i_2\circ i_3(p_1,p_2,q_1,q_2)=-(p_1,p_2,q_1,q_2).
$$
}
So, this local bifurcation is a {\em normally hyperbolic elliptic Hamiltonian pitchfork} \cite{BRF, AKKO} (more specifically, it is obtained from a 2-sheeted covering $\widetilde{\mathcal P}_{1/2}^+$ of 
the {\em normally hyperbolic elliptic period-doubling bifurcation} $\mathcal P_{1/2}^+$ \cite[Sec.~5]{KL} by quotienting out the angular coordinate $\varphi$ and denoting $\delta:=J$). 
The equilibrium $P_+$ is given by $p_1=p_2=q_1=q_2=0$ (saddle-saddle for $\delta<0$, saddle-center for $\delta>0$). 
The saddle-centers $R^\pm_1$ are given by $p_1=p_2=q_2=0$, $q_1 = \pm \sqrt{-\delta/2}$ ($\delta<0$). 

This local bifurcation corresponds to a unique (up to topological equivalence) semi-global bifurcation.
The singular fiber $H=2, K=0$ at $g=\sqrt2$ is the union of the degenerate equilibrium $P_+$ and two its homoclinic 1-dimensional orbits, $\Gamma_1$ and $\Gamma_2=i_3(\Gamma_1)$ (described below), both invariant under $i_2$.

The set of critical points of the momentum map at $g =\sqrt{2}$ near $P_+$ is the union of two 2-dimensional symplectic disks: one given by $p_1=q_1=0$, and the other given by $p_2=q_2=0$.
The center manifold of this point at $g=\sqrt{2}$ is locally a two-dimensional symplectic disk $p_2=q_2=0$ filled with periodic orbits (they are rank-1 closed orbits, they lie on the degeneration set). 
The two-dimensional symplectic invariant center manifold exists not only at $g=\sqrt{2}$, 
but also for $g$ close to $\sqrt{2}$ (it is the center manifold of $P_+$ for $g\ge\sqrt2$, and contains for $g<\sqrt2$ the local center manifolds of both equilibria $R_1^\pm$).
The center manifold is hyperbolic in the transverse direction to it, since there are two real eigenvalues $\pm 1$. 
In particular, its hyperbolicity implies that this manifold persists for small $g-\sqrt{2}$ staying hyperbolic \cite{HPSh}, so all local bifurcations
occur on the center manifold $p_2=q_2=0$. 

The bifurcation on the center manifold, as it is easily verified, is an elliptic  Hamiltonian pitchfork $\widetilde{\mathcal P}_{1/2}^+$ \cite{BRF}, \cite[Fig.~2~(ii)]{AKKO}, i.e., as follows: 
as $g<\sqrt{2}$ and close to $\sqrt{2}$, there is a saddle 
corresponding to $P_+$ with two homoclinic loops (``figure eight'') surrounding two centers corresponding 
to two saddle-centers $R^+_{1}$, $R^-_{1}$. This can be seen from the system \eqref{Kov}. As $g\to\sqrt{2}$, the centers approach the saddle along with the loops 
(loops become smaller and smaller) and at $g=\sqrt{2}$ they shrink at the unique equilibrium $P_+(\sqrt{2})$ and the former saddle on the center manifold becomes 
the center as $g>\sqrt{2}$. One more feature of the system at $g\ge \sqrt{2}$ is that the stable and unstable local separatrices corresponding to the nonzeroth real eigenvalues
coalesce forming two homoclinic loops $\Gamma_1,\Gamma_2$ (again ``figure eight'' but transversely to the center manifold, these two homoclinic loops are invariant under $i_2$ and permuted by $i_3$, see below). 

The point $P_+$ at $g=\sqrt{2}$ also has two one-dimensional homoclinic orbits attached
to this point, locally given by $p_1=q_1=p_2q_2=0$ (they form local stable $W^s$ and unstable $W^u$ manifolds of this
equilibrium on the language of the theory of dynamical systems, see, for instance
\cite{SSTC}). Thus, two outgoing orbits from $W^u$ leave a neighborhood of
$P_+$, when time increases ($p_1=q_1=p_2=0$), but they both return to $P_+$ and tend to it as $t\to \infty$ ($p_1=q_1=q_2=0$). Let us prove this. Indeed, both these orbits belong to the common
level $H=H(P_+) = 2,$ $K=0$. Therefore in $\R^6$ we get the set determined by
the system of five quadratic equations
\begin{equation}
\begin{array}{l}
\frac12(S_1^2+S_2^2+2S_3^2)+r_1 = 2,\\
\frac12(S_1^2-S_2^2) - r_1 =0,\\
S_1S_2 = r_2,\\
r_1^2+r_2^2+r_3^2 = 1,\\
S_1r_1 + S_2r_2+S_3r_3 = \sqrt{2}.
\end{array}
\end{equation}
We need to show that the solutions of this system contain the closed curve in the form of the figure eight and this curve should contain the point $P_+$ with coordinates $(\sqrt2,0,0,1,0,0).$ 
Notice that from the first and second equations we have $S_1^2+S_3^2 = 2$,
in particular, we derive inequalities $|S_1|\le \sqrt{2}$ and $|S_3|\le \sqrt{2}$.
Also, using first four equations we come to the expression
$$
r_3^2 = 1-\frac14(S_1^2+S_2^2)^2 = 1- \frac14(2-S_3^2+S_2^2)^2,
$$
from where we conclude, using inequality $S_1^2 \le 2$, that $S_2^2\le 2$ as well.
Thus we derive the expression for $S_3,r_1,r_2,r_3$ as functions of $S_1,S_2$:
$$\begin{array}{l}
S_3=\pm\sqrt{2-S_1^2},\\
r_1 = 1-\frac12(S_1^2-S_2^2),\\
r_2 = S_1S_2,\\
r_3 = \pm\sqrt{1-\frac14(S_1^2+S_2^2)^2}.
\end{array}
$$
Since the initial system is reversible w.r.t. the involution $i_3$, we take in the first and fourth functions (for $S_3,r_3$) either both upper signs or both lower ones.  
Using the fifth equation, we come to the equation in variables $S_1,S_2$, where we take into account the convention about signs of $S_3,r_3:$
\begin{equation}\label{eq}
S_1(S_1^2+S_2^2)+\sqrt{2-S_1^2}\sqrt{4-(S_1^2+S_2^2)^2}=2\sqrt{2}.
\end{equation}
This equation should be solved within the square $|S_1|\le \sqrt{2},$ $|S_2|\le \sqrt{2}$ and the related curve of solutions
should pass through the point $(0,0)$ corresponding to $P_+$ and, as we shall see, the entire solution will be 
a closed curve. The curve is symmetric w.r.t. the reflection $\widehat{i}_2:(S_1,S_2)\to (S_1,-S_2)$ (corresponding to the involution $i_2$).

Let us move the first summand to right hand side and square both sides, then we get the polynomial equation
$$
(S_1^2+S_2^2)^2-2\sqrt{2}S_1(S_1^2+S_2^2)+2S_1^2 = [(S_1^2+S_2^2)-\sqrt{2}S_1]^2 = 0, 
$$
from where we have $(S_1^2+S_2^2) = \sqrt{2}S_1$ or $S_2 = \pm\sqrt{S_1(\sqrt{2}-S_1)}.$ The related curve on the plane $(S_1,S_2)$ is an ellipse 
$2(S_1-\sqrt{2}/2)^2 + 2S_2^2 = 1$ passing through the points $(0,0)$, $(\sqrt 2,0)$  being tangent to the straightlines $S_2 = \pm 1/2$ at the points $S_1 = \sqrt{2}/2$ and to the vertical lines $S_1=0,\sqrt{2}$ at the points $(0,0), (\sqrt{2},0).$ Thus, one can introduce a parametrization of this ellipse $S_1 = \frac{1}{\sqrt{2}}(1+\cos\theta),$ $S_2 =  \frac{1}{\sqrt{2}}\sin\theta$ and using formulae above to get the parametrizations via $\theta$ for $S_3, r_1, r_2, r_3$. The point $P_+$ corresponds to $\theta = 0,2\pi.$ Therefore, we have got one homoclinic orbit. The second is given by the application of the involution $i_3.$
 
For $g > \sqrt{2}$ and small, $P_+(g)$ is the locally unique equilibrium of the center-saddle type with its center manifold ($p_2=q_2=0$) filled with Lyapunov periodic orbits (hyperbolic-regular 1-dimensional orbits). Its local stable and unstable manifolds are 1-dimensional and when extending by the flow they coalesce and form the figure eight $E$.
All Lyapunov's periodic orbits are saddle ones in their levels of the Hamiltonian, their stable and unstable manifolds coalesce forming topologically $S_1\times E.$

\section{Conclusion} \label {sec:conc}

To the best of our knowledge, the bifurcation type $\mathcal{KL}_{1:1}^\triangle$ 
(the triangle-flipping bifurcation), has not been previously described in the literature. 
On one hand, it is structurally stable (as a semi-global singularity) and is therefore preserved under any integrable 
perturbation of the system. On the other hand, this bifurcation does not appear in the 
classification of all \emph{generic local} bifurcations \cite{KL} (where $A \ne 0$). 

This apparent paradox arises because a given bifurcation can be generic in the semi-global setting while being highly non-generic locally. By the local properties of bifurcations through a non-semisimple hyperbolic $1:1$ resonance, the equilibrium 
at $\eps=0$ has one-dimensional incoming and outgoing orbits constituting its stable and unstable separatrices (see Sec.~\ref {sec:lin:orbits}, \ref {sec:near:orbits}), which are always permuted by locally existing momentum-preserving anti-canonical involutions (see Sec.~\ref {sec:invol}). 
In a semi-global setting, however, these separatrices must close into a loop (i.e., a homoclinic orbit) in the singular fiber $L^0$. 
Consequently, the reduced 1-degree-of-freedom system corresponding to this homoclinic orbit must possess an anti-canonical symmetry (Lemma~\ref {lem:revers}). This symmetry (reversibility, see Lemmas~\ref {lem:D2} and \ref {lem:D3}) imposes a severe restriction on the local bifurcation with $A=0$ (Lemma~\ref {lem:D3}), rendering it {\em non-generic} among {\em local} bifurcations through a non-semisimple $1:1$ resonance.

\begin{figure}[ht!]
\includegraphics[width=1.0\textwidth]{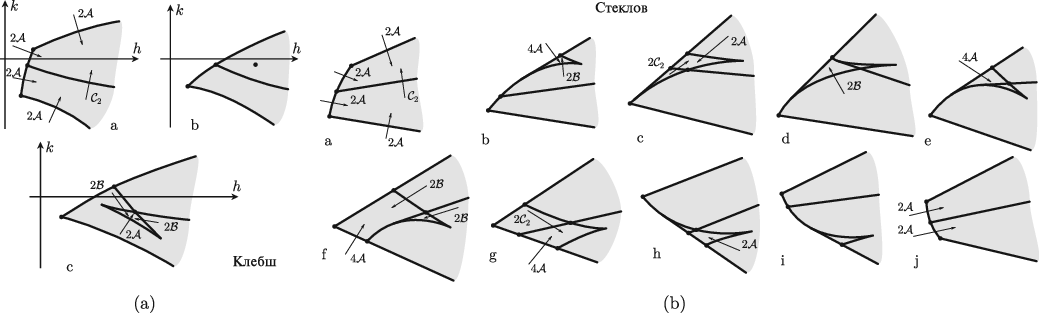}
\caption{Bifurcation diagrams in the plane $(k,h)$ and singularity types for 
(a) the Clebsch case with a bifurcation $\widetilde{\mathcal{KL}}_{1:1}$ at (b $\to$ c),
(b) the Steklov case with a triangle-flipping bifurcation $\widetilde{\mathcal{KL}}_{1:1}^\triangle$ at (d $\to$ e)}
\label{fig:6}
\end{figure}

Bifurcations of integrable systems near rank-$0$ points through a non-semisimple hyperbolic $1:1$ resonance appear in several integrable problems of rigid body dynamics~\cite{O}: 
Clebsch case (Fig.~\ref {fig:6}a, bifurcation b $\to$ c),
Kovalevskaya top (Fig.~\ref {fig:5}, bifurcation b $\to$ c), 
Steklov case (Fig.~\ref {fig:6}b, bifurcation d $\to$ e).
In these examples, the local bifurcation diagram in the $(H,K,g)$-space has the shape of a swallowtail together with analytic continuation of its self-intersection line (Fig.~\ref {fig:2}a) or of a triangle flip (Fig.~\ref {fig:4}a).

We proved in Sec.~\ref {sec:koval:P} that the bifurcation of the Liouville foliation near the related point $P_+$ at $g=1$ for the Kovalevskaya case has local type 
$\mathcal{KL}_{1:1}^\triangle$ (described by Theorem \ref {thm:1}~(b)), so the semi-global structure for the foliation is described by Theorem \ref {thm:2}~(b). Furthermore, this bifurcation is semi-globally structurally stable. In particular, this bifurcation type is preserved under any (small enough) real-analytic integrable perturbations of the Kovalevskaya top (see, for example, \cite{Kib19,Kib20}).

We expect that similar bifurcation $\mathcal{KL}_{1:1}^\triangle$ appears for the Steklov case, and $\mathcal{KL}_{1:1}$ (introduced in \cite[Theorem 2.3, Sec.~2.3]{KL}) for the Clebsch case, and they are semi-globally structurally stable. For justifying these statements,
one has to compute the coefficients $A(\eps),a(\eps)$ of $Y^2,Y$ in the $H_2^0$- and $S$-normal form of the Hamilton function (see Lemma~\ref {lem:comp}),
and check that either $A(0)\ne0$ and $a'(0)\ne0$ (for the Clebsch case) or 
eigenvalues of the linearized system remain real and pass through each other with non-zero speed (for the Steklov case). For the Steklov case, one also should check the existence of a homoclinic orbit of a rank-$0$ point in the critical fiber.

Closely related bifurcations through a non-semisimple elliptic $1:-1$ resonance (see Remark \ref {rem:3}) appear in the
Clebsch case (Fig.~\ref {fig:6}a, bifurcation a $\to$ b) and
Steklov case (Fig.~\ref {fig:6}b, bifurcations a $\to$ b, and i $\to$ j).
In these examples, the local bifurcation diagram in the $(H,K,g)$-space can be obtained from the bifurcation diagrams of the examples from above by removing some parts.

We expect that the former example exhibits the Hamiltonian Hopf bifurcation $\mathcal{H}_{1:-1}^+$ \cite{Meer, KL}, whereas the latter example exhibits a bifurcation $\mathcal{H}_{1:-1}^\triangle$ (see Remark \ref {rem:3}) which is an elliptic analog of the triangle flipping bifurcation $\mathcal{KL}_{1:1}^\triangle$ introduced in the present paper.
For justifying these statements, one has to check, as in the examples from above, 
that either $A(0)\ne0$ and $a'(0)\ne0$ (for the Clebsch case) or 
eigenvalues of the linearized system remain imaginary and pass through each other with non-zero speed (for the Steklov cases). For the Steklov case, one also should check the existence of a homoclinic orbit of the degenerate rank-$0$ point for a complexified system (see Remark \ref {rem:3}).

Note that bifurcation diagrams having the shape similar to a ``trangle flip'' appear also for bifurcations through hyperbolic $1:2$ resonance (e.g., $\mathcal{KL}_{1:2}$ 
\cite[Theorem 2.3, Sec.~2.4, Fig.~3 and~4]{KL}, see also Remark~\ref {rem:orbits}~(a)) whose bifurcation diagram is obtained from the bifurcation diagram in Fig.~\ref {fig:4}a by adding the analytic continuation of its face which is a half-plane. Another example is bifurcations through elliptic $1:2$ resonance (e.g., $\mathcal{H}_{1:2}$ \cite{Dui}, \cite[Theorem 3.2, Sec.~3]{KL}) whose bifurcation diagram is obtained from that of $\mathcal{KL}_{1:2}$ by removing some parts. 
Bifurcations with such resonances and such bifurcation diagrams (with a unique rank-$0$ point in the critical fiber) appear in the Goryachev-Chaplygin-Sretenskii case \cite{BF}, both with hyperbolic and elliptic $1:2$ resonances.
For checking that these examples exhibit the $\mathcal{KL}_{1:2}$ and $\mathcal{H}_{1:2}$ local bifurcations, one should check that some linear combination of coefficients is non-zero \cite[Eq.~(2.14)]{KL}. These bifurcations are locally structurally stable \cite{KL}, so their structural stability holds locally, without posing any semiglobal condition like existence of a homoclinic orbit.

\section*{Acknowledgments}

The authors are grateful to V.A.~Kibkalo for stimulating discussions about the triangle flipping bifurcation in integrable cases of rigid body dynamics at an earlier stage of this investigation and for preliminary computation of the linearized system of the Kovalevskaya top at the equilibrium $P_+$ for $0<g<\sqrt2$, and to J.-C.~van der Meer for providing references concerning reduction to normal form for non-semisimple elliptic $1:-1$ resonance.
The authors thank B.A.~Makarchuk and M.V.~Onufrienko for the help with making figures and 
the anonymous reviewer for the valuable remarks allowing to polish our text.

\section*{Funding}

The work of E.A.~Kudryavtseva was supported by the Russian Science Foundation under 
grant no.~24-71-10100, https://rscf.ru/en/project/24-71-10100/, and performed at Lomonosov Moscow State University (Theorems \ref {thm:3}--\ref{thm:2}, Lemmas \ref {lem:complement}, \ref {lem:revers}--\ref {lem:D3}, Sec.~\ref {sec:koval:P} and~\ref {sec:conc}). The work of L.M.~Lerman was supported by the Russian Science Foundation under grant no.~22-11-00027, https://rscf.ru/en/project/22-11-00027/, and performed at the HSE University (Theorems \ref {thm:norm}, \ref {thm:norm:}, Sec.~\ref {sec:6:1}, \ref {sec:6:4}).

\section*{Conflict of interest}

The authors of this work declare that they have no conflicts of interest.

Elena A.~Kudryavtseva, Moscow State University, {\color{blue} eakudr@mech.math.msu.su}

Lev M.~Lerman, HSE University, {\color{blue} lermanl@mm.unn.ru}


\begin{thebibliography}{99}
\bibitem{AKKO}
A.Z. Ali, V.A. Kibkalo, E.A. Kudryavtseva, M.V. Onufrienko, Bifurcations in integrable Hamiltonian systems near corank-one singularities, \textit{Differ. Equ.}, v.~60, No.~10, 1311--1368 (2024).
\bibitem{BF} A.V. Bolsinov, A.T. Fomenko. Integrable Hamiltonian Systems: Geometry, Topology, Classification (Chapman \& Hall/CRC, Boca Raton, FL, 2004) 
[transl. from Russian (Udmurt. Univ., Izhevsk, 1999)].
\bibitem{BRF} A.V. Bolsinov, P.H. Richter, A.T. Fomenko, The method of loop molecules and the topology of the Kovalevskaya top, \textit{Sb. Math.}, vol.~191, No.~2, 151--188 (2020).
\bibitem{BGK} A. Bolsinov, L. Guglielmi, E. Kudryavtseva, Symplectic invariants for parabolic orbits and cusp singularities of integrable systems, \textit{Philos. Trans. R. Soc. London A: Math. Phys. Eng. Sci.}, vol.~376 (2131), 20170424 (2018).
\bibitem{BCKV} H.W. Broer, S.-N. Chow, Y. Kim, G. Vegter, A normally elliptic Hamiltonian bifurcation, \textit{Z. Angew. Math. Phys.}, vol.~44, No.~3, 389--432 (1993).
\bibitem{Mon} P.-L. Buono, F. Laurent-Polz, J. Montaldi, Symmetric Hamiltonian Bifurcations, Geometric Mechanics and Symmetry: The Peyresq Lectures, London Mathematical Society Lecture Note Series: vol.~306, pp.~357--402, Cambridge University Press, 2005.
\bibitem{BuLa} C.A. Buzzi, J.S.W. Lamb, Reversible Equivariant Hopf bifurcation, \textit{Arch. Rational Mech. Anal.}, vol.~175, 39--84 (2005).
\bibitem{Chow_Wan} S.-N. Chow, Li, Wan, Normal Forms and Bifurcation of Planar Vector Fields, Cambridge University Press, Cambridge UK, 1994.
\bibitem{Dui} J.J. Duistermaat. Bifurcations of periodic solutions near equilibrium points of Hamiltonian systems. In: Bifurcation theory and applications: Lect. 2nd Sess. CIME, Montecatini/Italy, 1983 / Ed. by L. Salvadori. Berlin: Springer, 1984. P. 57--105. (Lect. Notes Math.; V.~1057).
\bibitem{Galin} D.M. Galin, Versal deformations of linear Hamiltonian systems, Amer. Math. Soc. Transl., v.~118, No.~2, 1--12 (1982).
\bibitem{GL} L.Yu. Glebsky, L.M. Lerman. On the small stationary self-localized solutions for
generalized 1D Swift-Hohenberg equation, Chaos: Interdisc. J. Nonlin. Sci., v.5, No 3, 424-431 (1995).
\bibitem{Hans} H. Hanssmann, The reversible umbilic bifurcation, \textit{Physica D}, vol.~112, pp.~81--94 (1998).
\bibitem{HPSh} M.W. Hirsch, C. Pugh, M. Shub Invariant Manifolds. New York, Springer-Verlag. 1977. 
\bibitem{Ito} H. Ito, Integrability of Hamiltonian systems and Birkhoff normal forms in the simple resonance case, Math. Ann. 292, 411--444 (1992). 
\bibitem{KKN} Th. Kapeller, Yu.I. Kodama, A. N\'emethi, On the Birkhoff normal form of a completely integrable hamiltonian system near a fixed point with resonance, Annali della Scuola Normale Superiore di Pisa, Classe di Scienze 4e serie, t.26, no.~4, 623--661 (1998).
\bibitem{Kib19} V.A. Kibkalo, Topological classification of Liouville foliations for the Kovalevskaya integrable case on the Lie algebra $so(4)$, \textit{Sbornik Math.}, 
vol.~210, No.~5, pp.~625--662 (2019).
\bibitem{Kib20} V. Kibkalo, Topological classification of Liouville foliations for the Kovalevskaya integrable case on the Lie algebra $so(3,1)$, \textit{Topology Appl.}, vol.~275, 107028 (2020).
\bibitem{Khar83} M.P. Kharlamov, Bifurcation of common levels of first integrals
of the Kovalevskaya problem, \textit{J. Appl. Math. Mechan.}, vol.~47, no.~6, pp.~737--743 (1983).
\bibitem{Khar} M.P. Kharlamov. Topological analysis of integrable problems in the dynamics of rigid body. Leningrad: LSU P.H., 1988 (in Russian).
\bibitem{KL} E.A. Kudryavtseva, L.M. Lerman, Bifurcations in Integrable Systems with Three Degrees of Freedom. I, \textit{Proc. Steklov Inst. Math.}, vol.~327, pp.~130--207 (2024).
\bibitem{K22} E.A. Kudryavtseva, Hidden toric symmetry and structural stability of singularities in integrable systems, European J. Math., vol.~8, pp.~1487--1549 (2022). arXiv: 2008.01067.
\bibitem{KO} E.A. Kudryavtseva, A.A. Oshemkov, Bifurcations of integrable mechanical systems with magnetic field on surfaces of revolution, \textit{Chebyshevskii Sbornik}, vol.~21, No.~2, pp.~244--265 (2020). 
\bibitem{KO22} E.A. Kudryavtseva, A.A. Oshemkov, Structurally stable nondegenerate singularities of integrable systems, \textit{Russian J. Math. Phys.}, vol.~29, no.~1, 57--75 (2022), arXiv: 2112.00130.
\bibitem{K06} E.A. Kudryavtseva, E.L. Lakshtanov, Classification of singularities and bifurcations of critical points of even functions, In: \textit{Topological Methods in the Theory of Integrable Systems}, eds. A.V. Bolsinov, A.T. Fomenko, A.A. Oshemkov, Cambridge Scientific Publishers, Cambridge, 2006, pp.~173--214. arXiv: 1212.4302.
\bibitem{K25} E.A. Kudryavtseva, Symplectic classification for universal unfoldings of $A_n$ singularities in integrable systems, \textit{Regular and Chaotic Dynamics}, vol.~30, No.~4, pp.~639--665 (2025), arXiv: 2505.12169.
\bibitem{L} L.M. Lerman, Isoenergetical structure of integrable Hamiltonian systems in an extended neighborhood of a simple singular point: Three degrees of freedom, Am. Math. Soc. Transl., Ser. 2, 200, 219–242 (2000).
\bibitem{O} A.A. Oshemkov, Fomenko invariants for main integrable cases of the rigid body motion equations, \textit{Adv. In Soviet Math.}, vol.~6, 67--146 (1991). 
\bibitem{SSTC} L.P. Shilnikov, A.L. Shilnikov, D.V. Turaev, L. Chua, Methods of Qualitative Theory in Nonlinear Dynamics. Vol.~1. Singapoure: World Scientific; 1998.
\bibitem{Meer82} J.C. van der Meer, Nonsemisimple $1:1$ resonance at an equilibrium, \textit{Celest. Mechanics}, vol.~27, no.~2, 131--149 (1982).
\bibitem{Meer} J.C. van der Meer. The Hamiltonian Hopf Bifurcation, Lecture Notes in Mathematics, v.1160, Springer-Verlag, Berlin, 1985.
\bibitem{Meer96} J.C. van der Meer, Degenerate Hamiltonian Hopf bifurcations. In: Conservative Systems and Quantum Chaos, eds. L.M. Bates and D.L.Rod, 
Fields Institute Communications, vol.~8, AMS, Providence, R.I., pp.~159--176 (1996). http://dx.doi.org/10.1090/fic/008
\bibitem{Zung96} N.T. Zung, Symplectic topology of integrable Hamiltonian systems, I: Arnold-Liouville with singularities, \textit{Compositio Math.}, vol.~101, 179--215 (1996).
\bibitem{Zung} N.T. Zung, Convergence versus integrability in Birkhoff normal form, Annals of Math., v.~161, 141--156 (2005).
\end{thebibliography}
\end{document}